\documentclass[11pt, twoside]{article}

\usepackage[english]{babel}

\usepackage{enumerate}
\usepackage{graphics}
\usepackage{graphicx}
\usepackage{amssymb}
\usepackage{amsmath}
\usepackage{amsthm}

\usepackage[title,titletoc]{appendix}

\usepackage{color}
\usepackage{mathrsfs}

\usepackage{indentfirst}

\usepackage{txfonts}

\usepackage{anysize}

\usepackage[colorlinks=true,
  linkcolor=blue,
  citecolor=red,
  urlcolor=magenta,
  backref=page
  ]{hyperref}

\allowdisplaybreaks

\newtheorem{theorem}{Theorem}[section]
\newtheorem{lemma}[theorem]{Lemma}
\newtheorem{corollary}[theorem]{Corollary}
\newtheorem{proposition}[theorem]{Proposition}
\theoremstyle{definition}
\newcounter{assum}

\newtheorem{assumption}[assum]{Assumption}

\newtheorem{remark}[theorem]{Remark}
\newtheorem{example}[theorem]{Example}
\newtheorem{definition}[theorem]{Definition}
\renewcommand{\appendix}{\par
	\setcounter{section}{0}%
	\setcounter{subsection}{0}%
	\setcounter{subsubsection}{0}%
	\gdef\thesection{\@Alph\c@section}%
	
\gdef\thesubsection{\@Alph\c@section.\@arabic\c@subsection}%
	\gdef\theHsection{\@Alph\c@section.}%
	
\gd\theHsubsection{\@Alph\c@section.\@arabic\c@subsection}%
	\csname appendixmore\endcsname
}

\numberwithin{equation}{section}

\begin{document}

\title{\bf\Large  Critical-Index Characterization of Distances
to Non-Dense Subspaces in Lipschitz Spaces via Convolution Operator Families\footnotetext{\hspace{-0.35cm} 2020 {\it
Mathematics Subject Classification}. Primary 46E35;
Secondary 26A16, 42B15, 42C40.
\endgraf {\it Key words and phrases.} convolution operator,
Daubechies wavelet, Lipschitz Space, Besov--Triebel--Lizorkin space.
\endgraf This project is supported by the National Natural Science
Foundation of China (Grant Nos. 12431006, 12371093, and 12501118),
the Beijing Natural Science Foundation (Grant No. 1262011),
and the Fundamental Research Funds for the Central
Universities (Grant No. 2253200028).
The first author is also supported by
NSERC of Canada Discovery Grant (Grant No. RGPIN 2026-05667).}}
\author{Feng Dai, Eero Saksman,
Dachun Yang\footnote{Corresponding
author,
E-mail: \texttt{dcyang@mail.bnu.edu.cn}
/{\color{red}\today}/Final version.},\ \
Wen Yuan and Yangyang
Zhang}
\date{}
\maketitle

\vspace{-0.7cm}

\begin{center}
\begin{minipage}{13cm}
{\small {\bf Abstract}\quad
Let $s\in(0,\infty)$ and $\Lambda_s$ denote
the inhomogeneous Lipschitz space  of  order $s$
on $\mathbb{R}^n$.
This article characterizes the distance
$d(f, V)_{\Lambda_s}$ from $f\in
\Lambda_s$ to a non-dense subspace $V\subset \Lambda_s$ via
a family of  uniformly bounded convolution  operators
$\{T_t:  L^\infty\to  L^\infty\}_{t\in(0,1]}$.
Under some mild assumptions on $\{T_t\}_{t\in(0,1]}$,
we prove that a continuous function
$f\in  L^\infty$ belongs to $\Lambda_s$
if and only if
$$\lambda_{s}(f):=\sup_{x\in\mathbb{R}^n,t\in(0,1]}
\frac{|f(x)-T_t f(x)|}{t^s}<\infty.$$
For $f\in \Lambda_s$ and $\varepsilon\in (0, \lambda_{s}(f))$, let
$$E(s,f,\varepsilon):=\left\{ (x,t)\in
\mathbb{R}^n\times (0,1]:\
\frac{|f(x)-T_t f(x)|}{t^s} >\varepsilon \right\},$$
and $\nu$ be a nonnegative \emph{admissible set function}
on the Borel $\sigma$-algebra
$\mathcal{B}(\mathbb{R}^n\times [0, 1])$.
Define the \emph{critical index}
$ \varepsilon_{s,\nu}(f):=\inf\{\varepsilon\in(0,\infty):\
\nu(E(s,f,\varepsilon))<\infty\}.$
We then show that, for a broad class of subspaces
$V\subset \Lambda_s$, there exists an admissible function $\nu$,
depending on $V$, such that
$\varepsilon_{s,\nu}(f)\sim d(f,  V)_{\Lambda_s}.$
}
\end{minipage}
\end{center}

\vspace{0.2cm}

\tableofcontents

\vspace{0.2cm}

\section{Introduction}

The scale of Besov and Triebel--Lizorkin spaces is a well-known
general framework of function spaces and has found wide applications
in  harmonic analysis
and partial differential equations; see, for example, \cite{rw96,T83,t92,t06,t08,t10,T20}.
In recent decades,   research in various branches of analysis
has led to the introduction of many different forms of Besov and Triebel--Lizorkin type spaces,
such as Besov--Morrey and Triebel--Lizorkin--Morrey spaces (see, for example, \cite{HMS16,HS13,ht23,h22,ky94, s08,s09,s10,st07}),
  Besov--type and Triebel--Lizorkin-type spaces (see, for example,
  \cite{hs20,lsuyy12,s011,s011a,ysy10}), and
Besov(-type)  and Triebel--Lizorkin(-type) spaces associated with operators (see, for example, \cite{b5,b6,b8,b9,cgk26,gkkp17,gkkp19}).
We also refer to \cite{b26,b7,cg22,cgn17,cgn19,gn16} for some further
developments and applications of Besov and Triebel--Lizorkin spaces,
and to \cite{FSyy,fx11,hl,hlms, hms23, syy} for generalized Besov-type and
Triebel--Lizorkin-type spaces.

A widely applied important special case of the Besov space $B^s_{p,q}$
is given by $s\in(0,\infty)$ and $p=q=\infty$, in which case
it coincides with the inhomogeneous Lipschitz space
$\Lambda_s$ of  order $s$ on $\mathbb{R}^n$.
It is well known that $\Lambda_s$ may have no ``good" dense subspace; for example,
neither the Schwartz class $\mathcal{S}$ nor the intersection of $\Lambda_s$
with Besov spaces
$B^\sigma_{p,q}$ or Triebel--Lizorkin spaces $F^\sigma_{p,q}$ when $\sigma\in\mathbb{R}$
and $p,q\in(0,\infty)$  are   dense in $\Lambda_s$.
This naturally raises the question of how to quantitatively measure the degree of non-density of a given subspace in $\Lambda_s$, which evidently depends on the
following distance from functions in
$\Lambda_s$ to that subspace.

Let $E\subset \Lambda_s$ be a
non-dense subspace of $\Lambda_s$. For any $f\in \Lambda_s$, define
$$d(f, E)_{\Lambda_s}:=
\inf_{g\in  E} \|f-g\|_{\Lambda_s}.$$
In this article, we characterize this distance
$d(f, E)_{\Lambda_s}$ via a family of  uniformly bounded convolution
operators $T_t: L^\infty\to  L^\infty$ for any $t\in(0,1]$.
Recall that this distance was also characterized, respectively,
by using the difference in \cite{dsy} and the fractional semigroup
$\{T_{\alpha, t}:=e^{-t (-\Delta)^{\alpha/2}}: t\in (0, \infty)\}$
for any $\alpha\in(0,\infty)$ in \cite{dsy2}.

For the completeness of this article, we still briefly review some
background information from \cite{dsy, dsy2}.
For those familiar with our previous articles
\cite{dsy, dsy2}, they may directly skip to the later part of
this introduction.

It is well known that the space of functions with bounded
mean oscillation on $\mathbb{R}^n$, denoted as $\mathop\mathrm{BMO}$,
consists of all locally integrable functions $f$
with bounded mean oscillation
$$
|f|_{\mathop\mathrm{BMO}}:=\sup _B \frac{1}{|B|} \int_B\left|f(x)-f_B\right|\, dx < \infty,
$$
 where the supremum is taken over all Euclidean balls $B$ in
$\mathbb{R}^n$ and $f_B:=\frac{1}{|B|} \int_B f(x) d x$.
A celebrated result of Garnett and Jones \cite{gj78} states
that the distance in $\mathrm{BMO}$ of each $f\in \mathop\mathrm{\,BMO\,}$
to the space $L^\infty$ can be characterized via the infimum of the positive constant $\delta\in(0,\infty)$ in the
 John--Nirenberg inequality  (see \cite{JN})
\begin{equation}\label{1-1-b}
\sup _B
\frac{\left|\left\{x \in B:\left|f(x)-f_B\right|>\lambda\right\}\right|}
{|B|}
\leq e^{-\frac{\lambda}{\delta}} \quad \text { for  large} \  \lambda.
\end{equation}
More precisely, Garnett and Jones \cite{gj78} showed that
$ d \left(f,L^{\infty}\right)_{\mathop\mathrm{\,BMO\,}}\sim_n \delta(f),$
where
$$\delta(f):=\inf\left \{\delta\in(0,\infty):  \eqref{1-1-b} \
\text {holds}\right\}.$$
Here and throughout the article, the \emph{symbol} $|E|$ denotes the Lebesgue
measure of $E\subset \mathbb{R}^n$, and the \emph{symbol}
$A\sim_{p,q,r} D$  means  that there exist  positive constants
$C_1, C_2$, depending only on the subscripts $p,q,r,\ldots$,
such that $C_1 A\leq D\leq C_2 A$.
This remarkable result  has several important applications, as given  in
 \cite{gj78,j, j80}.
 For  details, we refer to  \cite{dsy, dsy2, cdlsy}  and the
references therein.

A similar problem was studied
by
Saksman and Soler i Gibert  \cite{ss}  concerning
distances to   $\mathrm{J}_s(\mathop\mathrm{\,bmo\,})$  in
the inhomogeneous Lipschitz space
$\Lambda_s=(\Lambda_s, \|\cdot\|_{\Lambda_s})$ of
smooth order $s\in(0,1]$. Here,  $\mathrm{J}_s(\mathop\mathrm{\,bmo\,})$ is
the image  of the space $\mathop\mathrm{\,bmo\,}$ under
the Bessel potential  $\mathrm{J}_s:=(I-\Delta)^{-\frac s2}$,
and  $\mathop\mathrm{b m o}$
is  an  inhomogeneous  variant of
$\mathop\mathrm{\,BMO\,}$ consisting   of all functions $f\in
\mathop\mathrm{\,BMO\,}$ with
\[ \|f\|_{\mathop\mathrm{\,bmo\,}}
 :=\|f\|_{\mathop\mathrm{\,BMO\,}}
+\sup_{k\in\mathbb{Z}^n}
\left[ \int_{k+[0,1)^n} |f(x)|^2\, dx \right]^{\frac 12}
<\infty.
\]
Also, recall that, for any $s\in(0,\infty)$,
the \emph{Lipschitz space}
$\Lambda_s$ on $\mathbb{R}^n$
is the Banach space of  all continuous
functions $f:\mathbb{R}^n\to\mathbb{R}$  such that
\begin{align*}
\|f\|_{\Lambda_s}:=
\|f\|_{L^\infty}+
\sup_{x\in\mathbb{R}^n,\ y\in(0,1]}
\frac{\Delta_r f(x,y)}{y^s}<\infty,
\end{align*}
where $r=\lfloor s\rfloor+1$, the \emph{symbol} $\lfloor s\rfloor$
denotes the \emph{largest integer not greater than} $s$,
\begin{equation} \label{1-3c}\Delta_r
f(x,y)=\sup_{h\in\mathbb{R}^n, |h|=y}
|\Delta_h^rf(x)|,\   x\in \mathbb{R}^n,\
\ y\in(0,\infty),\  r\in\mathbb{N},\end{equation}
with $\Delta_h^r$ being the $r$-th order symmetric difference operator,
defined recursively, by setting, for any $i\in\mathbb{N}$ and
$h\in \mathbb{R}^n$,
\begin{equation}\label{diff-eq}
\Delta_h(f)(x) :=
f\left(x+\frac h2\right)-f\left(x-\frac h2\right),\
\  \Delta^{i+1}_h:=\Delta^i_h(\Delta_h).
\end{equation}
It is well known that replacing
$r=\lfloor s\rfloor+1$ with any positive
integer $r>s$ in the definition of
$\|\cdot\|_{\Lambda_s}$  results in an
equivalent norm.
 In what follows,
we   fix the parameter  $s\in(0,\infty)$ and choose an integer $r>s$.

For any nonempty subset $E\subset \Lambda_s$, we denote
the \emph{closure} of $E$ under the topology
of $\Lambda_s$ by  $ \overline{E}^{\Lambda_s}$.
When  $E$  is not entirely contained
in  $\Lambda_s$, we  use a slight abuse of notation that
$$d\left(f, E\right)_{\Lambda_s}:=	
 d\left(f, E\cap
\Lambda_s\right)_{\Lambda_s}\   \text{and}\ \
\overline{E}^{\Lambda_s}
:=\overline{E\cap \Lambda_s}^{\Lambda_s}. $$

 One of the main results of  \cite{ss} can be  summarized as follows.
Let   $f\in\Lambda_s$.
Define $\varepsilon_{r,s}(f)$ to
be the infimum
of all $\varepsilon\in(0,\infty)$ such that
\begin{equation}
	\sup_{I\in\mathcal D} \frac{1}{|I|} \int_0^{\ell(I)}
 \left|\left\{ x\in I:\  \frac{\Delta_r f(x,y)}{y^s}>\varepsilon
\right\}\right|\frac{dy}{y}<\infty,\label{1-1-2} \end{equation}
where the \emph{symbol} $\mathcal D$ denotes the collection of all dyadic
cubes $I$ in $\mathbb{R}^n$ of edge length
$\ell(I)\leq 1$.
It is easily seen  that
\eqref{1-1-2} holds if and only if the measure
\[
d\gamma_{s,f,\varepsilon}(x,y)
:= \frac{\mathbf{1}_{S_r(s,f, \varepsilon)}
(x,y)\mathbf{1}_{[0, 1]}(y)\,dx\,dy}{y},\
(x,y)\in\mathbb{R}_+^{n+1},
\]
is a Carleson measure on $\mathbb{R}^{n+1}_+$, where
$\mathbb{R}_+^{n+1}$ denotes the upper half-space and
 \begin{align}\label{def:Sr}
S_r(s,f, \varepsilon):&=\left\{ (x, y)\in\mathbb{R}_+^{n+1}:
 \frac{\Delta_r f(x,y)}{y^s}>\varepsilon,\ x\in\mathbb{R}^n,\
y\in(0,1] \right\}.
\end{align}
Thus, $\varepsilon_{r,s}(f)$ can be interpreted as
the \emph{critical
index} for which   $\gamma_{s, f,\varepsilon}$ is a Carleson
measure whenever
$\varepsilon\in(\varepsilon_{r,s}(f),\infty)$.
Remarkably,   Saksman and Soler i Gibert
\cite{ss} proved   that
the  critical index $\varepsilon_{r,s}(f)$ characterizes
the distance   $ d(f,
\mathrm{J}_s(\mathop\mathrm{\,bmo\,}))_{\Lambda_s}$
from  $f\in\Lambda_s$  to $\mathrm{J}_s(\mathop\mathrm{\,bmo\,})$ in the space $\Lambda_s$
for any  $s\in(0,1]$. More precisely, they showed that,
if either $s\in(0,1)$ and $r = 1$ or  $s\in(0,1]$
and $r = 2$, then,
for any $f\in\Lambda_s$, let $\varepsilon_{r,s}(f)$ be as in
\eqref{1-1-2}. Then
\begin{equation}
 d(f,
\mathrm{J}_s(\mathop\mathrm{\,bmo\,}))_{\Lambda_s}\sim_{s,n,r}
\varepsilon_{r,s}(f). \label{1-3}
\end{equation}
In particular, this result
provides a  characterization
of  the closure of
$\mathrm{J}_s(\mathop\mathrm{\,bmo\,})$
in $\Lambda_s$:
\[ f\in\overline{\mathrm{J}_s
(\mathop\mathrm{\,bmo\,})}^{\Lambda_s}\iff
f\in\Lambda_s\  \text{and}\  \varepsilon_{r,s}(f)=0.\]
For further historical context and details,
we  refer to \cite{dsy, dsy2,ss}.
Especially, the original motivation of \cite{ss} was to
develop a method that allows one to extend the
results in \cite{ns} to higher dimensions.

Recently, we significantly extended  \eqref{1-3} in our
previous works \cite{dsy, dsy2} by using higher-order finite differences
and fractional semigroups, respectively. These developments provide new
characterizations of the distances
$ d\left(f, E\right)_{\Lambda_s}$ from  a function $f\in \Lambda_s$ to  various
 non-dense  subspaces $E\cap \Lambda_s$ of $\Lambda_s$
for the full range  $s\in(0,\infty)$.
The spaces  $E$ considered in \cite{dsy, dsy2} include the
space $\mathrm{J}^s(\mathop\mathrm{\,bmo\,})$ for  all
$s\in(0,\infty)$,
the Besov spaces $B_{p,q}^s$  and the Triebel--Lizorkin spaces
$F_{p,q}^s$  for all $s\in(0,\infty)$, and $p, q\in (0,
\infty]$,  the Besov-type spaces,
and  the Triebel--Lizorkin-type spaces.

For the convenience of the reader, we now summarize the main results from
\cite{dsy, dsy2} concerning these specific, well-known function spaces.
Assume that $s\in(0,\infty)$ and $r>s$ is a
given integer. Let $p \in(0,\infty)$ and $q \in(0,\infty]$.
Let the \emph{symbol} $\mathcal{C}_0$ denote the space of all
continuous functions $f:\mathbb{R}^n\to\mathbb{R}$
such that $\lim_{|x|\to\infty} f(x)=0$. In our first article \cite{dsy},
we used higher-order differences to characterize the distance in $\Lambda_s$, and
established the  following results:
\begin{itemize}
\item   For the space
$\mathrm{J}_s(\mathop\mathrm{\,bmo\,})$ and $f\in\Lambda_s$,
the equivalence \eqref{1-3} holds for the full range
$s\in(0,\infty)$.

\item For the Sobolev space $W^{1,p}$
and any $f\in \mathcal{C}_0\cap
\Lambda_1$,
\begin{align*}
 d(f, W^{1,p})_{\Lambda_s}
\sim_{s,p,n}
\inf \left\{ \varepsilon\in(0,\infty):\
\left\| \int_{\left\{y\in (0,1]: \frac{\Delta_2 f(x,y)}{y}>\varepsilon \right\}}
\frac{dy}{y}\right\|_{L^{\frac p2}}
<\infty \right\}.
\end{align*}

\item   For  the Besov space $B_{p,q}^s$
 and
$f\in \mathcal{C}_0\cap
\Lambda_s$,
\begin{align*}
&	
 d
(f, B_{p, q}^s)_{\Lambda_s}
\sim_{r, s,p,q, n}
\inf \left\{ \varepsilon\in(0,\infty):\
B_{p,q,\varepsilon}^s(f) <\infty\right\},
\end{align*}
where
\begin{equation*}
B_{p,q,\varepsilon}^s(f):= \left\|
\left\{  \int_{2^{-j-1}}^{2^{-j}} \left|
\left\{ x\in{\mathbb R}^n:\
 \frac{\Delta_r f(x,y)}{y^s}>\varepsilon
\right\} \right|\,\frac{dy}{y} \right\}_{j=0}^\infty
 \right\|_{\ell^{\frac qp}({\mathbb Z}_+)}.
\end{equation*}
\item  For  the Triebel--Lizorkin space
$F_{p,q}^s$ and
$f\in \mathcal{C}_0\cap
\Lambda_s$,
\begin{align*}
 d(f, F_{p, q}^s)_{\Lambda_s}
\sim_{r, s,p,q, n}
\inf \left\{ \varepsilon\in(0,\infty):\
F_{p, q,\varepsilon}^s(f) <\infty \right\},
\end{align*}
where
\[  F_{p, q,\varepsilon}^s(f):=
\left\| \int_{\left\{y\in [0,1]:\
 \frac{\Delta_r f(x,y)}{y^s}>\varepsilon\right\}}
\frac{dy}{y}\right\|_{L^{\frac pq}}.\]
\end{itemize}

Our second article \cite{dsy2}
characterizes the distance in $\Lambda_s$
 in terms of the
fractional heat semigroups $\{T_{\alpha, t}: t\in (0,\infty)\}$, $\alpha\in (0, \infty)$, which are defined
in a distributional sense by
\begin{align*} \mathcal{F}(T_{\alpha, t} f)(\xi)
=e^{-t|2\pi \xi|^{\alpha}} \mathcal{F}f(\xi),\
\xi\in\mathbb{R}^n.
\end{align*}
Here and throughout the article, the \emph{symbol}   $\mathcal{F}$ denotes the
classical \emph{Fourier transform} on $\mathbb{R}^n$,
defined, for any $f\in L^1$, as
\begin{align*}
	\mathcal{F}f(\xi)\equiv\widehat{f}(\xi)
:=\int_{\mathbb{R}^n}
	f(x)e^{-2\pi ix\cdot \xi}\,dx,\  \ \xi\in\mathbb{R}^n.
\end{align*}
Both the Fourier transform $\mathcal{F}$ and its inverse
$\mathcal{F}^{-1}$ extend to the space $\mathcal{S}' $ of
tempered distributions in the standard way.
For any $f\in \bigcup_{1\leq p\leq \infty} L^p$, define $$u_\alpha(x, t):=T_{\alpha, t}
f(x),\ \ x\in \mathbb{R}^n,\ \ t\in(0,\infty).$$
Let $r\in\mathbb{N}$ be such that $\alpha r>s$.
It is known that  $f\in\Lambda_s$ if and only if
there exists a constant $\lambda\in(0,\infty)$ such that the
estimate
\begin{equation}\label{2-1-eq:25}
\frac{|\partial_{n+1}^r u_\alpha(x,
t^\alpha)|}{t^{s-\alpha r}}\leq \lambda
\end{equation}
holds for all $x\in\mathbb{R}^n$ and $t\in (0, 1]$,
where $\partial_{n+1}:=\partial_t$.
For any $\varepsilon\in (0,\infty)$, let
\begin{align*} D_{\alpha,
r}(s,f,\varepsilon):=\left\{ (x,t)\in
\mathbb{R}^n\times (0,1]:\
\frac{|\partial_{n+1}^r u_\alpha(x, t^\alpha)|}{t^{s-\alpha r}}>\varepsilon
\right\}\end{align*}
be the set of all points $(x,t)\in\mathbb{R}^n\times (0,1]$
at which \eqref{2-1-eq:25} with $\varepsilon$ in place of
$\lambda$ fails. In our second article \cite{dsy2},
we used the fractional heat semigroup  to
establish the following results: Let $r\in\mathbb{N}$ be such that $\alpha r>s+3$.
 \begin{itemize}
 	\item For the space
 $\mathrm{J}_s(\mathop\mathrm{\,bmo\,})$ and any $f\in
 \Lambda_s$,
 	\begin{equation*}  d (f,
 \mathrm{J}_s(\mathop\mathrm{\,bmo\,}))_{\Lambda_s} \sim
 \inf\left\{ \varepsilon\in(0,\infty):\
 \mathrm{J}_{\alpha,r, s,\varepsilon}(f)
 <\infty\right\},\end{equation*}
 where \begin{equation*}
\mathrm{J}_{\alpha,r, s,\varepsilon}(f) :=
\sup_{I\in{\mathcal D}} \frac{1}{|I|} \int_0^{\ell(I)}
\left|\left\{ x\in I:\
\frac{|\partial_{n+1}^r u_\alpha (x, y^\alpha)|}{y^{s-\alpha r}}>\varepsilon\right\}\right|\frac{dy}{y}.\end{equation*}
 	\item For the Besov space $B_{p,q}^s$ with
 $p\in(0,\infty)$, $q\in(0,\infty]$, and
 for any
 	$f\in \mathcal{C}_0 \cap \Lambda_s$,
 	\begin{align*}
 		&	 d (f, B_{p, q}^s)_{\Lambda_s}
 		\sim \inf \left\{ \varepsilon\in(0,\infty):\
 B_{\alpha,r, p,q,\varepsilon}^s(f) <\infty\right\},
 	\end{align*}
 	where \begin{equation*}
 B_{\alpha,r, p,q,\varepsilon}^s(f):= \left\| \left\{
 \fint_{2^{-j-1}}^{2^{-j}} \left| \left\{ x\in\mathbb{R}^n:\
 \frac{| \partial_{n+1}^r u_\alpha (x, y^\alpha)|}{y^{s-\alpha r}}>\varepsilon \right\} \right|dy
 \right\}_{j=0}^\infty \right\|_{\ell^{\frac
 qp}(\mathbb{Z}_+)}.
\end{equation*}
 	\item For the Triebel--Lizorkin spaces $F_{p,q}^s$ with
 $p\in(0,\infty)$, $q\in(0,\infty]$, and
for any $f\in \mathcal{C}_0 \cap \Lambda_s$,
\begin{align*}
 &	 d (f, F_{p, q}^s)_{\Lambda_s} \sim \inf \left\{
 \varepsilon\in(0,\infty):\ F_{\alpha,r, p,
 q,\varepsilon}^s(f) <\infty\right\},
 	\end{align*}
 	where
 	$$ F_{\alpha,r, p, q,\varepsilon}^s(f):= \left\|
 \int_{\left\{y\in (0,1]:\
\frac{| \partial_{n+1}^r u_\alpha (x, y^\alpha) |}{y^{s-\alpha r}}
>\varepsilon
\right\}} \frac{dy}{y}
 \right\|_{L^{\frac pq}(\mathbb{R}^n, dx)}.$$
\end{itemize}

The current article
serves as a continuation of the article  \cite{dsy, dsy2}.  Our main
purpose is to characterize the distance
$d(f, E)_{\Lambda_s}$ from  $f\in \Lambda_s$ to
a non-dense subspace $E\subset \Lambda_s$ by using
a family of uniformly bounded convolution (i.e., multiplier)
operators  $\{T_{\ell,t}\}_{t\in(0,1]}$ on $L^\infty$
satisfying certain conditions, where $\ell\in\mathbb N$
is a fixed parameter satisfying $\ell>s/2$. Our goal is to establish
results analogous  to  those in \cite{dsy} with $r=2\ell$ and
replacing the finite differences $\Delta_rf(x,y)$
by the difference $f(x)-T_{\ell,y}f(x)$.

The convolution operators $T_{\ell,t}$ under consideration take the form
\begin{equation}
T_{\ell,t} f(x) :=\int_{\mathbb{R}^{n}}
  f(x-ty)\, d\mu (y),\ \  x\in\mathbb{R}^n, \
  t\in(0,\infty),\label{1-5-eq}\end{equation}
 where  $\mu$ is a finite Borel signed measure on
 $\mathbb{R}^n$. We assume that $\mu$  satisfies
 Assumption \ref{a1ss} below for a fixed integer $\ell>s/2$.

 \begin{assumption}
\label{a1ss}
(\emph{Basic conditions of $\mu$})
The finite Borel signed measure $\mu$ on
$\mathbb{R}^n$ in \eqref{1-5-eq}
satisfies
$$\mu(\mathbb{R}^n)=1\
\text{ and}\ \int_{\mathbb{R}^{n}} (1+|x|)\,d|\mu|(x)<\infty$$ and
its Fourier transform $\widehat{\mu}$, given
by setting
\begin{align*}
\widehat\mu(\xi):=\int_{\mathbb{R}^n}
e^{-2\pi ix\cdot \xi}\,d\mu(x),\ \xi\in\mathbb{R}^n,
\end{align*}
is an $(n+2)$-times continuously differentiable real-valued
 function on $\mathbb{R}^{n}$
satisfying
\begin{enumerate}[\rm (i)]
\item  there
exist a parameter $\gamma\in(0,\infty)$ and a constant $\delta\in(0,\infty)$ such that the function $\frac{|\xi|^\gamma}{1-\hat{\mu}(\xi)}$ is $n+1$ times continuously differentiable  on $B_0:=B(\mathbf{0},\delta)$;

\item there exists  a function $\zeta\in
C^{n+2}(\mathbb{R}^{n}\setminus \{\mathbf{0}\})$ such that
$\widehat \mu(\xi)=1-|\xi|^{2\ell} \zeta(\xi)$ for any
$\xi\in \mathbb{R}^{n}\setminus \{\mathbf{0}\}$ and
$|\nabla^i \zeta|\in L^1(B(\mathbf{0},1))$ for any
$i\in\{0,1,\ldots, n+2\}$, here and thereafter,
$B(\mathbf{0},1)=\{x\in\mathbb{R}^n:\  |x|\leq 1\}$ and
$\nabla:=(\frac{\partial}{\partial x_1},\ldots,\frac{\partial}{\partial x_n})$;
\item
there exist constants $k_0,C\in(0,\infty)$ such that
\begin{equation}\label{9-1}
\max_{0\leq i\leq n+2}
|\nabla^i \widehat\mu(\xi)|\leq C |\xi|^{-k_0}\
\text{whenever $\xi\in\mathbb{R}^{n}$ and $|\xi|\ge \frac
12$}.
\end{equation}
\end{enumerate}
\end{assumption}

In Assumption \ref{a1ss}, the parameters $\gamma$ and $\ell$
play the most important roles. To emphasize their
significance, we say that $\mu$ satisfies Assumption \ref{a1ss}
with constants $\ell$ and $\gamma$. Notice that Assumption \ref{a1ss} also
implies the inequality $\gamma + n > 2\ell$.

Here and in what follows, the notation $t\to 0^+$ means that
$t\in(0,\infty)$ and $t\to0$.
Under Assumption \ref{a1ss}, $\{T_{\ell, t}\}_{t\in(0,\infty)}$
forms an approximation to the identity, which, in particular,
implies  $\lim_{t\to 0^+}\|T_{\ell, t} f-f\|_\infty=0$ for
every $f\in\Lambda_s$.
  For convenience, we say $\{T_{\ell, t}\}_{t\in(0,\infty)}$
  is a family of convolution operators satisfying Assumption
  \ref{a1ss} with constants $\ell$ and $\gamma$  if each
  $T_{\ell,t}$ is of  the form \eqref{1-5-eq}
with  $\mu$ being a signed measure satisfying    Assumption
\ref{a1ss}.
 The main results of this article are described in the  next
 section.

Many approximations to the identity in analysis satisfy
Assumption \ref{a1ss}. We  now present  a few  examples
of convolution operators $T_{\ell, t}$  satisfying Assumption
\ref{a1ss}.

\begin{example} Let $\ell$ be as in Assumption \ref{a1ss} and
$t\in(0,\infty)$.
\begin{itemize}
\item[\rm (i)]
The $2\ell$-th order ball average operators
are defined by setting, for any  $f\in L_{\text{loc}}^1$ and $x\in\mathbb{R}^n$,
\begin{equation}\label{1:edu2}
	B_{\ell,t} (f)(x):=\frac{-2}{\binom{2\ell}{\ell} }
	\sum_{j=1}^\ell (-1)^j \binom {2\ell}{\ell-j} B_{jt}
f(x),
\end{equation}
where
$$ B_t
f(x):=\frac{1}{|B(\mathbf{0},1)|}\int_{B(\mathbf{0},1)}
f(x+t z)\, dz.$$
By Lemma \ref{lem-4-3} in this article,
$\{B_{\ell,t}\}_{t\in(0,\infty)}$ is a family of convolution
operators satisfying  Assumption \ref{a1ss} with
$\gamma=2\ell$.

\item[\rm (ii)]  The $2\ell$-th order  average operators
over spheres  are defined by setting, for any  $f\in L_{\text{loc}}^1$ and $x\in\mathbb{R}^n$,
\begin{equation*}
S_{\ell,t} (f)(x):=\frac{-2}{\binom{2\ell}{\ell} }
\sum_{j=1}^\ell (-1)^j \binom {2\ell}{\ell-j} S_{jt} f(x),
\end{equation*}
where
$$ S_t f(x):=\frac{1}{\sigma(\mathbb{S}^{n-1})}
\int_{\mathbb{S}^{n-1}} f(x+t z)\, d\sigma(z),$$
and the \emph{symbol}  $d\sigma$ denotes the surface Lebesgue measure on the
unit sphere $\mathbb{S}^{n-1}\subset \mathbb{R}^n$.
According to \cite[Lemmas 3.3, 3.4, and 3.5]{dd},
$\{S_{\ell,t}\}_{t\in(0,\infty)}$ is a family of convolution
operators satisfying  Assumption \ref{a1ss} with
$\gamma=2\ell$.

\item[\rm (iii)] Let
\begin{align*}
\varphi_{\ell}(x):=\begin{cases} |x|^{2\ell-n}\ \ \
&\text{if $n$ is odd,}\\
|x|^{2\ell-n}\log|x|\ &\text{if $n$ is even} \end{cases}
\end{align*}
be the surface splines  on $\mathbb{R}^n$ (a very important
class of radial basis functions  used frequently  for
scattered data interpolation and approximation in multiple
dimensions).
Note that the kernel $\varphi_{\ell}$ is not even
integrable on $\mathbb{R}^n$. However, using the techniques
developed in \cite{bd, BDL, BuhmJAT}, one can prove that
 there exists a finite set  of numbers $\{a_j:\
 j\in\mathbb{Z}^n,\  |j|\leq M\}$ in $ \mathbb{R}$ with
 $M=M_\ell$  such that, for any
$x\in\mathbb{R}^n$,
\[ T_{\ell, t} f(x):=\int_{\mathbb{R}^n}
f(x-ty)\left[\sum_{|j|\leq M} a_j \varphi_\ell(y-j)\right] \,dy\]
defines a family of convolution operators
satisfying  Assumption \ref{a1ss}.
\end{itemize}
\end{example}
More examples of convolution operators satisfying  Assumption
\ref{a1ss} can be found in  \cite{bd,dd,BDL}.

The remainder of this article is organized as follows. In
Section~\ref{sec:2}, we summarize  the main results of this
article along with relevant background, using minimal symbols.
In particular, we formulate in this section  our main results
more precisely  for several classical function spaces,
including Sobolev, Besov, Triebel--Lizorkin, and Besov-type
spaces.

In Section~\ref{sec:3}, we describe in detail a unified
general framework within which our main results are
established.
These results are precisely formulated  in
Theorems~\ref{thm-2-66} and \ref{thm-7-11} in this section.
 The framework was first introduced in \cite{dsy}. In this
 setting,   a function subspace $V\subset \Lambda_s$ of smooth
order $s\in(0,\infty)$ is  referred to as   the
\emph{Daubechies $s$-Lipschitz $X$-based space}, which  is
defined via   Daubechies wavelet
expansions and  a given  quasi-normed
lattice $X$ of function sequences.

Sections~\ref{sec:4}--\ref{oijjl2} are devoted to the proofs
of our  main results within the general framework. Given the
length and the complexity of the arguments, the proofs  are
divided across multiple sections. A key technical tool is the
family of higher-order ball average operators $B_{\ell,t}$,
as in \eqref{1:edu2}. More specifically,
Section~\ref{sec:4} collects several useful results from our
earlier article \cite{dsy}, which are used repeatedly in the
current proofs.  In Section~\ref{oijjl}, we prove
Theorem~\ref{thm-2-66} for the special case of the ball
average operators, i.e., when $T_{\ell, t} = B_{\ell, t}$.
This proof relies on three major technical propositions, all
established within that section. Section~\ref{sec:6} then
presents the proof of Theorem~\ref{thm-7-11} in the ball
average case, based on  the propositions established  in
Section~\ref{oijjl}.
The proofs of Theorems \ref{thm-2-66} and \ref{thm-7-11} for
general convolution operators are given in
Section~\ref{oijjl2}. These proofs rely on the results already
proven for ball average operators in Sections~\ref{oijjl} and
\ref{sec:6}, along with several additional technical lemmas
and propositions, which are also  proven in
Section~\ref{oijjl2}.

Finally, in Section~\ref{sea8}, we show how the
results obtained in Sections~\ref{sec:3}, \ref{sec:4},
\ref{oijjl}, \ref{sec:6}, and \ref{oijjl2}
apply to various classical function spaces. In these
cases, it remains to verify that the corresponding spaces
satisfy the assumptions required in our general framework,
which has been done largely
in our earlier article \cite{dsy}.

We end this section with  some
conventions on symbols.
Throughout this article,
since we work in $\mathbb{R}^n$,
we omit the underlying space $\mathbb{R}^n$
in all the related symbols whenever
there is no risk of ambiguity.
Let $\mathbb{N}:=\{1,2,\ldots\}$
and $\mathbb{Z}_+:=\mathbb{N}\cup\{0\}$.
We use $\mathbf{0}$ to denote the
\emph{origin} of $\mathbb{R}^n$. All
functions on $\mathbb{R}^n$ and
subsets of $\mathbb{R}^n$ are
assumed to be  Lebesgue measurable.
Given a set $E \subset \mathbb{R}^n$, we denote its characteristic
function by $\mathbf{1}_E$.
For any measurable set $E \subset \mathbb{R}^n$ with $|E| <
\infty$ and any locally integrable function $f \in
L^1_{\mathrm{loc}}$, we define the average of $f$ over $E$ by
$f_E=\fint_Ef(x)\,dx:=
\frac{1}{|E|}\int_{E}f(x)\,dx$.
Recall that the \emph{upper half-space $\mathbb{R}^n \times (0,
\infty)$} is denoted by $\mathbb{R}_+^{n+1}$. For any $x \in \mathbb{R}^n$
and $r \in(0,\infty)$, let $B(x, r) := \{y \in \mathbb{R}^n :
|x - y| < r\}$. We write $\mathbb{B}$ for the collection of
all Euclidean balls $B(x, r)$ with $x \in \mathbb{R}^n$ and $r
\in (0, \infty)$. For any $\alpha \in(0,\infty)$ and any ball
$B := B(x_B, r_B)$, we write $\alpha B := B(x_B, \alpha r_B)$.
We use the letter $C$ to denote a general positive constant,
which may vary from line to line but may depend on parameters
indicated by subscripts. A constant $C$ is said to be
inessential if it depends only on $n$, $s$, and other
negligible parameters, such as $\ell$ and the regularity of
the wavelets.
The \emph{symbol} $f \lesssim g$ means that $f \leq Cg$ for some
constant $C \in(0,\infty)$. If both $f \lesssim g$ and $g
\lesssim f$ hold, we write $f \sim g$. If $f \leq Cg$ and $g =
h$ or $g \leq h$, we write $f \lesssim g = h$ or $f \lesssim g
\leq h$, respectively. For a finite set $A$, we denote its
cardinality by $\sharp A$.
For any
$\kappa:=(\kappa_1,\ldots,\kappa_n)\in\mathbb Z_+^n$ and
$x:=(x_1,\ldots,x_n)\in\mathbb{R}^n$, let
$|\kappa|:=\kappa_1+\cdots+\kappa_n$,
$x^\kappa:=x_1^{\kappa_1}\cdots x_n^{\kappa_n}$, and
$\partial^\kappa:=(\frac{\partial}{\partial
x_1})^{\kappa_1}\cdots(\frac{\partial}{\partial x_n})^{\kappa_n}$.
Finally, in all proofs we
consistently retain the symbols introduced in the original theorem (or related statement).

\section{Summary of Main Results}\label{sec:2}

Let $\mu$ be a  fixed  Borel signed measure on $\mathbb{R}^n$
satisfying Assumption \ref{a1ss} with constants $\ell$ and
$\gamma$, where $\ell\in \mathbb N$, $\ell>s/2$,
$\gamma\in(0,\infty)$, and $\gamma+n>2\ell$.  Let $\{T_{\ell,
t}\}_{t\in(0,\infty)}$ be the family of convolution
operators   as in \eqref{1-5-eq}. Our goal is to
characterize the distance
$d(f, E)_{\Lambda_s}$ from a function $f\in
\Lambda_s$ to a non-dense subspace $E\subset \Lambda_s$ via
the difference $f(x)-T_{\ell, t} f(x)$, $x\in\mathbb{R}^n$,
$t\in(0,1]$. Our main problem can be described as follows.

Let the \emph{symbol}  $\mathcal{C}$ denote the space of all
continuous functions $f:\mathbb{R}^n\to\mathbb{R}$.
First, under Assumption \ref{a1ss},   it can be shown that
   a function
$f\in \mathcal{C}\cap L^\infty$
belongs to the space $\Lambda_s$
if and only if  there exists a  constant
$\alpha\in(0,\infty)$  such that
\begin{equation}\label{2-1-eq}
\frac{|f(x)-T_{\ell, t} f(x)|}{t^s}\leq
 \alpha\ \text{ for all $x\in\mathbb{R}^n$ and
 $t\in(0,1]$}.\end{equation}
We denote by the \emph{symbol}  $\alpha_{\ell,s}(f)$ the least such constant.
 Next, for any $f\in \Lambda_s$ and $0<\varepsilon<
\alpha_{\ell,s}(f)$,  let
\begin{equation}\label{def:Eell}
E_{\ell}(s,f,\varepsilon):=\left\{ (x,t)\in
\mathbb{R}^n\times (0,1]:\
\frac{|f(x)-T_{\ell,t} f(x)|}{t^s} >\varepsilon \right\}
\end{equation}
 be the set  of all points $(x,t)$ at which \eqref{2-1-eq} with
 $\varepsilon$ in place of $\alpha$ fails.
  To quantify the size of this set,
we introduce a class  of extended nonnegative valued
\emph{admissible set  functions}
$\nu$ on the Borel $\sigma$-algebra
$\mathcal{B}(\mathbb{R}^n\times [0, 1])$
such that  $\nu(\emptyset)=0$ and
$\nu(E_1)\leq \nu(E_2)$ whenever $E_1,
E_2\in \mathcal{B}(\mathbb{R}^n\times
[0, 1])$ and $E_1\subset E_2$.
Given  each admissible function $\nu$, we define
$$
\varepsilon_{\ell,s,\nu}(f):=\inf\left\{\varepsilon\in(0,\infty):\
\nu(E_{\ell}(s,f,\varepsilon))<\infty\right\}.$$
That is, $\varepsilon_{\ell,s,\nu}(f)$ is the
\emph{critical index} for which
$\nu(E_{\ell}(s,f,\varepsilon))<\infty$ for every
$\varepsilon>\varepsilon_{\ell,s,\nu}(f)$.
Our main question can be stated as in \cite{dsy,dsy2}:
\emph{What conditions should be imposed on
a subspace $E$ of $ \Lambda_s$  to guarantee the
existence of  an admissible function $\nu$ such
that, for any $f\in \Lambda_s$,  the distance
$d(f, E)_{\Lambda_s}$ can be characterized
by  the critical index
$\varepsilon_{\ell,s,\nu}(f)$?}

We give a partial answer to this question  in a unified
framework, showing that under certain conditions
on a given subspace $E\subset \Lambda_s$, there always
exists  an admissible function $\nu$ which can be expressed
explicitly such that
$\varepsilon_{\ell,s,\nu}(f)\sim d(f, E)_{\Lambda_s}$.
Our general result applies to  a broad  class of subspaces
$E\subset \Lambda_s$, including intersections of $\Lambda_s$
with Sobolev,  Besov,  Triebel--Lizorkin, and
Besov-type spaces.
For reader's convenience, we summarize our results for  these
specific function spaces  as follows:
assume that $s\in(0,\infty)$.
 \begin{itemize}
 	\item   For the space
 $\mathrm{J}_s(\mathop\mathrm{\,bmo\,})$ and any  $f\in
 \Lambda_s$,
 	\begin{equation*} 	
  d(f,
 \mathrm{J}_s(\mathop\mathrm{\,bmo\,}))_{\Lambda_s} \sim
 \inf\left\{ \varepsilon\in(0,\infty):\   J_{\ell,
 s,\varepsilon}(f) <\infty\right\},\end{equation*}
 where \begin{equation*}
J_{\ell, s,\varepsilon}(f) := \sup_{I\in\mathcal D} \frac{1}{|I|} \int_0^{\ell(I)} \left|\left\{ x\in I:\
\frac{|f(x)-T_{\ell,t} f(x)|}{t^s} >\varepsilon \right\}\right|\frac{dt}{t}.\end{equation*}

 	\item   For  the Besov space $B_{p,q}^s$ with
 $p\in(0,\infty)$, $q\in(0,\infty]$, and
 for any	$f\in \mathcal{C}_0 \cap \Lambda_s$,
 	\begin{align*}
 		&	d(f, B_{p,
 q}^s)_{\Lambda_s}
 		\sim \inf \left\{ \varepsilon\in(0,\infty):\
 B_{\ell, p,q,\varepsilon}^s(f) <\infty\right\},
 	\end{align*}
 	where \begin{equation}\label{1-8aq}
 B_{\ell, p,q,\varepsilon}^s(f):= \left\|  \left\{
 \fint_{2^{-j-1}}^{2^{-j}} \left| \left\{ x\in\mathbb{R}^n:\
\frac{|f(x)-T_{\ell,t} f(x)|}{t^s} >\varepsilon  \right\} \right|dt
\right\}_{j=0}^\infty \right\|_{\ell^{\frac qp}(\mathbb{Z}_+)}.
\end{equation}
 	\item  For  the Triebel--Lizorkin spaces $F_{p,q}^s$
 with  $p\in(0,\infty)$, $q\in(0,\infty]$, and for any
 	$f\in \mathcal{C}_0 \cap \Lambda_s$,
 	\begin{align*}
 		&	d(f, F_{p,
 q}^s)_{\Lambda_s} \sim \inf \left\{
 \varepsilon\in(0,\infty):\ F_{\ell, p, q,\varepsilon}^s(f)
 <\infty\right\},
 	\end{align*}
 	where
 	\[  F_{\ell, p, q,\varepsilon}^s(f):=  \left\|
 \int_{\big\{t\in (0,1]:\
\frac{|f(x)-T_{\ell,t} f(x)|}{t^s} >\varepsilon \big\}} \frac{dt}{t}\right\|_{L^{\frac pq}(\mathbb{R}^n, dx)}.\]
 	
 	\end{itemize}

 As a direct application of Theorems \ref{thm-2-66} and
\ref{thm-7-11},  we can
  describe the closures $\overline{V \cap
  \Lambda_s}^{\Lambda_s}$ of various classical function spaces
  $V$   with respect to the topology of $\Lambda_s$.
For instance, in the case of the Besov space $B^s_{p,q}$, our
characterizations can be stated as follows:  Let
$s\in(0,\infty)$, $p\in(0,\infty]$, $q\in(0,\infty]$, and
$f\in \Lambda_s$.

\begin{itemize}
 		\item  If $p\in(0,\infty)$, then
 		$f\in\overline{B^s_{p,q}\cap\Lambda_s
 		}^{\Lambda_s}$
 		if and only if
 		 $B_{\ell, p,q,\varepsilon}^s(f)<\infty$ for any
 $\varepsilon\in(0,\infty)$ and
 		\[	
 \lim_{k\in\mathbb{Z}^n,\;|k|\rightarrow\infty}\left|		
 \int_{\mathbb{R}^n}\varphi(x-k)f(x)\,dx\right|=0,\]
 		where  $B_{\ell, p,q,\varepsilon}^s(f)$ is as in \eqref{1-8aq} and $\varphi$ is the father wavelet in  a
 Daubechies wavelet system of regularity
 		 $L>\max\{s,n(\max\{\frac{1}{p},1\}-1)-s\}$.
	
 		\item If $p=\infty$, then, for any $j\in\mathbb Z_+$
		and $\varepsilon\in(0,\infty)$, set
		\begin{align}\label{3-5-eq}
		E_{\ell,j}(s,f, \varepsilon):&=\left\{
		(x, t)\in\mathbb{R}_+^{n+1}:\
		\frac{|f(x)-T_{\ell,t} f(x)|}{t^s} >\varepsilon,\
		t\in(2^{-j-1},2^{-j}]\right\}.
		\end{align}
 		Then $f\in\overline{B^s_{\infty,q}
 		}^{\Lambda_s}$
 		if and only if
  		$$
 		\sharp\{j\in\mathbb Z_+:\ E_{\ell,j}(s, f,
 \varepsilon)\neq\emptyset\}<\infty,\ \forall\,
 \varepsilon\in(0,\infty).
 		$$
 	\end{itemize}

The proofs of these results are fairly non-trivial and
technically involved. The methods used in \cite{ns, dsy} do
not appear to extend directly  to the case of convolution
operators. To address this, we introduce a new approach based
on higher-order ball average operators and  several sharp
pointwise estimates that relate convolution operators to
wavelet expansions and finite differences.

In fact, the main results of this article are formulated in the
unified framework developed in \cite{dsy}. Given a quasi-normed
lattice $X$ of function sequences, Definitions \ref{Debqfs} and
\ref{asdfs} associate with each $s\in(0,\infty)$, through
Daubechies wavelet expansions, a function space $V$, called the
\emph{Daubechies $s$-Lipschitz $X$-based space}. The classical
function spaces discussed in Section \ref{sec:2} are recovered as
particular cases of this construction. Thus, the corresponding
distance and closure descriptions follow directly from the general
theorems. The precise assumptions and the full formulation of the
framework are given in Section \ref{sec:3}.

Finally, we point out that the proofs   make full use
of the wavelet   and   difference characterizations
of  function spaces under consideration.  For the classical Besov and
Triebel--Lizorkin spaces, we refer to the wavelet characterizations
in \cite{Me92,t06,t08,t10} and the difference characterizations in
\cite{T83,t92,T20}. The corresponding wavelet and difference
characterizations of  Besov-type and Triebel--Lizorkin-type
spaces are given in \cite{ysy10,lsuyy12,s011,ht23,syy,FSyy} and
\cite{s08,ysy10,s011,hs20,h22}, respectively.
Furthermore, besides the function spaces treated in Section \ref{sec:2}, the general
results of this article apply to all cases where the corresponding wavelet-type
characterization fulfills the assumptions of the framework.

\section{Framework and General Results}\label{sec:3}

Before proceeding, let us briefly review
the Daubechies wavelet system on
$\mathbb{R}^n$ and related facts.
According to \cite[Sections~3.8 and 3.9]{Me92},
for any integer  $L>1$
there exist functions
$\varphi,\psi_l\in C_{\mathrm{c}}^L$ with
$l\in\{1,\ldots, 2^{n}-1\}=:\mathcal{N}$
such that,
for any $\kappa\in\mathbb{Z}_+^n$ with
$|\kappa|\le L$,
\begin{align}
\int_{\mathbb{R}^n}\psi_{l}(x)x^\kappa\,dx=0,\
\forall\, l\in \mathcal{N}\label{3-1-eq}
\end{align}
and the union of both
\begin{align}\label{fanofn}
\Phi:=\left\{\varphi_k(x):=\varphi(x-k):\
k\in \mathbb Z^n\right\}
\end{align}
and $$
\Psi:=\left\{ \psi_{l,j,k}(x):=2^{\frac{jn}2}
\psi_l (2^jx-k):l\in \mathcal{N},\
j\in \mathbb Z_+,\ k\in\mathbb Z^n\right\}
$$
forms  an orthonormal basis of $L^2$.
The system  $\Phi\cup \Psi$
is called the \emph{Daubechies wavelet system
of regularity $L$}
on $\mathbb{R}^n$.
We index this system as usual   via dyadic
cubes as follows.
For any $j\in \mathbb{Z}_+$, let the \emph{symbol}  $\mathcal{D}_j$
denote the class of all
dyadic cubes in $\mathcal{D}$ with edge lengths
$2^{-j}$.
Let $\Omega:=\Omega_0\cup\Omega_1$, where
$\Omega_0:=\{0\}\times \mathcal{D}_0$ and
$\Omega_1:= \mathcal{N}\times \mathcal D$.
For any $\omega=(0, I)\in\Omega_0$ with
$I=k+[0,1)^n\in \mathcal{D}_0$, let
$
\psi_\omega(\cdot):=\varphi(\cdot-k),
$
while, for  any  $\omega=(l_\omega,
I_\omega)\in\Omega_1$
with $l_\omega\in\mathcal{N}$
and $I_\omega=2^{-j} ( k+[0,1)^n) \in\mathcal
D_j$, let
$
\psi_{\omega}(\cdot):=2^{\frac{jn}2}
\psi_{l_\omega}(2^j \cdot-k).
$
For any $\omega\in\Omega$ and
$f\in L^1_{\mathrm{loc}}$ (the set of all locally
integrable functions on $\mathbb{R}^n$), let
$$\langle f,\psi_{\omega}\rangle:=
\int_{\mathbb{R}^n} f(x) \overline{\psi_\omega(x)}\, dx.$$
Throughout this article, we fix a Daubechies wavelet
system
$\Phi\cup \Psi$  with large regularity $L$.

The definition of the function space $V$ in
our framework also requires the concept of
quasi-normed lattice of function sequences,
which we now  introduce.
We denote by the \emph{symbol}  $\mathscr M$ the
set of all measurable functions  $f:
\mathbb{R}^n\to \mathbb{R}\cup\{\pm\infty\}$
that are finite almost everywhere  on
$\mathbb{R}^n$ and by  $\mathscr{M}_{\mathbb{Z}_+}$
the set of all sequences $	\{f_j\}_{j\in\mathbb{Z}_+}$
of functions in $\mathscr M$.  We use
boldface letters $\mathbf G, \mathbf F,\ldots$
to denote elements in $\mathscr{M}_{\mathbb{Z}_+}$.
For any
given  $\alpha\in \mathbb{C}$
and $\mathbf F:=\{f_j\}_{j\in\mathbb{Z}_+},\mathbf
G:=\{g_j\}_{j\in\mathbb{Z}_+}
\in \mathscr{M}_{\mathbb{Z}_+}$, define
$|\mathbf{F}|:=\{| f_j|\}_{j\in\mathbb{Z}_+},\
\alpha \mathbf F:=\{\alpha f_j\}_{j\in\mathbb{Z}_+}$,
and
$\mathbf F\pm \mathbf G:=
\{f_j\pm g_j
\}_{j\in\mathbb{Z}_+}.$
Also, we write $\mathbf{F}\leq \mathbf {G}$
if, for  any $j\in\mathbb{Z}_+$,
$f_j\leq g_j$  almost everywhere on $\mathbb{R}^n$.
We define the \emph{left shift $\textnormal{Sh}_L$} and
the \emph{right shift} $\textnormal{Sh}_R$ on the space
$\mathscr{M}_{\mathbb{Z}_+}$
as follows: for any $\mathbf{F}:=\{f_j\}_{j\in\mathbb{Z}_+}
\in\mathscr{M}_{\mathbb{Z}_+}$,
$
\textnormal{Sh}_L\left(\mathbf{F}\right)
:=\{f_{j+1}\}_{j\in\mathbb{Z}_+}
$ and $
\textnormal{Sh}_R\left(\mathbf{F}\right)
:=\{f_{j-1}\}_{j\in\mathbb{Z}_+}, $
where $f_{-1}:=0$.

\begin{definition}\label{Debqfs}
Let $\|\cdot\|_X:
\mathscr{M}_{\mathbb{Z}_+}\to [0,\infty]$ be
an extended-valued  quasi-norm
defined   on the entire space
$\mathscr{M}_{\mathbb{Z}_+}$ satisfying
that  $\|\mathbf F\|_X\leq \|\mathbf{G}\|_X$
whenever $\mathbf{F},\mathbf{G}\in
\mathscr{M}_{\mathbb{Z}_+}$ and
$|\mathbf{F}|\leq |\mathbf{G}|$.
Let the \emph{symbol}  $X$ denote the  space of all function
sequences $ \mathbf{F}\in
\mathscr{M}_{\mathbb{Z}_+}$ such that
$\|\mathbf{F}\|_X<\infty$.
We call
$X=(X,\|\cdot\|_X)$  a \emph{quasi-normed
lattice
of function
sequences} if it satisfies   the following
two conditions:
\begin{itemize}
\item[\rm (i)]
there exists a positive constant $C$ such
that,
for any $\mathbf{F}\in X$,
$$ \left\|	\textnormal{Sh}_L\left(\mathbf{F}\right)
\right\|_X+ \left\|	\textnormal{Sh}_R\left(\mathbf{F}\right)
\right\|_X\leq C \left\|\mathbf{F}\right\|_X. $$
\item[\rm (ii)]
for any bounded function $f:\mathbb{R}^n\to
\mathbb{R}$ with compact support,
$\{f, 0,0,\ldots\}\in X$.
\end{itemize}
\end{definition}

The function space with smooth order $s\in(0,\infty)$ in
our general framework is called  the
\emph{Daubechies $s$-Lipschitz $X$-based space}.
It  is  defined below through the Daubechies
wavelet expansions and  a given quasi-normed
lattice $X$ of function sequences.

\begin{definition}\label{asdfs}
Let $X$ be a quasi-normed lattice
of function sequences. Let $s\in(0,\infty)$. Assume that
 the regularity $L$ of the \emph{Daubechies wavelet
 system}  is strictly  bigger than $s$. Then the
\emph{Daubechies $s$-Lipschitz $X$-based space}
$\Lambda_X^{s}$ is defined
to be the set of
all functions $f\in \Lambda_{s}$ such that
$$
\|f\|_{\Lambda_X^{s}}:=\left\|\left\{
\sum_{\omega\in \Omega,I_\omega\in\mathcal{D}_j}
|I_\omega|^{-\frac sn-\frac 12}\left|\langle
f,\psi_{\omega}\rangle\right|\mathbf{1}_{I_\omega}
\right\}_{j\in\mathbb{Z}_+}
\right\|_{X}<\infty.
$$
\end{definition}

Several remarks are in order.
\begin{remark}
Many classical function spaces, including those
aforementioned function spaces, are
\emph{Daubechies s-Lipschitz $X$-based spaces}
associated with  some  quasi-normed lattice
$X$ of function sequences, according to
the usual  wavelet characterizations of these spaces. See
Section \ref{sea8} for  details.
\end{remark}

\begin{remark}\label{rem-3-4} In Definition \ref{asdfs},
the space
$\Lambda_X^{s}$ formally depends  on a
particular  choice of the  wavelet
 systems.  However,  most  function spaces in analysis that
 admit  wavelet characterizations can also be equivalently
 defined  through alternative tools such as finite differences
 and semigroup methods. In such cases,  any
 Daubechies wavelet
 system with  sufficient regularity may be used in their
 wavelet characterization. Therefore, for the validity of our
 main results  for these function spaces, we may always fix  a
 wavelet system with sufficiently large regularity $L$.
\end{remark}

We are now in a position to formulate the  main results in the
general setting.  For simplicity, we adopt the following
symbol for the remainder of this section:
\begin{itemize}
\item  $X$ is  a quasi-normed lattice
of function sequences,  and $\Lambda_X^{s}$ is the
Daubechies $s$-Lipschitz $X$-based space for a fixed
$s\in(0,\infty)$;
\item the \emph{symbol}  $L$ denotes the regularity  of the Daubechies wavelet
system $\{\psi_\omega\}_{\omega\in\Omega}$;
\item $\mu$ is a  fixed  Borel signed measure on
$\mathbb{R}^n$ satisfying Assumption \ref{a1ss}  with integer
$\ell>\frac s2$ and constant $\gamma\in(0,\infty)$, and
$\{T_{\ell, t}\}_{t\in(0,\infty)}$ is  the family of
convolution  operators   as in \eqref{1-5-eq}.
\end{itemize}
For any $f\in\Lambda_s$ and $\varepsilon\in(0,\infty)$, we also
define
\begin{align}\label{3-5eq}
V_0(s, f, \varepsilon):=
\{ I\in\mathcal D_0:\
|\langle f, \psi_{(0, I)}\rangle
|
>\varepsilon \}
\end{align}
and, for any $j\in\mathbb{Z}_+$, let
$E_{\ell,j}(s,f, \varepsilon)$ be as in \eqref{3-5-eq}.
These assumptions and symbols  are understood and are not
repeated in the following statements.

For simplicity, we refer to $\mu, s, \ell, L, n$ and the
positive constant $C$ in Definition \ref{Debqfs} as the \emph{framework
parameters}. The framework parameters also include the
parameter $\theta$ and the implicit positive constant $C$ in
Assumption \ref{a1} below if assumed as well as the general positive
constant $C$ in Definition \ref{Debqf2s} below if Assumption
II below is assumed. Most implicit constants in this article
depend on these framework parameters.

The formulation of  our first main  result requires the
following
assumption for   the  given quasi-normed
lattice $X$ of function sequences.

\begin{assumption}\label{a1} (\emph{Doubling condition of
$X$})
There exist positive constants $\theta$ and $C$
such that,
for any sequence $\{B_{k,j}\}_{k\in
\mathbb N,j\in\mathbb Z_+}\subset \mathbb{B}$
of Euclidean balls in $\mathbb{R}^n$, one has
\begin{align*}
\left\|\left\{ \left[\sum_{k\in\mathbb N}
\mathbf{1}_{2 B_{k,j}}\right]^\theta
\right\}_{j\in\mathbb Z_+}\right
\|_{X}
\le C\left\|\left\{ \left[
\sum_{k\in\mathbb N}\mathbf{1}_{B_{k,j}}\right]^\theta
\right\}_{j\in\mathbb Z_+}\right\|_{X}.
\end{align*}
\end{assumption}

\begin{remark}
As pointed out in
\cite[Remark 3.11]{dsy2}, from Assumption \ref{a1}
(Doubling condition of $X$), it follows that, for
any $\beta\in(1,\infty)$
and any
 sequence $\{B_{k,j}\}_{k\in
\mathbb N,j\in\mathbb Z_+}$ in $\mathbb{B}$
of Euclidean balls in $\mathbb{R}^n$, one has
\begin{align*}
\left\|\left\{ \left[\sum_{k\in\mathbb N}
\mathbf{1}_{\beta B_{k,j}}\right]^\theta
\right\}_{j\in\mathbb Z_+}\right
\|_{X}
\le C
^{\lceil\log_2\beta\rceil}\left\|\left\{ \left[
\sum_{k\in\mathbb N}\mathbf{1}_{B_{k,j}}\right]^{\theta}
\right\}_{j\in\mathbb Z_+}\right\|_{X},
\end{align*}
where the \emph{symbol} $\lceil\log_2\beta\rceil$ denotes the smallest integer not less than $\log_2\beta$.
\end{remark}

\begin{theorem}\label{thm-2-66}
Assume that $L\ge n+\gamma$, $\mu$ satisfies Assumption \ref{a1ss},
and  $X$  satisfies  Assumption
\ref{a1} for some constant $u\in(0,\infty)$.
Then, for any $f\in\Lambda_s$,
\begin{align*}
 d\left(f,
\Lambda_X^{s}\right)_{\Lambda_s}
\sim \varepsilon_{X}^0f+\varepsilon_{X}f,
\end{align*}
where \begin{align}
\varepsilon_{X}^0f:&=
\inf\left\{\varepsilon\in(0,\infty):\  \left\|\left(
\sum_{I\in V_0(s, f, \varepsilon)}
\mathbf{1}_{I}\right) e_0
\right\|_{X}<\infty\right\}\label{4-6-1}
\end{align}
with $e_0 := (1, 0, 0, \ldots)$ (i.e., a sequence with the first
entry being $1$ and all others $0$),
\begin{align*}
\varepsilon_{X}f:&=
\inf\left\{\varepsilon\in(0,\infty):\
\left\|\left\{ \left|\int_{0}^1
\mathbf{1}_{E_{\ell,j}(s,f, \varepsilon)}
(\cdot,t)\,\frac{dt}{t}
\right|^u\right\}_{j\in\mathbb Z_+}
\right\|_{X}<\infty\right\},
\end{align*}
and the positive equivalence constants depend only on the
framework parameters.
\end{theorem}

It is worth noticing that the  regularity assumption on   the
wavelet system in Theorem~\ref{thm-2-66} and Theorem
\ref{thm-7-11} below is by no means  sharp. To avoid technical
 complications, we do not pursue the question of optimality in
 this article, as it is not essential for applications for the
 reasons stated in Remark~\ref{rem-3-4}.

As a  corollary  of Theorem~\ref{thm-2-66},
we immediately obtain the following characterization of the
closure $\overline{\Lambda_X^{s}}^{\Lambda_s}$ of
$\Lambda_X^{s}$ under Assumptions \ref{a1ss} and \ref{a1}.

\begin{corollary}\label{ppqq}
Assume that $L\ge n+\gamma$, $\mu$ satisfies Assumption \ref{a1ss},
and  $X$  satisfies  Assumption
\ref{a1} for some constant $u\in(0,\infty)$.
Then  a function
$f\in\Lambda_s$ belongs to
$\overline{\Lambda_X^{s}}^{\Lambda_s}$ if and only if,
for any $\varepsilon\in(0,\infty)$,
$$\left\|\left(
\sum_{I\in V_0(s, f, \varepsilon)}
\mathbf{1}_{I}\right) e_0
\right\|_{X}+\left\|\left\{\left[\int_{0}^1
\mathbf{1}_{E_{\ell,j}(s,f, \varepsilon)}
(\cdot,t)\,\frac{dt}{t}
\right]^u\right\}_{j\in\mathbb Z_+}
\right\|_{X}
<\infty.
$$
\end{corollary}

One limitation  of Theorem~\ref{thm-2-66} is that Assumption
\ref{a1} does not hold for  certain function spaces associated
with   endpoint parameters, such as
the Triebel--Lizorkin space
$F^s_{\infty,q}$ and  the Besov space
$B^s_{\infty,q}$. See Section \ref{sea8} for a detailed
discussion. As a result,  Theorem~\ref{thm-2-66} is not
applicable to these spaces.
However, such endpoint spaces typically  satisfy a different
condition, namely,  Assumption \ref{pplp} below.   Under this
assumption, we establish an alternative result,
Theorem~\ref{thm-7-11}, which extends our framework to include
function spaces with endpoint parameters.

The formulation of Assumption \ref{pplp} is  more involved,
requiring introducing some additional symbols and
definitions.
We denote by the \emph{symbol}  $\mathscr P({\mathbb R}^{n+1}_+)$
the
collection  of all measurable subsets of
${\mathbb R}^{n+1}_+$.
Let
\begin{align*}
\mathscr{P}_{\mathbb{Z}_+}(\mathbb{R}^{n+1}_+)
:=
\left\{
\{A_j\}_{j\in\mathbb{Z}_+}:\forall\, j\in\mathbb{Z}_+,\
A_j\in\mathscr P({\mathbb R}^{n+1}_+)\right\}
\end{align*}
be the collection of all sequences of measurable subsets of
${\mathbb R}^{n+1}_+$.
For any $\{A_j\}_{j\in\mathbb{Z}_+},
\{B_j\}_{j\in\mathbb{Z}_+}\in
\mathscr{P}_{\mathbb{Z}_+}(\mathbb{R}^{n+1}_+)$,
we  write
$\{A_j\}_{j\in\mathbb{Z}_+}\subset
\{B_j\}_{j\in\mathbb{Z}_+}$ if $A_j\subset B_j$
for any $j\in\mathbb{Z}_+$.

\begin{definition}
Using the same notation, the \emph{left shift $\textnormal{Sh}_L$} and
the \emph{right shift} $\textnormal{Sh}_R$ on
$\mathscr{P}_{\mathbb{Z}_+}
(\mathbb{R}^{n+1}_+)$
are defined, respectively, by setting:  for any
$\mathbf{F}:=\{A_j\}_{j\in\mathbb{Z}_+}
\in\mathscr{P}_{\mathbb{Z}_+}
(\mathbb{R}^{n+1}_+)$,
$$\textnormal{Sh}_L(\mathbf{F})
:=\{A_{j+1}\}_{j\in\mathbb{Z}_+}\ \text{ and }\  \
\textnormal{Sh}_R(\mathbf{F})
:=\{A_{j-1}\}_{j\in\mathbb{Z}_+}\ \text{
with $A_{-1}:=\emptyset$.}$$
\end{definition}

We also  use the \emph{Poincar\'e
hyperbolic metric}  $\rho:\mathbb{R}_+^{n+1}\times
\mathbb{R}_+^{n+1}
\to \mathbb{R}$ in the upper-half space
$\mathbb{R}_+^{n+1}$, which is defined
by
setting, for any $\mathbf{x}:=( x, x_{n+1}),
\mathbf{y}:=( y, y_{n+1}) \in \mathbb{R}_+^{n+1}$,
\begin{align*}
\rho(\mathbf{x}, \mathbf{y}) &:=\mathop\mathrm{\,arc\,cosh\,}
\left( 1+\frac{|\mathbf{x}-\mathbf{y}|^2}{2x_{n+1}
y_{n+1}}\right).
\end{align*}
Here and throughout the article, we write a vector in
$\mathbb{R}_+^{n+1}$ in the form $\mathbf{x}=( x, x_{n+1})$,
or $\mathbf{y}=( y, y_{n+1})$, where $x, y\in \mathbb{R}^n$
and $x_{n+1}, y_{n+1}\in(0,\infty)$.
Properties of the metric $\rho$  can be found
in the  Appendix of \cite{dsy}.

For any given $\mathbf x\in\mathbb{R}^{n+1}_+$ and $t\in(0,\infty)$,
define
$B_\rho( \mathbf x, t):=\{\mathbf
y\in\mathbb{R}^{n+1}_+:\ \rho(\mathbf{x},
\mathbf{y})< t\}.$
Given $R\in(0,\infty)$, we define
the \emph{hyperbolic $R$-neighborhood} $A_R$
of a subset $A\subset \mathbb{R}_+^{n+1}$
by setting
\begin{equation}\label{def:AR}
A_R:=\{\mathbf x\in\mathbb{R}^{n+1}_+:
\rho(\mathbf x, A)< R\},
\end{equation}
where
$\rho\left(\mathbf{x}, A\right):=
\inf_{\mathbf{y}\in A} \rho\left(\mathbf{x},
\mathbf{y}\right)$.

\begin{definition}
[{\bf Property I}]  We say that  a set $A\subset
 \mathbb{R}_+^{n+1}$ has  Property I
 with constants $\delta, \delta'\in(0,\infty)$
  if
\begin{equation}\label{5-1-00}
|B_\rho(\mathbf{z},\delta) \cap A |\ge
\delta' |B_\rho(\mathbf{z},\delta)|,\ \forall\, \mathbf{z}\in A.
\end{equation}
In general, we  say a set  $A\subset \mathbb{R}_+^{n+1}$ has
Property I
 if \eqref{5-1-00} holds for some  constants  $\delta,
 \delta'\in (0, \frac{1}{10})$.
\end{definition}

Observe that Property I describes some geometric
properties of the boundary
of sets.

\begin{definition}\label{Debqf2s}
An extended non-negative valued set function
$\nu:\mathscr{P}_{\mathbb{Z}_+}
(\mathbb{R}^{n+1}_+)\rightarrow [0,\infty]$
is called a \emph{Carleson-type measure}
if  it satisfies the following conditions for some constant
$C\in(0,\infty)$ and all $\{A_j\}_{j\in\mathbb{Z}_+},
\{B_j\}_{j\in\mathbb{Z}_+}\in
\mathscr{P}_{\mathbb{Z}_+}
(\mathbb{R}^{n+1}_+)$:
\begin{itemize}
\item[\rm(i)]
 $\nu(\{A_j\}_{j\in\mathbb{Z}_+})
\le\nu(\{B_j\}_{j\in\mathbb{Z}_+})$ whenever
$\{A_j\}_{j\in\mathbb{Z}_+}\subset
\{B_j\}_{j\in\mathbb{Z}_+}$,
\item[\rm(ii)]
$\nu(\{A_j\cup B_j\}_{j\in\mathbb{Z}_+})
\le C[\nu(\{A_j\}_{j\in\mathbb{Z}_+})
+\nu(\{B_j\}_{j\in\mathbb{Z}_+})]$,
\item[\rm(iii)]
$\nu(\textnormal{Sh}_L\{A_j\}_{j\in\mathbb{Z}_+})
+\nu(\textnormal{Sh}_R\{A_j\}_{j\in\mathbb{Z}_+})
\le C \nu(\{A_j\}_{j\in\mathbb{Z}_+})$,
\item[\rm(iv)] if  every  set   in the sequence
$\{A_j\}_{j\in\mathbb{Z}_+}$   has Property I with uniform
constants   $\delta,
\delta'\in (0, \frac{1}{10})$ (independent of $j$),
then, for any $R\in(1,\infty)$,
$$\nu(\{(A_j)_R\}_{j\in\mathbb Z_+})<\infty\iff
\nu(\{A_j\}_{j\in\mathbb Z_+})<\infty.$$
\end{itemize}
\end{definition}
Given a function
$\nu:\mathscr{P}_{\mathbb{Z}_+}
(\mathbb{R}^{n+1}_+)\rightarrow
[0,\infty]$, we also use a slight abuse of notation that,
for any $A\in \mathscr
P({\mathbb R}^{n+1}_+)$, $\nu(A)
:=\nu\left(\left\{A, \emptyset, \emptyset,\ldots\right\}
\right).$
For each dyadic cube  $I\in \mathcal D$, we define
$T(I):=I \times (\frac{\ell(I)}2,
\ell(I)]$.

In our second result, we assume  the quasi-normed lattice $X$
satisfies the following assumption.

\begin{assumption}\label{pplp}
(\emph{Carleson-type measure condition} of $X$)
There exists a Carleson-type measure
$\nu:\mathscr{P}_{\mathbb{Z}_+}
(\mathbb{R}^{n+1}_+)\rightarrow [0,\infty]$ such that,
for any collection $\mathcal{A}$ of dyadic cubes  in
$\mathcal D$,
\begin{align*}
\left\|\left\{
\sum_{I\in \mathcal{A}\cap \mathcal D_j}
\mathbf{1}_{I}
\right\}_{j\in\mathbb{Z}_+}
\right\|_{X}<\infty \iff  \nu\left(\left\{
\bigcup_{I\in \mathcal{A}\cap \mathcal D_j}
T(I)\right\}_{j\in\mathbb{Z}_+}\right)<\infty,
\end{align*}
where it is agreed that $\sum_{I\in\emptyset} \mathbf{1}_I=0$.
\end{assumption}

\begin{remark}
\begin{itemize}
\item[(i)] It was pointed out in \cite[Remark 2.8]{dsy}
that, if $X$ satisfies Assumption \ref{a1},
then $X$ also satisfies Assumption \ref{pplp} if
we choose, for any $\{A_j\}_{j\in\mathbb{Z}_+}\in
\mathscr{P}_{\mathbb{Z}_+}
(\mathbb{R}^{n+1}_+)$,
$$\nu(\{A_j\}_{j\in\mathbb{Z}_+}):=
\left\|\left\{\int_{0}^{\infty}
\mathbf{1}_{A_j}(\cdot,y)\,\frac{dy}{y}
\right\}_{j\in\mathbb{Z}_+}\right\|_{X}.
$$

\item[(ii)] It was shown in \cite[Lemmas 5.7 and 5.15]{dsy}
that Assumption \ref{pplp} holds for
$\Lambda_X^{s}:=F^s_{\infty,q}$
with $q\in(0,\infty]$ and for $\Lambda_X^{s}:=B^s_{\infty,q}$
with $q\in(0,\infty]$, where $s\in(0,\infty)$.
\end{itemize}
\end{remark}

\begin{theorem}\label{thm-7-11}
Assume that $L\ge n+\gamma$, $\mu$ satisfies Assumption \ref{a1ss},
and  $X$  satisfies  Assumption
\ref{pplp} for some  Carleson-type
measure $\nu:
\mathscr{P}_{\mathbb{Z}_+}
(\mathbb{R}^{n+1}_+)\rightarrow [0,\infty]$.
Then,
for any $f\in\Lambda_s$,
 \begin{align*}
 d
\left(f, \Lambda_X^{s}
\right)_{\Lambda_s}&\sim
\varepsilon_{X,E,\nu}f+\varepsilon_{X,\nu}^0,
\end{align*}
where \begin{align*}
\varepsilon_{X,E, \nu}f&
:=\inf\left\{\varepsilon\in
(0,\infty):\
\nu\left(\left\{E_{\ell,j}(s,f,
\varepsilon)\right
\}_{j\in\mathbb Z_+}\right)<\infty\right\},
\end{align*}
\begin{align}
\varepsilon_{X,\nu}^0:&=\inf\left\{\varepsilon\in(0,\infty):\
\nu\left(\bigcup_{I\in V_0(s, f, \varepsilon)}
T(I)\right)<\infty\right\},\label{3-11c}
\end{align}
  and
the positive equivalence constants are
independent of $f$.
\end{theorem}

As a direct corollary of Theorem \ref{thm-7-11}, we immediately obtain
the following characterization of the closure
$\overline{\Lambda_X^{s}}^{\Lambda_s}$ of $\Lambda_X^{s}$
under Assumptions \ref{a1ss} and \ref{pplp}.

\begin{corollary}\label{pppz2qq}
Assume that $L\ge n+\gamma$, $\mu$ satisfies Assumption \ref{a1ss},
and  $X$  satisfies  Assumption
\ref{pplp} for some  Carleson-type
measure $\nu:
\mathscr{P}_{\mathbb{Z}_+}
(\mathbb{R}^{n+1}_+)\rightarrow [0,\infty]$.
  Then  a function
$f\in\Lambda_s$ belongs to
$\overline{\Lambda_X^{s}}^{\Lambda_s}$ if and only if,
for any $\varepsilon\in(0,\infty)$,
$$
\nu\left(\left\{ E_{\ell,j}(s,f, \varepsilon)
\right\}_{j\in\mathbb Z_+}
\right) +\nu\left(
\bigcup_{I\in V_0(s, f, \varepsilon)}
T(I)
\right)
<\infty.
$$
\end{corollary}

The proofs of  Corollary \ref{pppz2qq}
and  Theorem \ref{thm-7-11} are quite long, so we divide them
into  multiple sections and steps. A key technical tool is the
 family of higher-order ball average operators $B_{\ell,t}$,
  as in \eqref{1:edu2}. The proofs of Corollary
  \ref{pppz2qq}
and  Theorem \ref{thm-7-11} for the special case of the ball average
operators, i.e., when $T_{\ell, t} = B_{\ell, t}$, are given in
Section~\ref{oijjl} and Section~\ref{sec:6}, respectively. The
proofs   for the general convolution operators are given in
Section~\ref{oijjl2}, using the results already proven for
ball average operators in Sections~\ref{oijjl} and
\ref{sec:6}, along with several additional technical lemmas
and propositions.

\section{Preliminary Results}\label{sec:4}

In proving the main results, we use several useful
estimates established in \cite{dsy}, which we present  in this
section.
 We start with the following lemma on pointwise
estimates of finite differences.
\begin{lemma} \textnormal{\cite[Lemma 4.5]{dsy} }
\label{lem-4-5-0}
Let  $(x, y), (x', y')\in \mathbb{R}_+^{n+1}$, and let
 $r\in\mathbb N$ and $s\in(0,\infty)$ be such that  $r>s$.
 Assume that $|x-x'|\leq \max\{y,y'\} $ if $s\in[1,\infty)$.
Then there exists a positive constant $C_r$, depending only on
$r$, such that, for any $f\in\Lambda_s $,
\begin{align*}
&\left|\Delta_rf(x, y) -\Delta_r f(x', y') \right|
\\\nonumber
&\quad\leq C_{r} \|f\|_{\Lambda_s }\left\{
\begin{aligned}
& |x-x'|^s+|y-y'|^s\hspace{5.6cm}\text{if\ $s\in(0,1)$,}\\
&|x-x'| \log \left( e+\frac{y+y'}{|x-x'|}\right)+
|y-y'|\log \left( e+\frac{y+y'}
{|y-y'|}\right)\hspace{.5cm}\text{if\ $s=1$,}\\
&(y+y')^{s-1}( |y-y'|+|x-x'|)\hspace{4cm}\text{if\
$s\in(1,\infty)$.}
\end{aligned}
\right.
\end{align*}
\end{lemma}

We recall  some facts
  related to  the \emph{Poincar\'e
hyperbolic metric} in the upper-half space
$\mathbb{R}_+^{n+1}$.

\begin{lemma}\textnormal{\cite[(A.4) and (A.5)]{dsy}}
\label{lem-4-2zz}
If
$\mathbf{x}, \mathbf{z}\in\mathbb{R}^{n+1}_+$ and
$\rho(\mathbf{x},\mathbf{z})\le1/2$, then
\begin{equation}\label{dafg1}
\frac{x_{n+1}}{1+2\rho(\mathbf{x},\mathbf{z})} \leq
z_{n+1}\leq
(1+2\rho(\mathbf{x},\mathbf{z}))  x_{n+1}
\end{equation}
and
\begin{equation*}
\frac12 {|\mathbf{x}-\mathbf{z}| }\leq { x_{n+1}}
 \rho(\mathbf{x},\mathbf{z}) \leq 2 |\mathbf{x}-\mathbf{z}|.
\end{equation*}
\end{lemma}

\begin{lemma}\textnormal{\cite[Lemma
A.11]{dsy}}\label{lem-3-2-0}
There exists a positive absolute constant $C$ such that, for any
$R\in(1,\infty)$ and $(x,y)\in\mathbb{R}_+^{n+1}$,
\begin{align*}
\left\{ (u,v)\in\mathbb{R}_+^{n+1}:\  |u-x|\leq   R y,\
\frac{y}{R} \leq v \leq Ry \right\}
\subset B_\rho\left((x,y),CR\right).	
\end{align*}
\end{lemma}

\begin{lemma}\textnormal{\cite[Lemma
A.10]{dsy}}\label{dda2f}
\begin{itemize}
\item[\rm(i)]
If $\{A^\alpha\}_{\alpha\in \mathcal{A}}$ is a collection
of  subsets of $\mathbb{R}^{n+1}_+$  having Property I
with constants $\delta, \delta'\in (0,\frac{1}{10})$ [i.e.,
 \eqref{5-1-00} is satisfied  for every set in the
 collection], then the union  $\bigcup_{\alpha\in
 \mathcal{A}} A^\alpha$
 also has Property  I  with constants
 depending only  on $\delta, \delta'$.
\item[\rm(ii)]
For any $E\subset\mathbb{R}^{n+1}_+$ and any constant
$a\in(0,\infty)$, the set $E_a:=\{ \mathbf{x}\in
\mathbb{R}_+^{n+1}:\ \rho(\mathbf{x},
E) <a\}$ has Property I with constants depending only on
$a$.
\end{itemize}
\end{lemma}

We now state several key estimates established in
\cite{dsy}. Let $X$ be a quasi-normed lattice of function
sequences, and let $s \in(0,\infty)$. Let the \emph{symbol}
$\Lambda_X^{s}$ denote the Daubechies $s$-Lipschitz $X$-based
space. Let $r \in \mathbb{N}$ be such that $r > s$, and let the \emph{symbol}
$L$ denote the regularity of the Daubechies wavelet system
$\{\psi_\omega\}_{\omega \in \Omega}$. We retain this
symbol in the statements of the next four lemmas.
All constants of equivalence in the estimates below are
independent of $f \in \Lambda_s$.

The following lemmas, established in \cite{dsy}, play a
crucial role in the proofs of the main results of this
article.

\begin{lemma} \textnormal{\cite[Lemma
4.13]{dsy}}\label{a2.15s}
Assume that  $X$ satisfies  Assumption \ref{a1}
for some $u\in(0,\infty)$. Let $\delta\in(0,1/4)$ and
$R>\delta$.
Then there exists a positive constant $C$,
depending only on $R$, $\delta$, $n$, and $u$, such that, for any sequence
$\{A_j\}_{j\in\mathbb{Z}_+}$ of
measurable subsets  of $\mathbb{R}^{n+1}_+$,
\begin{equation*}
\left\|\left\{\left[\int_{0}^\infty
\mathbf{1}_{(A_j)_R}(\cdot,y)\,\frac{dy}{y}\right]^u
\right\}_{j\in\mathbb{Z}_+}\right\|_{X}
\le C\left\|\left\{ \left[\int_{0}^\infty
\mathbf{1}_{(A_j)_{\delta}}(\cdot,y)\,\frac{dy}{y}\right]^u
\right\}_{j\in\mathbb{Z}_+}\right\|_{X}.
\end{equation*}
\end{lemma}

\begin{lemma} \textnormal{\cite[Theorem
3.1]{dsy}}\label{thm-216}
Assume that $L>s$.
Then, for any $f\in\Lambda_s $,
\begin{align*}
 d\left(f, \Lambda_X^{s}
\right)_{\Lambda_s }\sim
\inf\left\{\varepsilon\in(0,\infty):\  \left\|\left\{
\sum_{I\in W_j^0(s, f, \varepsilon)}
\mathbf{1}_{I}
\right\}_{j\in\mathbb{Z}_+}
\right\|_{X}<\infty\right\},
\end{align*}
where
\begin{equation*}
W_j^0(s, f, \varepsilon):= \left\{ I\in\mathcal D_j:\
\max_{\omega\in\Omega,I_{\omega}
=I}|\langle f,\psi_{\omega}\rangle|
>\varepsilon |I|^{\frac sn+\frac 12}\right\}.
\end{equation*}

\end{lemma}

\begin{lemma}\textnormal{\cite[Theorem
2.4]{dsy}}\label{wfawd}
Assume that $L>\max\{s, r-1\}$ and  $X$ satisfies
Assumption \ref{a1}
for some $u\in(0,\infty)$.
Then,
for any $f\in\Lambda_s $,
 \begin{align*}
 d\left(f,
\Lambda_X^{s}\right)_{\Lambda_s} \sim \varepsilon_{X}^0f+
\varepsilon_{X,S,u}f,
\end{align*}
where  the positive equivalence constants depend only on the
framework parameters, $\varepsilon_{X}^0f$ is as in \eqref{4-6-1},
\begin{align*}
\varepsilon_{X,S,u}f:&=\inf\left\{\varepsilon\in(0,\infty):\
\left\|\left\{ \left[\int_{0}^1\mathbf{1}_{S_{r,j}(s,f,
\varepsilon)}(\cdot,y)\,\frac{dy}{y}\right]^u\right\}_{j\in\mathbb{Z}_+}
\right\|_{X}<\infty\right\},
\end{align*}
and, for any $j\in\mathbb{Z}_+$,
\begin{align}\label{dfmawlmfp-1}
S_{r,j}(s,f, \varepsilon):&=\left\{
(x, y)\in\mathbb{R}_+^{n+1}:\
\frac{\Delta_r f(x, y)}{y^s}>\varepsilon,\
y\in(2^{-j-1},2^{-j}]\right\}.
\end{align}
\end{lemma}

\begin{lemma}\textnormal{\cite[Theorem
4.4]{dsy}}\label{thm3adf}
 Assume that  $f\in\Lambda_s $ and
 $0<\varepsilon_1<\varepsilon$. Let $S_{r,j}(s, f, \cdot)$
 be as in \eqref{dfmawlmfp-1}.
Then there exists a positive constant $\delta$, depending
only on $f$, $\varepsilon$, and $\varepsilon_1$,
such
that, for any $j\in\mathbb{N}$,
$$
 [S_{r,j}(s, f, \varepsilon)]_\delta\subset
 S_{r,j-1}(s, f, \varepsilon_1)\cup
 S_{r,j}(s, f, \varepsilon_1)\cup S_{r,j+1}(s, f,
 \varepsilon_1).
$$
where $[S_{r,j}(s, f, \varepsilon)]_\delta$ is as in
\eqref{def:AR} with $A:=S_{r,j}(s, f, \varepsilon)$ and
$R:=\delta$.
\end{lemma}

\begin{lemma}\textnormal{\cite[Theorem
2.9]{dsy}}\label{thm-711}
Assume that $L>\max\{s, r-1\}$ and  $X$ satisfies
Assumption \ref{pplp} for some Carleson-type measure
$\nu$.  Then,
for any $f\in\Lambda_s$,
 \begin{align*}
 d\left(f,
\Lambda_X^{s}\right)_{\Lambda_s}&\sim \varepsilon_{X,\nu}^0+
\varepsilon_{X, S, \nu},
\end{align*}
where the positive equivalence constants depend only on the
framework parameters, $\varepsilon_{X,\nu}^0$ is as in \eqref{3-11c},
 and
\begin{align*}
\varepsilon_{X, S,
\nu}:&=\inf\left\{\varepsilon\in(0,\infty):\
\nu\left(\left\{S_{r,j}(s,f,
\varepsilon)\right\}_{j\in\mathbb{Z}_+}\right)<\infty\right\}.
\end{align*}
\end{lemma}

For later applications, we give a remark on Lemma
\ref{thm-216} here. We first recall some symbols from
\cite{dsy}.
For any given $f\in \Lambda_s $ and  $\varepsilon\in(0,\infty)$,
  define
\begin{align*}
W^0(s, f, \varepsilon):&= \left\{ I\in\mathcal D:\
\sup_{\{\omega\in\Omega:I_{\omega}
=I\}}|\langle f,\psi_{\omega}\rangle|
>\varepsilon |I|^{\frac sn+\frac 12}\right\}
\end{align*}
and
\begin{align*}
 W(s, f, \varepsilon):&=\left\{ I\in\mathcal D:\
\sup_{\{\omega\in\Omega_1:I_{\omega}
=I\}}|\langle f,\psi_{\omega}\rangle|
>\varepsilon |I|^{\frac sn+\frac 12}\right\}.
\end{align*}
For each $j\in\mathbb{Z}_+$, let

\begin{equation}\label{4-8-0}
W_j(s, f, \varepsilon):=W(s, f, \varepsilon)\cap\mathcal
D_j\ \ \text{and}\ T_j(s, f, \varepsilon):=\bigcup_{I \in
W_j(s, f, \varepsilon)} T(I).
\end{equation}

As a direct consequence of  Lemma \ref{thm-216},  we have

\begin{lemma} \label{lem-4-10}
Assume that  $L>s$. Then, for any   $f\in\Lambda_s$ and
$u\in(0,\infty)$,
\begin{align*}
 d\left(f, \Lambda_X^{s}
\right)_{\Lambda_s }\sim
 \varepsilon_{X, T,u}f+\varepsilon_X^0 f,
\end{align*}
where the positive equivalence constants depend only on the
framework parameters, $\varepsilon_X^0 f$ is as in \eqref{4-6-1} and
\begin{equation}\label{4-8}
 \varepsilon_{X,T,u}
 f:=\inf\left\{\varepsilon\in(0,\infty):\
 \left\|\left\{\left[\int_0^1
 \mathbf{1}_{T_j(s,f,\varepsilon)} (\cdot, y) \frac{dy}{y}\right]^u\right\}_{j\in\mathbb{Z}_+}
\right\|_{X}<\infty
\right\}.
\end{equation}

\end{lemma}

\begin{proof}
We may  write, for any $j\in\mathbb{Z}_+$,
\begin{align*}
\sum_{I\in W_j^0(s, f, \varepsilon)}
\mathbf{1}_{I}
&=
\sum_{I\in V_0(s, f, \varepsilon)}
\mathbf{1}_{I}\mathbf{1}_{\{j\in\mathbb{Z}_+:j=0\}}
+
\sum_{I\in W_j(s, f, \varepsilon)}
\mathbf{1}_{I},
\end{align*}
where $V_0(s, f, \varepsilon)$ is as in \eqref{3-5eq}.
Since the cubes in $W_j(s, f,\varepsilon)$ are pairwise
disjoint, we infer that, for any $u\in(0,\infty)$,
\begin{align*}\sum_{I\in W_j(s, f, \varepsilon)}
\mathbf{1}_{I}&=\left[\sum_{I\in W_j(s, f, \varepsilon)}
\mathbf{1}_{I}\right]^u=\frac{1}{(\ln 2)^u}\left[\sum_{I\in
W_j(s, f, \varepsilon)}\int_0^1 \mathbf{1}_{T(I)}(\cdot,
y)\frac{dy}{y}\right]^u\\
&=\frac{1}{(\ln 2)^u}\left[\int_0^1
\mathbf{1}_{T_j(s,f,\varepsilon)} (\cdot, y) \frac{dy}{y}\right]^u,
\end{align*}
where the last step used the fact that the sets
$\{T(I)\}_{I\in W_j(s, f, \varepsilon)}$  are pairwise disjoint.  Thus,
\[ \sum_{I\in W_j^0(s, f, \varepsilon)}
\mathbf{1}_{I}=\sum_{I\in V_0(s, f, \varepsilon)}
\mathbf{1}_{I}\mathbf{1}_{\{j\in\mathbb{Z}_+:j=0\}}
+\frac{1}{(\ln 2)^u}\left[\int_0^1
\mathbf{1}_{T_j(s,f,\varepsilon)} (\cdot, y) \frac{dy}{y}\right]^u.\]
From monotonicity of the norm $\|\cdot\|_X$, it follows that
\begin{align*}  \left\|\left\{
\sum_{I\in W_j^0(s, f, \varepsilon)}
\mathbf{1}_{I}
\right\}_{j\in\mathbb{Z}_+}
\right\|_{X}<\infty
\iff &\left\|\left(\sum_{I\in V_0(s, f, \varepsilon)}
\mathbf{1}_{I}\right) e_0
\right\|_{X}<\infty\ \text{and}\\
&\left\|\left\{\left[\int_0^1
\mathbf{1}_{T_j(s,f,\varepsilon)} (\cdot, y) \frac{dy}{y}\right]^u\right\}_{j\in\mathbb{Z}_+}
\right\|_{X}<\infty.
\end{align*}
By this and Lemma \ref{thm-216}, we conclude
the desired conclusion.
This finishes the proof of
Lemma \ref{lem-4-10}.
\end{proof}

\section{Proof of Theorem \ref{thm-2-66} in the Case of Ball Average
Operators under Assumption \ref{a1}}\label{oijjl}

In this section, we prove Theorem \ref{thm-2-66} for the
special case $T_{\ell, t}=B_{\ell, t}$, which plays a
crucial role in the proof of Theorem \ref{thm-2-66} for the
general case.

We begin by recalling some symbols. Let $\ell$ be a fixed
integer such that $\ell > s/2$, and let the \emph{symbol}  $B_{\ell, t}$, $t
\in(0,\infty)$, denote the ball average operator of order
$2\ell$ as in \eqref{1:edu2}. According to
Lemma~\ref{lem-4-3}, the family $\{B_{\ell, t}\}_{t
\in(0,\infty)}$ consists of convolution operators satisfying
Assumption \ref{a1ss}.

We also recall the following conventions on symbols: $X$ is a quasi-normed lattice of
function sequences, the \emph{symbol} $\Lambda_X^s$ denotes the Daubechies
$s$-Lipschitz $X$-based space for a fixed $s \in(0,\infty)$, the \emph{symbol}
$L$ denotes the regularity of the Daubechies wavelet system
$\{\psi_\omega\}_{\omega \in \Omega}$, and $\ell$ is an
integer parameter satisfying $\ell > s/2$.

Throughout this section, all positive constants of equivalence are
assumed to be independent of $f \in \Lambda_s$.

For the reader's convenience, we restate
Theorem~\ref{thm-2-66} in the special case where $T_{\ell, t}
= B_{\ell, t}$ as follows.

\begin{theorem}\label{thm-2-6}
Assume that $L\ge n+1+2\ell$ and  $X$ satisfies  Assumption
\ref{a1} for some constant $u\in(0,\infty)$.
Then, for any $f\in\Lambda_s$,
\begin{align}\label{pofwj}
 d\left(f,
\Lambda_X^{s}\right)_{\Lambda_s}
\sim \varepsilon_{X, B, u}f+
\varepsilon_X^0 f,
\end{align}
where the positive equivalence constants depend only on the
framework parameters, $\varepsilon_X^0 f$ is as in \eqref{4-6-1},
\begin{equation}\label{ef}
\varepsilon_{X, B, u}f:=
\inf\left\{\varepsilon\in(0,\infty):\
\left\|\left\{ \left[\int_{0}^1
\mathbf{1}_{B_{\ell,j}(s,f, \varepsilon)}
(\cdot,t)\,\frac{dt}{t}
\right]^u\right\}_{j\in\mathbb Z_+}
\right\|_{X}<\infty\right\},
\end{equation}
and, for any $j\in\mathbb{Z}_+$,
\begin{align}
B_{\ell,j}(s,f, \varepsilon):&=\left\{
(x, t)\in\mathbb{R}_+^{n+1}:\
\frac{|f(x)-B_{\ell,t} f(x)|}{t^s} >\varepsilon,\
t\in(2^{-j-1},2^{-j}]\right\}.
 \label{dfmawlmfp}
\end{align}
\end{theorem}

Under the additional assumption that  $\|
\mathbf{1}_{E} e_0\|_X=\infty$ whenever $E\subset
\mathbb{R}^n$ and $|E|=\infty$, the second term in
\eqref{pofwj} can be expressed explicitly in terms of the
father wavelet  $\varphi$ (i.e., the scaling function)   in
\eqref{fanofn}. In fact, by straightforward calculations, one
can conclude the following conclusion.

\begin{corollary}
Let the \emph{symbol}  $\varphi$ denote  the scaling  function (father wavelet)
as in \eqref{fanofn}.  Assume in addition that  $\|
\mathbf{1}_{E} e_0\|_X=\infty$ whenever $E\subset
\mathbb{R}^n$ and $|E|=\infty$. Then under the assumptions  of
Theorem \ref{thm-2-6},  for any $f\in\Lambda_s$,
\begin{align*}
 d\left(f,
\Lambda_X^{s}\right)_{\Lambda_s}&\sim\varepsilon_{X,B,u} f+
\limsup_{k\in\mathbb{Z}^n,\;|k|\rightarrow\infty}
\left|\int_{\mathbb{R}^n}\varphi(x-k)f(x)\,dx\right|,
\end{align*}
 where the positive equivalence constants depend only on the
framework parameters and $\varepsilon_{X,B,u} f$ is as in \eqref{ef}.
\end{corollary}

\subsection{Summary of Proof of Theorem \ref{thm-2-6} Based on
Propositions \ref{thm-3adf}, \ref{cor-6-7-1}, and
\ref{cor-6-7-0}}

Throughout this subsection, the letter $c$ denotes a constant
in $(0, 1)$ that depends only on $L$, $s$, $\ell$, and $n$,
while  the letter $R$ represents  a large constant that may
depend on $f$, $\varepsilon$, and  other parameters. However,
the  dependence of $R$ on these parameters is inconsequential
to the proofs of our main theorems.

The proof of Theorem \ref{thm-2-6} is quite long, so we break
it into several steps.  In the first step, we prove the
following proposition, which provides an estimate for the
neighborhood of the set $B_{\ell, j}(s, f,\varepsilon)$ under
the hyperbolic metric.

\begin{proposition}\label{thm-3adf}
Given $f\in\Lambda_s$ and constants
$\varepsilon>\varepsilon_1\in(0,\infty)$, there exists a
positive constant $\delta$, depending only on $\ell$, $s$, $n$,
$\|f\|_{\Lambda_s}$, $\varepsilon$, and $\varepsilon_1$, such
that, for any $j\in\mathbb N$,
$$
[B_{\ell,j}(s, f, \varepsilon)]_\delta\subset B_{\ell,j-1}(s,
f, \varepsilon_1)\cup
B_{\ell,j}(s, f, \varepsilon_1)\cup B_{\ell,j+1}(s, f,
\varepsilon_1),
$$
where $[B_{\ell,j}(s, f, \varepsilon)]_\delta$ is as in
\eqref{def:AR} with $A:=B_{\ell,j}(s, f, \varepsilon)$ and
$R:=\delta$, and $B_{\ell, j}(s, f,\cdot)$ is as in
\eqref{dfmawlmfp}.
\end{proposition}

In the second step, we  use wavelet expansions to establish
certain lower estimates of the neighborhood of the  set
$B_{\ell, j} (s, f,\varepsilon)$.

\begin{proposition}\label{cor-6-7-1}
Assume that $L\geq n+1+2\ell$.
Given $f\in\Lambda_s$ and $\varepsilon\in(0,\infty)$, there
exists a positive constant $R\in(1,\infty)$, depending only on
$\ell$, $s$, $n$,
$\|f\|_{\Lambda_s}$, and $\varepsilon$, such that, for any
$j\in\mathbb Z_+$,
$$T_j(s,f,\varepsilon)
\subset\left[B_{\ell,j+1}(s,f, c\varepsilon)
\right]_R\cup \left[B_{\ell,j+2}(s,f, c\varepsilon)
\right]_R,$$
where $T_j(s,f,\varepsilon)$ is as in
\eqref{4-8-0}, and, for each $i\in\{1,2\}$,
$\left[B_{\ell,j+i}(s,f, c\varepsilon)\right]_R$ is as in
\eqref{def:AR} with $A:=B_{\ell,j+i}(s,f, c\varepsilon)$.
\end{proposition}

Finally, in the last step, we use finite differences to
establish certain upper estimates of the neighborhood of the
set $B_{\ell, j} (s, f,\varepsilon)$.
For an integer $r>s$,  $\varepsilon\in(0,\infty)$, and
$f\in\Lambda_s$, let $S_r(s,f, \varepsilon)$ be as in
\eqref{def:Sr}.

\begin{proposition}\label{cor-6-7-0}
Given   $\varepsilon\in(0,\infty)$
and  $f\in\Lambda_s$,  there exists a positive constant
$R\in(1,\infty)$, depending only on $\ell$,  such that, for any
$j\in\mathbb{Z}_+$,
$$B_{\ell,j}(s,f, \varepsilon)\subset \bigcup_{i=1}^m
\left[S_{2\ell, j+i}(s,f, c\varepsilon)\right]_R,$$
where $m$ is the integer such that $2^{m-4}\leq \ell
<2^{m-3}$, and, for each $i\in\{1,\ldots,m\}$,
$\left[S_{2\ell, j+i}(s,f, c\varepsilon)\right]_R$ is as in
\eqref{def:AR} with $A:=S_{2\ell, j+i}(s,f, c\varepsilon)$.
\end{proposition}

For the moment, we take  Propositions
\ref{thm-3adf}--\ref{cor-6-7-0} for granted and proceed with
the proof of Theorem \ref{thm-2-6}. In the proof below, the
letter $c$ denotes a small constant in $(0, 1)$ that depends
only on $L$, $n$, $\ell$, and $s$.
\begin{proof}[Proof of Theorem \ref{thm-2-6} assuming
Propositions \ref{thm-3adf}--\ref{cor-6-7-0}]
First, we  prove the upper bound,
\begin{equation} d\left(f,
\Lambda_X^{s}\right)_{\Lambda_s}
\lesssim \varepsilon_{X, B, u}f+
\varepsilon_X^0 f. \label{5-4}\end{equation}
By Lemma \ref{lem-4-10}, it is enough to show that there
exists a constant $c\in (0, 1)$   such that, for any
$\varepsilon\in(0,\infty)$,
\begin{equation}
\left\|\left\{\left[\int_{0}^1 \mathbf{1}_{T_{j}(s,f,
\varepsilon)}(\cdot,y)\,\frac{dy}{y}\right]^u
\right\}_{j\in\mathbb{Z}_+}\right\|_{X}
\lesssim
\left\|\left\{\left[\int_{0}^1 \mathbf{1}_{B_{\ell,j}(s,f,
c\varepsilon)}(\cdot,y)\,\frac{dy}{y}\right]^u
\right\}_{j\in\mathbb{Z}_+}\right\|_{X}.\label{5-5}
\end{equation}
Indeed,  once \eqref{5-5} is proven, then, from \eqref{4-8} and
\eqref{ef}, we deduce
 \[ \varepsilon_{X,T,u} f\leq \frac{1}{c} \varepsilon_{X,B,u} f,\]
which, using Lemma \ref{lem-4-10},
implies the desired upper
estimate \eqref{5-4}.

To show \eqref{5-5}, we first use Proposition \ref{cor-6-7-1}
to obtain
\begin{align*}
\left\|\left\{\left[\int_{0}^1 \mathbf{1}_{T_{j}(s,f,
\varepsilon)}(\cdot,y)\,\frac{dy}{y}\right]^u
\right\}_{j\in\mathbb{Z}_+}\right\|_{X}
&\lesssim
\left\|\left\{\left[\int_{0}^1 \mathbf{1}_{(B_{\ell,j+1}(s,f,
c\varepsilon))_R}(\cdot,y)\,\frac{dy}{y}\right]^u
\right\}_{j\in\mathbb{Z}_+}\right\|_{X}, \end{align*}
which, using Lemma \ref{a2.15s}, is estimated by
\begin{align*}
&\lesssim
\left\|\left\{\left[\int_{0}^1 \mathbf{1}_{(B_{\ell,j+1}(s,f,
c\varepsilon))_\delta}(\cdot,y)\,\frac{dy}{y}\right]^u
\right\}_{j\in\mathbb{Z}_+}\right\|_{X}.
\end{align*}
Using  Proposition \ref{thm-3adf} with the pair of constants
$(\varepsilon, \varepsilon_1)$ being replaced by
$(c\varepsilon, \frac{c\varepsilon}{2})$ and
choosing the positive constant $\delta\in (0, 1)$ small enough, we
conclude that
\[ \left\|\left\{\left[\int_{0}^1
\mathbf{1}_{(B_{\ell,j+1}(s,f,
c\varepsilon))_\delta}(\cdot,y)\,\frac{dy}{y}\right]^u
\right\}_{j\in\mathbb{Z}_+}\right\|_{X}\lesssim
\left\|\left\{\left[\int_{0}^1 \mathbf{1}_{B_{\ell,j}(s,f,
\frac{c\varepsilon}{2})}(\cdot,y)\,\frac{dy}{y}\right]^u
\right\}_{j\in\mathbb{Z}_+}\right\|_{X},\]
proving \eqref{5-5}.

Next, we show the lower estimate:
\begin{equation} d\left(f,
\Lambda_X^{s}\right)_{\Lambda_s}
\gtrsim \varepsilon_{X, B, u}f+
\varepsilon_X^0 f. \label{5-6z}\end{equation}
By Lemma \ref{wfawd} applied to $r=2\ell$, it is enough to
prove that
\begin{equation}\label{5-7}
\left\|\left\{\left[\int_{0}^1 \mathbf{1}_{B_{\ell,j}(s,f,
\varepsilon)}(\cdot,y)\,\frac{dy}{y}\right]^u
\right\}_{j\in\mathbb{Z}_+}\right\|_{X}\lesssim
\left\|\left\{\left[\int_{0}^1 \mathbf{1}_{S_{2\ell,j}(s,f,
 c\varepsilon)}(\cdot,y)\,\frac{dy}{y}\right]^u
\right\}_{j\in\mathbb{Z}_+}\right\|_{X}.
\end{equation}
Indeed, \eqref{5-7} implies  \[ \varepsilon_{X,B,u} f\leq
\frac{1}{c} \varepsilon_{X,S,u},\] and hence the desired lower estimate
\eqref{5-6z}, according to Lemma \ref{wfawd}.

To show \eqref{5-7}, we use Proposition  \ref{cor-6-7-0} to
obtain
\begin{align*}
\left\|\left\{\left[\int_{0}^1 \mathbf{1}_{B_{\ell,j}(s,f,
\varepsilon)}(\cdot,y)\,\frac{dy}{y}\right]^u
\right\}_{j\in\mathbb{Z}_+}\right\|_{X}&\lesssim
\left\|\left\{\left[\int_{0}^1 \mathbf{1}_{(S_{2\ell,j+1}(s,f,
c\varepsilon))_R}(\cdot,y)\,\frac{dy}{y}\right]^u
\right\}_{j\in\mathbb{Z}_+}\right\|_{X},
\end{align*}
which, using Lemma \ref{a2.15s} again, is estimated by
\begin{align*}
&\lesssim
\left\|\left\{\left[\int_{0}^1 \mathbf{1}_{(S_{2\ell,j+1}(s,f,
c\varepsilon))_\delta}(\cdot,y)\,\frac{dy}{y}\right]^u
\right\}_{j\in\mathbb{Z}_+}\right\|_{X}.
\end{align*}
\eqref{5-7} then follows from  Lemma \ref{thm3adf}. This
finishes the proof of Theorem \ref{thm-2-6}.
\end{proof}

The remainder of this section is devoted to the proofs of
Propositions \ref{thm-3adf}--\ref{cor-6-7-0}.

\subsection{Proof of Proposition \ref{thm-3adf}
}\label{sec:2-1}
For simplicity, we define
\[ B_\ell f(x,y):=f(x)-B_{\ell,y}f(x),\ x\in\mathbb{R}^n,\
y\in[0,\infty).\]

We start with the following  lemma, which follows directly
from \cite[Theorem 6.7.4]{bl} and \cite[Theorem 1]{dw}.

\begin{lemma}\label{dsfad}
A function $f\in L^{\infty}(\mathbb{R}^n)\cap
\mathcal{C}(\mathbb{R}^n) $ belongs to $\Lambda_{s}$ if and
only if
\begin{align*}
\sup_{t\in (0, 1]}\sup_{x\in \mathbb{R}^n}\frac{|B_\ell
f(x,t)|}{t^{s}}<\infty,
\end{align*}
in which case, there exists a positive constant
$C_{\ell,s,n}$, depending only on $\ell$, $s$, and $n$, such
that, for any $x\in \mathbb{R}^n$ and $t\in(0,\infty)$,
\begin{align}
\frac{|f(x)-B_{\ell, t} f(x)|}{t^s}\leq
C_{\ell,s,n}\|f\|_{\Lambda_s }.\label{5-8:eq}
\end{align}		
\end{lemma}

Proposition \ref{thm-3adf} follows directly from  the
following technical lemma.

\begin{lemma}\label{lem-8-5}
Let $f\in\Lambda_s$. Then there exists a positive constant
$C_{\ell,s,n}$, depending only on $\ell$, $s$, and $n$, such
that, for any $\mathbf{x}=(x,x_{n+1})$ and
$\mathbf{y}=(y,y_{n+1})\in\mathbb{R}^n\times(0,1]$ with
$\rho(\mathbf{x},\mathbf{y})<\frac{1}{10}$, one has
\begin{equation}
\left|\frac{B_\ell f(\mathbf{x})}{x_{n+1}^s} -\frac{B_\ell
f(\mathbf{y})}{y_{n+1}^s}\right|\leq C_{\ell,s,n}
\|f\|_{\Lambda_s}\rho(\mathbf{x}, \mathbf{y})^{\alpha(s)},
\label{5-10-eq}
\end{equation}
 where $\alpha(s):=\min\{s, 1\}$ if $s\neq 1$ and
 $\alpha(1):=\frac12$.
\end{lemma}
It is worth noticing that the estimate in \eqref{5-10-eq} is not
 sharp for
$s=1$,  but it is sufficient for our purposes. In fact, the
proof below provides the following estimate for $s=1$:
\[ \left|\frac{B_\ell f(\mathbf{x})}{x_{n+1}} -\frac{B_\ell
f(\mathbf{y})}{y_{n+1}}\right|\leq C_{\ell,1,n}\|f\|_{\Lambda_1}
  \rho(\mathbf{x}, \mathbf{y})  \log \frac{e}
{\rho(\mathbf{x}, \mathbf{y})}.\]

For the moment, we take Lemma \ref{lem-8-5} for granted and
proceed with the proof of Proposition \ref{thm-3adf}.

\begin{proof}[Proof of Proposition \ref{thm-3adf} assuming
Lemma \ref{lem-8-5}]
For any given $\lambda\in(0,\infty)$, let
\begin{align*}
B_{\ell}(s,f, \lambda):&=\left\{
(x, t)\in\mathbb{R}_+^{n+1}:\
\frac{|f(x)-B_{\ell,t} f(x)|}{t^s}>\lambda,\
t\in(0,1]\right\}.
\end{align*}
Let $\varepsilon_1\in(0,\infty)$ and
$\varepsilon>\varepsilon_1$.
Let $\delta\in (0, 1/10)$ be a constant such that
$C_{\ell,s,n}\|f\|_{\Lambda_s}
\delta^{\alpha(s)}<\varepsilon-\varepsilon_1,$
where $C_{\ell,s,n}$ is the same constant as in \eqref{5-10-eq}.
By  \eqref{5-10-eq},  for any  $\mathbf{x}=(x, x_{n+1})$,
$\mathbf{y}=(y, y_{n+1})\in \mathbb{R}^n\times (0, 1]$ with
$\rho(\mathbf{x}, \mathbf{y})<\delta$, we have
\[ \left|\frac{B_\ell f(\mathbf{x})}{x_{n+1}^s} -\frac{B_\ell f(\mathbf{y})}{y_{n+1}^s}\right|<\varepsilon-\varepsilon_1,\]
and hence
\[ \frac{|B_\ell f(\mathbf{y})|}{y_{n+1}^s}>  \frac{|B_\ell f(\mathbf{x})|}{x_{n+1}^s}-\varepsilon+\varepsilon_1.\]
In particular, this implies that $B_\rho(\mathbf{x},
\delta)\subset   B_\ell(s, f, \varepsilon_1)$ whenever
$\mathbf{x}\in B_\ell(s, f, \varepsilon)$.
Thus, it follows that
\begin{equation}
(B_{\ell}(s, f,\varepsilon))_\delta:=\bigcup_{\mathbf{x}\in
B_{\ell}(s, f,\varepsilon)}
B_\rho(\mathbf{x}, \delta) \subset B_{\ell}(s,
f,\varepsilon_1).\label{5-15b}
\end{equation}

The conclusion of   Proposition \ref{thm-3adf} follows
directly from \eqref{5-15b}. Indeed,   for any given $(x,
y)\in (B_{\ell,j}(s, f,\varepsilon))_\delta$, there exists
$(x', y')\in B_{\ell,j}(s, f,\varepsilon)$ such that $\rho((x,
y),(x', y'))<\delta$.
Furthermore,  \eqref{5-15b} implies that  $(x, y)\in
B_{\ell}(s, f,\varepsilon_1)$.
However, using  \eqref{dafg1}, we obtain
\begin{equation*}
\frac{1}{(1+2\delta)2^{j+1}}<\frac{y'}{1+2\delta} \leq y\leq
(1+2\delta)  y'\leq\frac{1+2\delta}{2^j}.
\end{equation*}
Since $\delta<\frac{1}{10}$, this implies  that
$\frac{1}{2^{j+2}}<y\leq\frac{2}{2^j}$.
It follows that
$$
(x, y)\in B_{\ell,j-1}(s, f, \varepsilon_1)\cup
B_{\ell,j}(s, f, \varepsilon_1)\cup B_{\ell,j+1}(s, f,
\varepsilon_1),
$$
which completes  the proof of Proposition \ref{thm-3adf}.
\end{proof}

It remains to prove Lemma \ref{lem-8-5}, which  follows
directly from Lemma \ref{dsfad}  and  the estimates in the
lemma below.
\begin{lemma}\label{lem-5-7-a}
Let $f\in\Lambda_s$. Then there exists a positive constant
$C_{\ell,s,n}$, depending only on $\ell$, $s$, and $n$, such
that, for any $(x,t),(x',t')\in\mathbb{R}_+^{n+1}$ satisfying
$|x-x'|\leq4t$ and $t'\leq t$,
\begin{align}\label{5-6}
	&	|B_\ell f(x,t)-B_\ell f(x',t')|\leq C_{\ell,s,n}
\|f\|_{\Lambda_s}D_s\big(|x-x'|,|t-t'|,t\big),\end{align}
where,  for any $a, b\in[0,\infty)$, and $ v\in(0,\infty)$,
 \begin{equation} D_s(a, b, v):= \begin{cases}    a^s+b^s&\
 \text{if $s\in(0,1)$},\\
\displaystyle a \log  \frac{8v}{a}+ b\log  \frac{8v}{b}&\ \text{if
$s=1$},\\
v^{s-1}( a+b) &\ \text{if $s\in(1,\infty)$}
\end{cases}\label{5-11:eq}	
\end{equation}
with the obvious interpretation for $a=0$ or $b= 0$.
\end{lemma}

For the moment, we take Lemma \ref{lem-5-7-a} for granted  and
 proceed with the proof of Lemma \ref{lem-8-5}.

\begin{proof}[Proof of Lemma \ref{lem-8-5} assuming Lemma
\ref{lem-5-7-a}]
 Without loss of generality, we may assume that
 $$\max\{x_{n+1}, y_{n+1}\}=y_{n+1}.$$ For simplicity, set
 $\delta:=\rho(\mathbf{x}, \mathbf{y})$. Then
 $0<\delta<\frac{1}{10}$ and, by Lemma \ref{lem-4-2zz},
\begin{equation} x_{n+1}\leq y_{n+1} \leq (1+2\delta)
x_{n+1}\leq \frac 65 x_{n+1}\ \text{and}\ \frac 12
x_{n+1}\delta \leq |\mathbf{x}-\mathbf{y}|\leq 2
x_{n+1}\delta.\label{5-11} \end{equation}
We now  estimate
\begin{align}
&\left|\frac{B_\ell f(\mathbf{x})}{x_{n+1}^s}
-\frac{B_\ell f(\mathbf{y})}{y_{n+1}^s}\right|
\le\left|\frac{1}{x_{n+1}^s}-\frac{1}{y_{n+1}^s} \right|
\left|B_\ell f(\mathbf{x}) \right|
+\frac{|B_\ell f(\mathbf{x})-B_\ell f(\mathbf{y})|}{y_{n+1}^s}.\label{5-11b}
\end{align}
For the first term on the right hand side of \eqref{5-11b},
 we use  the mean value theorem to  obtain
\begin{align*}
\left|\frac{1}{x_{n+1}^s}-\frac{1}{y_{n+1}^s} \right|
\left|B_\ell f(\mathbf{x}) \right|\leq s\frac{|x_{n+1}-y_{n+1}|}
{x^{s+1}_{n+1}}\left|B_\ell f(\mathbf{x}) \right|,
\end{align*}
which, using \eqref{5-8:eq} and \eqref{5-11}, is estimated by
\begin{equation} \label{5-13b}\lesssim \|f\|_{\Lambda_s }
\frac{|x_{n+1}-y_{n+1}|}{x_{n+1}}\lesssim  \delta
\|f\|_{\Lambda_s }.
\end{equation}

To estimate  the second term on the right hand side of
\eqref{5-11b}, we first observe that, by \eqref{5-11},
\[|x-y|\leq |\mathbf{x}-\mathbf{y}|\leq 2\delta x_{n+1}\leq
y_{n+1},\]
which means that   \eqref{5-6} is applicable to $(x,
t)=\mathbf{y}$ and $(x', t')=\mathbf{x}$.  Thus, if $s\neq 1$,
 it follows  directly from \eqref{5-6} and \eqref{5-11} that
\begin{align*}
\frac{|B_\ell f(\mathbf{x})-B_\ell
f(\mathbf{y})|}{y_{n+1}^s}\leq C_{\ell,s,n}\|f\|_{\Lambda_s}
\delta^{\alpha(s)},
\end{align*}
which, combined with \eqref{5-13b} and \eqref{5-11b}, yields the
 desired estimate \eqref{5-10-eq} for $s\neq 1$. Finally, if
 $s=1$, then,   using \eqref{5-11} and \eqref{5-6}, we obtain
\begin{align*}
|B_\ell f(\mathbf{x})-B_\ell f(\mathbf{y})| &\leq  C  \left[
|x-y| \log \left( e+\frac{y_{n+1}}{|x-y|}\right)+
|x_{n+1}-y_{n+1}|\log \left( e+\frac
{y_{n+1}}{|y_{n+1}-x_{n+1}|}\right)\right]\\
&\leq C y_{n+1}\sup_{0<t\leq 4\delta} t \log\left(e+\frac{1}{t}\right)\leq
C \sqrt{\delta}  y_{n+1},
\end{align*}
which, together with \eqref{5-13b} and \eqref{5-11b}, yields the
desired estimate \eqref{5-10-eq} for $s=1$. This proves  the
estimate  \eqref{5-10-eq} under the assumption
\eqref{5-6} and hence finishes
the proof of Lemma \ref{lem-8-5}.
\end{proof}

Finally, we prove Lemma \ref{lem-5-7-a}.

\begin{proof}[Proof of Lemma \ref{lem-5-7-a}]
By the definition \eqref{1:edu2}, we
have, for any
$x\in\mathbb{R}^n$ and   $t\in (0,\infty)$,
\begin{align*}
B_\ell f(x,t)&=f(x)-B_{\ell,t} f(x)=\frac{1}{\binom{2\ell}{\ell}}\sum_{j=-\ell}^\ell (-1)^j
\binom{2\ell}{\ell+j} B_{jt} f(x)\\
&=\frac{1}{\binom{2\ell}{\ell}} \fint_{B(\mathbf{0},1)}
\sum_{j=-\ell}^\ell (-1)^j \binom{2\ell}{\ell+j} f(x+jt z)\,
dz.
\end{align*}
However, from the definition \eqref{diff-eq}, it easily
follows that, for any $x, h\in\mathbb{R}^n$,
\[ \Delta_h^{2\ell} f(x) =\sum_{j=0}^{2\ell} \binom{2\ell} j
(-1)^j  f ( x-\ell h+jh)=\sum_{j=-\ell}^\ell
\binom{2\ell}{\ell+j} (-1)^{\ell+j} f(x+jh).  \]
Thus, we conclude that
\begin{equation}\label{5-11-b} B_\ell f(x,t)=\frac{(-1)^\ell}
{\binom{2\ell}{\ell}}
\fint_{B(\mathbf{0},1)}\Delta_{tz}^{2\ell} f(x)\,
 dz,\end{equation}
 which  implies  that
\begin{align*}
|B_\ell f(x,t)-B_\ell f(x', t')|&\leq C_{\ell,s,n}
\fint_{B(\mathbf{0},1)} \left| \Delta_{tz} ^{2\ell} f(x)-
\Delta_{t'z} ^{2\ell} f(x')\right|\, dz\\
&\leq  C_n \int_0^1 r^{n-1} \int_{\mathbb{S}^{n-1}}  \left|
\Delta_{rt \xi} ^{2\ell} f(x)- \Delta_{rt'\xi} ^{2\ell}
f(x')\right|\, d\sigma(\xi) dr.
\end{align*}
The stated estimates in \eqref{5-6} then follow from Lemma
\ref{lem-4-5-0} by straightforward calculations.
This finishes
the proof of Lemma \ref{lem-5-7-a}.
\end{proof}

\subsection{Proof of Proposition
\ref{cor-6-7-1}}

This subsection is devoted to the proof of Proposition
\ref{cor-6-7-1}.
A straightforward computation shows that (see \cite[Lemma
2]{dw})
\begin{equation}\label{4:edu}
	\mathcal{F}(B_{\ell, t} f) (\xi) = m_\ell(2\pi t\xi)
\mathcal{F}f(\xi),\ \xi\in\mathbb{R}^n,
\end{equation}
where
\begin{align}\label{8-13b}
	m_{\ell}(\xi) &:= \frac{ n \Gamma (\frac n2)}{\sqrt{\pi}
\Gamma(\frac{n+1}2)}    \frac{-2}{ \binom{2\ell}{\ell}}
\sum_{j=1}^\ell
	(-1)^j \binom{2\ell}{\ell-j} \int_0^1 \cos (j u|\xi|)
(1-u^2) ^{\frac{n-1}2} \, du.
\end{align}
The following lemma collects some useful estimates of  the
function $m_\ell$, which, in particular, imply that
$\{B_{\ell,t}\}_{t\in(0,\infty)}$ is a family of multiplier
operators satisfying Assumption \ref{a1ss}.

\begin{lemma}\textnormal{\cite[Lemma 3,\ (16),\ (23),\ (24),\ and
(25)]{dw}} \label{lem-4-3}
	\begin{enumerate}[\rm (i)]
\item  For any $\xi\in\mathbb{R}^{n}$,
\begin{equation}\label{8-15}
1-m_\ell(\xi)\sim \min\left\{1, |\xi|^{2\ell}\right\},
\end{equation}
where the positive equivalence constants depend only on $\ell$ and $n$.
		\item For any $j\in\mathbb{Z}_+$, there exists a positive
constant $C_{j,\ell,n}$, depending only on $j$, $\ell$, and
$n$, such that, for any $\xi\in\mathbb{R}^n$,
\begin{equation}\label{8-14}
			|\nabla^j m_\ell(\xi)|\leq C_{j,\ell,n}
\left(\frac{1}{1+|\xi|}\right)^{\frac{n+1}{2}}.
\end{equation}
\item There exists a constant
$\gamma_0\in (0, 1)$ such that
 $0<m_\ell (\xi)\leq \gamma_0<1$ whenever  $|\xi|\ge 1$.
		\item   $\frac{1-m_\ell(\cdot)}{|\cdot|^{2\ell}}$
extends to a positive $C^\infty$ function on $\mathbb{R}^n$.
	\end{enumerate}
	
\end{lemma}

Next, we recall that  both $s\in(0,\infty)$ and
$\ell\in\mathbb N$ are fixed parameters and  $\ell>s/2$. Given
a cube $I\in \mathcal D$, we denote by the \emph{symbol}  $c(I)$ its center.
For the proof of  Proposition \ref{cor-6-7-1}, the crucial
step  is to show the following lemma.

\begin{lemma}\label{thm-6-5-0}
Let  $\phi\in \mathcal{C}_{\mathrm{c}}^{n+1+2\ell}(\mathbb{R}^{n})$ be
such that  $\partial^\kappa
 \widehat \phi(\mathbf{0})=0$ whenever
 $\kappa\in\mathbb{Z}_+^n$ and
  $|\kappa|\leq n+2\ell$.
	For each  cube $I\subset \mathbb{R}^n$,
let
	\[ \phi_I(x):=|I|^{-\frac12} \phi \left( \frac
{x-c(I)}{\ell(I)}\right),\ x\in\mathbb{R}^{n}.\]
Then there exists a positive constant $C$,
depending only on $\ell$, $s$, $n$, and $\phi$, such that, for any
$R\in(1,\infty)$, any cube
$I\subset \mathbb{R}^n$ with $\ell(I)\leq 1$, and any
$f\in\Lambda_s$,
\begin{equation}\label{6-1}
|I|^{-\frac12-\frac sn}|\langle f, \phi_I\rangle| \leq
C\left[\sup_{\frac{\ell(I)}{4}
 < y \leq \frac{\ell(I)}{2} } \
\sup_{|x-c(I)|\leq R \ell(I)}\
\frac{|B_\ell f(x, y)|}{y^{s}}+ \frac{\|f\|_{\Lambda_s}}{R}
\right],
\end{equation}
where $B_\ell f(x,y)$ is as in \eqref{5-11-b}.
\end{lemma}

\begin{proof}
First, by translation invariance, it is enough to prove \eqref{6-1} for every cube $I\subset \mathbb{R}^n$ centered at the origin.
For the remainder of the proof, we assume that
$c(I)=\mathbf{0}$. Since both $\phi$ and the convolution
  kernel of the operator $B_{\ell,t}$ have  compact support,
without loss of generality, we may also assume that $f$ has
   compact support. In particular, this implies  that $f\in
   L^p(\mathbb{R}^{n})$ for any $p \in[1, \infty]$.

Let   $\frac{\ell(I)}4< t\leq \ell(I)$. Using \eqref{4:edu}
 and Plancherel's theorem,
we obtain
\begin{align}
\int_{\mathbb{R}^{n}} f(x) \overline{\phi_I(x)}\, dx
=\int_{\mathbb{R}^{n}}  \mathcal{F}(f-B_{\ell,t} f)(\xi )
\frac{\overline{(\mathcal{F} \phi_I)(\xi)}}{1-m_\ell (2\pi t\xi)}\,
 d\xi. \label{5-19}
\end{align}
We claim that, for any $\frac{\ell(I)}4<
 t\leq \ell(I)$,
there exists a function $\eta_t\in L^1(\mathbb{R}^n)$ such
that
\begin{equation} \mathcal{F}{\eta}_t(\xi):=\frac
{{(\mathcal{F} \phi_I)(\xi)}}{1-m_\ell(2\pi t\xi)} \ \text{and}\
|\eta_t(x)|\leq \frac{C}{t^{\frac n2} (1+\frac{|x|}{t})^{n+1}},\ \forall\,
 x\in \mathbb{R}^n.
\label{5-20} \end{equation}
For the moment, we take the claim \eqref{5-20}  for granted
and proceed with the proof of the present lemma.

Using  \eqref{5-19}, \eqref{5-20}, and  Plancherel's theorem,
we obtain, for any  $\frac{\ell(I)}4<
 t\leq \ell(I)$,
\begin{align*}
\int_{\mathbb{R}^{n}} f(x) \overline{\phi_I(x)}\, dx =
\int_{\mathbb{R}^{n}} \left[f(x)-B_{\ell, t} f(x)\right]
\overline{\eta_t(x)}\, dx.
\end{align*}
Integrating both sides of this identity  over
$\frac{\ell(I)}4< t\leq \frac{\ell(I)}2$ yields
\begin{align*}
\int_{\mathbb{R}^n} f(x) \overline{\phi_I(x)}\, dx & =\frac{1}{\log 2} \int_{\frac{\ell(I)}4}^{\frac{\ell(I)}2} \left[
\int_{\mathbb{R}^n}  \{f(x)-B_{\ell,y} f(x)\}
\overline{\eta_y(x)}\, dx \right]\frac{dy}{y}.
\end{align*}
By the inequality in \eqref{5-20}, this  implies
\begin{align*}
\left|\int_{\mathbb{R}^n} f(x) \overline{\phi_I(x)}\,
dx\right|&\leq C_n |I|^{-\frac12}\int_{\mathbb{R}^n} \frac{1}{(1+\frac{|x|}{\ell(I)})^{n+1}}\left[
\int_{\frac{\ell(I)}{4}}^{\frac{\ell(I)}{2}} |B_\ell f(x,y)|\,\frac{dy}{y}\right] dx\\
&\lesssim
 |I|^{-\frac12+\frac sn}\int_{\mathbb{R}^{n}} \frac{1}{(1+\frac{|x|}{\ell(I)})^{n+1}}\left[ \sup_{\frac{\ell(I)}{4}<
 y\le\frac{\ell(I)}{2}} \frac{|B_\ell f(x,y)|}{y^{s}}\right] dx.
\end{align*}
We break this last integral over $\mathbb{R}^n$ into two
parts  $\int_{|x|\leq R \ell(I)} +\int_{|x|>R\ell(I)}$ and
use Lemma \ref{dsfad} to estimate the second part. We then
find that
\begin{align*}
|I|^{-\frac 12-\frac sn}\left|\int_{\mathbb{R}^{n}} f(x)
\overline{\phi_I(x)}\, dx\right|
 &\lesssim \left[\sup_{\frac{\ell(I)}{4}< y \leq
 \frac{\ell(I)}{2}}\ \sup_{|x|\leq R \ell(I)}\   \frac{|B_\ell f(x, y)|}{y^{s}}\right]   \int_{|z|\leq R}  \frac{1}{(1+|z|)^{n+1} }\, dz \\
  &\quad+ \|f\|_{\Lambda_s} \int_{|x|>  R } \frac{1}{(1+|x|)^{n+1} } dx\\
  &\lesssim \sup_{\frac{\ell(I)}{4}< y \leq \frac{\ell(I)}{2}}\
  \sup_{|x|\leq R \ell(I)}\   \frac{|B_\ell f(x, y)|}{y^{s}}+ \frac{\|f\|_{\Lambda_s}}{R},
\end{align*}
which gives the desired estimate \eqref{6-1}.

It remains to prove the claim  \eqref{5-20}.  Fix
$\frac{\ell(I)}{4}< t\leq \ell(I)$, and let
\[ \Theta(\xi; t):=\frac{{(\mathcal{F}
\phi_I)(\xi)}}{1-m_\ell(2\pi t\xi)},\ \xi\in\mathbb{R}^n.\]
Clearly,
\begin{equation}\label{5-24a}\Theta(\xi; t)=|I|^{\frac12}\frac
{\widehat \phi(\ell(I) \xi)}{1-m_\ell (2\pi t\xi)}.\end{equation}
Since $\phi\in \mathcal{C}_c^{n+1+2\ell}(\mathbb{R}^{n})$, it
follows that  $\widehat \phi\in C^\infty(\mathbb{R}^n)$ and
\begin{equation}\label{5-24} |\partial^\beta \widehat
\phi(\xi)|\leq C_\beta\frac{1}{(1+|\xi|)^{n+1+2\ell}},\ \forall\,
\xi\in\mathbb{R}^n,\ \beta\in\mathbb{Z}_+^n.\end{equation}
Furthermore,  since $\partial^\kappa
 \widehat \phi(\mathbf{0})=0$ for all
 $\kappa\in\mathbb{Z}_+^n$ with
  $|\kappa|\leq n+2\ell$, it follows from Taylor's theorem that
(derivatives understood in the weak sense for $|\beta|=n+1$)
  \begin{equation} \label{5-25}\left|\partial^\beta \left (
  \frac{\widehat \phi(\xi)}{|\xi|^{2\ell}}\right)\right|\lesssim 1
  \ \text{whenever $|\xi|\leq 1$ and $|\beta|\leq
  n+1$}.\end{equation}
Combining \eqref{5-24} with \eqref{5-25} and taking into
account that $\frac{\ell(I)}{4}< t\leq \ell(I)$, we use
Leibniz's formula to conclude that,  for any $\beta\in \mathbb{Z}_+^n$
with $|\beta|\leq n+1$,
\begin{equation}
\left|\partial^\beta \left(\frac{ \widehat \phi(\ell(I)
\frac{\xi}{t})}{ |\xi|^{2\ell}}\right)\right|\leq C_\beta \frac{1}{(1+|\xi|)^{n+1+2\ell}}
,\ \forall\,
\xi\in\mathbb{R}^n.\label{5-21}
\end{equation}

Next,  for any $\kappa\in\mathbb{Z}_+^n$ with  $|\kappa|\leq
n+1$, we use \eqref{5-24a} to  write
\begin{align*}
\left|\partial_\xi^\kappa\left[\Theta\left(\frac{\xi}{t}; t\right)\right]\right|&=
|I|^{\frac12}  \left| \partial^\kappa\left( \frac{
|\xi|^{2\ell} }{1-m_\ell (2\pi \xi)}     \frac{ \widehat
\phi(\ell(I)\frac{\xi}{t})}{
|\xi|^{2\ell}}\right)\right|,\end{align*}
which, using Leibniz's formula,  \eqref{5-21}, and  Lemma
\ref{lem-4-3}, is estimated by
$\lesssim t^{\frac n2}( \frac{1}{|\xi|+1})^{n+1}.$
In particular, this implies that
$$\frac{\left\|\partial^\kappa
\left[\Theta\left(\frac{\cdot}{t}; t\right)\right]\right\|_1}{t^{\frac n2}}\lesssim 1\
\text{whenever}\ |\kappa|\leq n+1.$$
Thus, we can define the function $\eta_t$ by
$ \eta_t:=\mathcal{F}^{-1} [\Theta(\cdot; t)]$. Moreover, by
Fourier's inversion formula, we  have
\[ t^{\frac n2} |\eta_t(tx)|\lesssim\frac{1}{(1+|x|)^{n+1}},\ \forall\,
x\in\mathbb{R}^n.\]
The claim  \eqref{5-20} then follows.
This finishes the proof of Lemma \ref{thm-6-5-0}.
\end{proof}

\begin{proof} [Proof of Proposition \ref{cor-6-7-1}]
Let $(x, y)\in T_j(s, f, \varepsilon)$.
First, by \eqref{4-8-0},  there exist $I\in \mathcal D_j$ and
$l\in\mathcal{N}$ such that
$$|I|^{-\frac12-\frac sn}|\langle f, \psi_{(l,
I)}\rangle|>\varepsilon\ \hspace{1cm}  \text{[i.e., $I\in
W_j(s, f, \varepsilon)$] }$$
  and $(x, y)\in T(I)$; namely, $x\in I$ and $2^{-j-1}<y\leq
  2^{-j}$.

  Next, recall that $\psi_{(l,I)}=(\psi_l)_I$, $\psi_l\in
  \mathcal{C}_{\mathrm{c}}^L$, and $L\ge n+1+2\ell$. Moreover,
  \eqref{3-1-eq} implies that $\partial^\kappa \widehat
  \psi_l(\mathbf{0})=0$ for every $\kappa\in\mathbb{Z}_+^n$
  with $|\kappa|\leq L$. Thus, applying Lemma \ref{thm-6-5-0}
  to the function $\phi=\psi_l$ yields, for any
  $R\in(1,\infty)$,
  \begin{align*}
  \varepsilon&<|I|^{-\frac12-\frac sn}|\langle f, \psi_{(l,
  I)}\rangle|\leq C \sup_{\frac{\ell(I)}{4} < t \leq
  \frac{\ell(I)}{2}}\ \sup_{|u-c(I)|\leq R \ell(I)} \frac{|B_\ell f(u, t)|}{t^{s}}+C\frac{\|f\|_{\Lambda_s}}{R}.
\end{align*}
 Choosing $R>n$ sufficiently large so that $C\frac{\|f\|_{\Lambda_s}}{R}<\frac \varepsilon2$, we obtain
 \[ \sup_{\frac{\ell(I)}{4} < t \leq \frac{\ell(I)}{2}}\
 \sup_{|u-c(I)|\leq R \ell(I)} \ \frac{|B_\ell f(u, t)|}{t^{s}}>\frac{1}{2C}\varepsilon =c\varepsilon.\]
 Thus,  there must exist $(u, t)\in\mathbb{R}_+^{n+1}$ such
 that
 $$ 2^{-j-3}=\frac{\ell(I)}{4}<t\leq \frac{\ell(I)}{2} =2^{-j-1},\ \
 |u-c(I)|\leq R 2^{-j},$$
 and
$\frac{|B_\ell f(u, t)|}{t^{s}} >c\varepsilon.$
 In particular, this implies that
 \begin{equation}\label{5-22}
  (u,t)\in B_{\ell, j+1}(s, f, c\varepsilon)\cup B_{\ell,
  j+2}(s, f, c\varepsilon).\end{equation}
 On the other hand, since $(x, y)\in T(I)$, we have
$t\leq 2^{-j-1}<y\leq 2^{-j} \leq 2^3 t,$
 and
 \[ |x-u|\leq |u-c(I)|+|x-c(I)|\leq 2R \ell(I).\]
 By Lemma \ref{lem-3-2-0}, this implies that
 \begin{equation}\label{5-23}(x,y)\in B_\rho((u,t),CR).\end{equation}
Finally, combining \eqref{5-22} with \eqref{5-23}, we obtain
 \[ (x,y)\in  [B_{\ell, j+1}(s, f, c\varepsilon)]_{CR}\cup
 [B_{\ell, j+2}(s, f, c\varepsilon)]_{CR}.\]
  Since this holds for every $(x, y)\in T_j(s, f,
  \varepsilon)$, the conclusion of Proposition \ref{cor-6-7-1}
   then follows.
This finishes the proof of Proposition \ref{cor-6-7-1}.
\end{proof}

\subsection{Proof of Proposition \ref{cor-6-7-0}}

Proposition  \ref{cor-6-7-0} is a direct consequence of the
following lemma.

\begin{lemma} \label{lem-4-2}
There exists a positive constant $C_{\ell,s,n}$, depending
only on $\ell$, $s$, and $n$, such that, for any
$f\in\Lambda_s$, $x\in\mathbb{R}^n$, and $t\in(0,1]$,
\begin{align*}
\frac{|f(x) -B_{\ell, t} f(x)|}{t^{s}}&\leq C_{\ell,s,n}
\sup_{ \frac{t}{8\ell}< y \leq \frac{t}{2}} \ \sup_{|x'-x|\leq
4\ell  t} \frac{\Delta_{2\ell} f (x', y)}{y^{s}}.
\end{align*}
\end{lemma}

\begin{proof}
Using \eqref{5-11-b}, we have
\begin{align}
|B_\ell f(x,t)| &=\frac{1}{\binom{2\ell}{\ell}}
\left|
\fint_{B(\mathbf{0},1)}
\Delta_{tz}^{2\ell} f(x)\, dz\right|
\leq  C_{\ell}\frac{\int_{\mathbb{S}^{n-1}} \left[ \int_0^t
\rho^{n-1}  | \Delta_{\rho\xi}^{2\ell} f(x)|\,d\rho\right] \,
d\sigma(\xi)}{t^{n}}\notag\\
&\leq  C \sup_{\xi\in\mathbb{S}^{n-1}} \frac{\int_0^t|
\Delta_{\rho\xi}^{2\ell} f(x)|\,d\rho}{t}.\label{5-26}
\end{align}

To  estimate the integral in \eqref{5-26},  we use the
following combinatorial identity: for any $\rho, \sigma\in
\mathbb{R}$, $r\in\mathbb N$, and  $ h\in \mathbb{R}^n$,
\begin{align*}
&(\tau_{\rho h}-I)^{r} =\sum_{k=1}^{r} (-1)^k \binom{r} k
\left[ ( \tau_{k\sigma h}-I)^{r} \tau_{k\rho h}
-(\tau_{(\rho+k\sigma)h}-I)^{r}\right],
\end{align*}
where  $\tau_hf(x)=f(x+h)$ and the \emph{symbol}  $I$ denotes the identity
operator.
Letting $r=2\ell$ and  $h=\frac \xi2$, and taking into account that
$\Delta_h^r=(\tau_{h/2}-\tau_{-h/2})^r$, we conclude that,  for any
$\rho, \sigma\in\mathbb{R}$, $x\in\mathbb{R}^n$, and
$\xi\in\mathbb{S}^{n-1}$,
\begin{align*}
	\Delta_{\rho\xi}^{2\ell} f(x)=\sum_{k=1}^{2\ell} (-1)^k
\binom{2\ell}k \left[ \Delta_{k\sigma\xi}^{2\ell} f (x+(\ell
k\sigma -\ell \rho+k\rho)\xi)-\Delta_{(\rho
+k\sigma)\xi}^{2\ell} f(x+\ell k\sigma\xi)\right].
\end{align*}
Take the supremum on both sides of this last identity  over $\sigma\in
[ \frac{t}{4\ell}, \frac{t}{2\ell}]$ yields
\begin{align*}
	| \Delta_{\rho\xi}^{2\ell} f(x)|&\lesssim
\max_{1\leq k\leq 2\ell}  \sup_{\frac{t}{4\ell}\le \sigma\le\frac{t}{2\ell}}   \left[\left| \Delta_{k\sigma\xi}^{2\ell} f (x+(\ell k\sigma
-\ell \rho+k\rho)\xi)\right|+
\left|
 \Delta_{(\rho +k\sigma)\xi}^{2\ell} f(x+\ell
 k\sigma\xi)\right| \right].\end{align*}
 Performing, respectively, the changes of variables $v= k\sigma $ and
  $v=k\sigma+\rho$,  we obtain, for any $\rho
   \in[0, t]$ and  $\xi\in\mathbb{S}^{n-1}$,
	\begin{align*}
| \Delta_{\rho\xi}^{2\ell} f(x)|&
	\lesssim
 \sup_{\frac{t}{4\ell}< v \leq 2 t} \ \sup_{|x'-x|\leq 2 \ell
 t}  | \Delta_{v\xi}^{2\ell} f (x')|.
\end{align*}
Substituting this  estimate  into  \eqref{5-26} yields,
for any $t\in(0,1]$ and $x\in\mathbb{R}^n$,
\begin{align*}
\frac{|B_\ell f(x,t)|}{t^s}&\leq C
\sup_{\xi\in\mathbb{S}^{n-1}} \sup_{0\leq \rho\leq t}
\frac{|\Delta_{\rho\xi}^{2\ell} f(x)|}{t^s}\leq C  \sup_{\frac{t}{4\ell}<|h|\leq 2 t} \
\sup_{|x'-x|\leq 2\ell t}\frac{|\Delta_{h}^{2\ell} f
(x')|}{|h|^s}.
\end{align*}

To complete the proof of Lemma \ref{lem-4-2}, it is enough to
show that
\begin{equation}\label{5-27}
\sup_{\frac{t}{4\ell}< |h|\leq 2 t} \ \sup_{|x'-x|\leq
2\ell t} | \Delta_{h}^{2\ell} f (x')|
 \leq C \sup_{\frac{t}{8\ell}< y \leq \frac{t}{2}} \
 \sup_{|x'-x|\leq 4\ell t}   \Delta_{2\ell} f (x', y).
\end{equation}
For the proof of \eqref{5-27}, we use  the following
well-known formula for finite differences (see, for instance,
 \cite[p. 37]{dt}): for any $z, h\in\mathbb{R}^n$, and $r,
 m\in\mathbb N$
$$
\Delta_{mh}^{r} f(z)=\sum_{v_1=0}^{m-1} \cdots
\sum_{v_r=0}^{m-1} \Delta_h^{r}
f\left(z+\left(v_1+\cdots+v_r-\frac{mr}2\right) h\right).
$$
In particular, this formula implies that, for any
$m\in\mathbb{N}$, and  $h, z\in\mathbb{R}^n$,
\begin{align}\label{fsadf}
\left|\Delta^{2\ell}_{mh}f(z)\right|\lesssim\sup_{|z-z'|\leq
\ell |mh|}
\left|\Delta^{2\ell}_{h}f(z')\right|.
\end{align}
Using \eqref{fsadf} with $m=4$, we obtain, whenever $\frac{t}{2}< |h|\leq 2 t$ and $|x'-x|\leq 2\ell t$,
\begin{align*}
 | \Delta_{h}^{2\ell} f (x')|\lesssim \sup_{|z-x'|\leq \ell
 |h|}
\left|\Delta^{2\ell}_{h/4 }f(z)\right|\lesssim     \sup_{
\frac{t}{8}< |h'|\leq \frac{t}{2}}\ \sup_{|z-x|\leq 4\ell t}
\left|\Delta_{h'}^{2\ell} f(z)\right|;
\end{align*}
that is,
\[
\sup_{\frac{t}{2}< |h|\leq 2 t}\   \sup_{|x'-x|\leq 2\ell
t}  | \Delta_{h}^{2\ell} f (x')|\lesssim  \sup_{ \frac{t}{8}< |h|\leq \frac{t}{2}}  \sup_{|z-x|\leq 4\ell t}
\left|\Delta_{h}^{2\ell} f(z)\right|.
\]
It follows that
\begin{align*}
\sup_{\frac{t}{4\ell}< |h|\leq 2 t} \ \sup_{|x'-x|\leq
2\ell t} | \Delta_{h}^{2\ell} f (x')|&\leq \sup_{\frac{t}{4\ell}< |h|\leq \frac{t}{2}} \ \sup_{|x'-x|\leq 2\ell t}| \Delta_{h}^{2\ell} f (x')|
+\sup_{\frac{t}{2}< |h|\leq 2 t} \ \sup_{|x'-x|\leq 2\ell
t}| \Delta_{h}^{2\ell} f (x')| \\
&\lesssim \sup_{ \frac{t}{8\ell}< |h|\leq \frac{t}{2} }
\sup_{|z-x|\leq 4\ell t} \left|\Delta_{h}^{2\ell} f(z)\right|.
\end{align*}
This implies the desired estimate  \eqref{5-27} and hence
finishes the proof of Lemma \ref{lem-4-2}.
\end{proof}

\begin{proof} [Proof of Proposition \ref{cor-6-7-0}]
Let $(x, t)\in B_{\ell, j}(s,f,\varepsilon)$. Then
$2^{-j-1}<t\leq 2^{-j}$ and, by Lemma \ref{lem-4-2},
$$\varepsilon<
\frac{|f(x)-B_{\ell, t} f(x)|}{t^{s}}\lesssim \sup_{
\frac{t}{8\ell}< y \leq \frac{t}{2}} \ \sup_{|x'-x|\leq 4\ell
t} \frac{\Delta_{2\ell} f (x', y)}{y^{s}}.$$
Thus,  there exists $(x', y)\in \mathbb{R}_+^{n+1}$ such that
\begin{equation} \label{5-29}2^{-m-j-1}\leq \frac{2^{-j-4}}{\ell}
<\frac{t}{8\ell} <y\leq \frac{t}{2}\leq 2^{-j-1},  \
\hspace{0.5cm}  |x'-x|\leq 4\ell t\leq 32 \ell^2
y,\end{equation} and
\[  \frac{\Delta_{2\ell} f (x', y)}{y^{s}}  >c\varepsilon.\]
In particular, this implies that
\begin{equation} (x', y) \in \bigcup_{i=1}^m S_{2\ell, j+i}
(s, f, c\varepsilon).\label{5-30}\end{equation}
On the other hand, \eqref{5-29} implies
\[ (x, t)\in \left\{ (u, v)\in \mathbb{R}^n\times (0, 1]:\
|u-x'|\leq 32 \ell^2 y,\ 2y\leq v \leq 8\ell y\right\}.\]
By Lemma \ref{lem-3-2-0}, there exists a constant
$R=C\ell^2\in(1,\infty)$ such that
\[ (x, t)\in B_\rho\left( (x', y), R\right).\]
It then follows from \eqref{5-30} that
\[ (x, t) \in \bigcup_{i=1}^m \left[S_{2\ell, j+i} (s, f,
c\varepsilon)\right]_R.\]
Since this holds for an arbitrary $(x, t)\in B_{\ell,
j}(s,f,\varepsilon)$, we conclude that
\[ B_{\ell, j}(s,f,\varepsilon)\subset \bigcup_{i=1}^m
\left[S_{2\ell, j+i} (s, f, c\varepsilon)\right]_R,\]
which is as desired.
This finishes
the proof of Proposition \ref{cor-6-7-0}.
\end{proof}

\section{Proof of Theorem \ref{thm-7-11} in the Case of Ball Average
Operators under Assumption \ref{pplp}}\label{sec:6}

This section is devoted to  the proof of  Theorem
\ref{thm-7-11} for the special case of $T_{\ell, t}=B_{\ell,
t}$.
Let us first recall the following symbols: $\ell$ is  a fixed
integer such that $s\in(0,\infty)$ and $\ell>s/2$;   the \emph{symbol} $B_{\ell, t}$,
$t\in(0,\infty)$, denotes the ball average operator of order
$2\ell$  as in \eqref{1:edu2};     $X$ is  a quasi-normed
lattice
of function sequences;  $\Lambda_X^{s}$ is the
Daubechies $s$-Lipschitz $X$-based space for a fixed
$s\in(0,\infty)$; the \emph{symbol} $L$ denotes the regularity  of the
Daubechies wavelet
system $\{\psi_\omega\}_{\omega\in\Omega}$. We keep these
symbols throughout this section.

For the reader's convenience, we reformulate Theorem
\ref{thm-7-11} for the case of $T_{\ell, t}=B_{\ell, t}$ as
follows.

\begin{theorem}\label{thm-6-2}
Assume that $L\ge n+1+2\ell$ and  $X$  satisfies  Assumption
\ref{pplp} for some  Carleson-type
measure $\nu:
\mathscr{P}_{\mathbb{Z}_+}
(\mathbb{R}^{n+1}_+)\rightarrow [0,\infty]$.
Then,
for any $f\in\Lambda_s$, one has
\begin{align*}
 d\left(f,
\Lambda_X^{s}\right)_{\Lambda_s}&\sim \varepsilon_{X,\nu}^0+
\varepsilon_{X, B, \nu},
\end{align*}
where $\varepsilon_{X,\nu}^0$ is as in \eqref{3-11c},
\begin{align*}
\varepsilon_{X, B,
\nu}:&=\inf\left\{\varepsilon\in(0,\infty):\
\nu\left(\left\{B_{\ell,j}(s,f,
\varepsilon)\right\}_{j\in\mathbb Z_+}\right)<\infty\right\},
\end{align*}
and the positive constants of equivalence are independent of $f$.
\end{theorem}

\begin{proof}
 First, we  prove the upper bound:
\begin{align}\label{6-2a}
 d\left(f, \Lambda_X^{s}
\right)_{\Lambda_s }&\lesssim \varepsilon_{X,\nu}^0+
\varepsilon_{X, B, \nu}.
\end{align}
By Lemma \ref{thm-216}, it is enough to show that
\[ \varepsilon_{X, W}\lesssim \varepsilon_{X,\nu}^0+
\varepsilon_{X, B, \nu},\]
where
\[ \varepsilon_{X, W}:=\inf\left\{\varepsilon\in(0,\infty):\
 \left\|\left\{
\sum_{I\in W_j^0(s, f, \varepsilon)}
\mathbf{1}_{I}
\right\}_{j\in\mathbb{Z}_+}
\right\|_{X}<\infty\right\}.\]
Since, for any $j\in\mathbb{Z}_+$,
\begin{align*}
\sum_{I\in W_j^0(s, f, \varepsilon)}
\mathbf{1}_{I}
&=
\sum_{I\in V_0(s, f, \varepsilon)}
\mathbf{1}_{I}\mathbf{1}_{\{j\in\mathbb{Z}_+:j=0\}}
+
\sum_{I\in W_j(s, f, \varepsilon)}
\mathbf{1}_{I},
\end{align*}
where $V_0(s, f, \varepsilon)$ is as in \eqref{3-5eq}.
It follows from the lattice property  of $\|\cdot\|_X$ that
\begin{align*} & \left\|\left\{
\sum_{I\in W_j^0(s, f, \varepsilon)}
\mathbf{1}_{I}
\right\}_{j\in\mathbb{Z}_+}
\right\|_{X}<\infty
\iff & \left\|\left\{
\sum_{I\in W_j(s, f, \varepsilon)}
\mathbf{1}_{I}
\right\}_{j\in\mathbb{Z}_+}
\right\|_{X}+  \left\|\left(
\sum_{I\in V_0(s, f, \varepsilon)}
\mathbf{1}_{I}
\right) e_0
\right\|_{X}<\infty.
\end{align*}
On the other hand, however, applying  Assumption \ref{pplp} to
the collections $\mathcal{A}=W(s,f,\varepsilon)$ and
$\mathcal{A}=V_0(s,f,\varepsilon)$ respectively, we obtain
\begin{align*}
\left\|\left\{
\sum_{I\in W_j(s, f, \varepsilon)}
\mathbf{1}_{I}
\right\}_{j\in\mathbb{Z}_+}
\right\|_{X}<\infty&\iff \nu\left(\left\{T_{j}(s,f,
\varepsilon)
\right\}_{j\in\mathbb{Z}_+}\right)<\infty
\end{align*}
and
\begin{align*}
 \left\|\left(
\sum_{ I\in V_0(s, f, \varepsilon)}
\mathbf{1}_{I}\right) e_0
\right\|_{X}<\infty&\iff \nu\left(\bigcup_{I\in V_0(s, f,
\varepsilon)}
T(I)\right)<\infty.
\end{align*}
It follows that
\[ \varepsilon_{X,W}\leq \varepsilon_{X,\nu}^0+\varepsilon_{X,
W,\nu},\]
where
\begin{align*}
 \varepsilon_{X,
 W,\nu}:&=\inf\left\{\varepsilon\in(0,\infty):\
 \nu\left(\left\{T_{j}(s,f, \varepsilon)
\right\}_{j\in\mathbb{Z}_+}\right)<\infty \right\}.
\end{align*}
Thus, for the proof of the upper estimate \eqref{6-2a}, we
have reduced to showing that
\begin{equation}\label{6-3}
\varepsilon_{X, W,\nu}\lesssim \varepsilon_{X, B,\nu}.
\end{equation}

To prove \eqref{6-3}, let  $\varepsilon\in(0,\infty)$ and
use  Proposition  \ref{cor-6-7-1}.  By the monotonicity of
$\nu$ [i.e.,  Definition \ref{Debqf2s}(i)], we can then find
a constant $R\in(1,\infty)$ such that
\begin{align*}
\nu\left(\left\{T_{j}(s,f, \varepsilon)
\right\}_{j\in\mathbb{Z}_+}\right) \lesssim
\nu\left(\left\{\left(B_{\ell,j+1}(s,f, c\varepsilon)\right)_R
\right\}_{j\in\mathbb{Z}_+}\right),
\end{align*}
where $c\in (0, 1)$ is independent of $f$, $R$, $j$, and
$\varepsilon$.
By Lemma \ref{dda2f} (ii), for any $\delta\in (0, 1)$, the
sets
$\{(B_{\ell,j+1}(s,f, c\varepsilon))_\delta\}_{j\in\mathbb{Z}_+}$
have Property I with uniform constants. Thus, it follows from
Definition \ref{Debqf2s}(iv)  that, for any $\delta\in (0,
1)$,
\[\nu\left(\left\{\left(B_{\ell,j+1}(s,f,
c\varepsilon)\right)_R
\right\}_{j\in\mathbb{Z}_+}\right)<\infty\iff
\nu\left(\left\{\left(B_{\ell,j+1}(s,f,
c\varepsilon)\right)_\delta
\right\}_{j\in\mathbb{Z}_+}\right)<\infty.\]
On the other hand, however,  by  Proposition \ref{thm-3adf}
and both (i) and (ii)
of Definition \ref{Debqf2s},  we can find a
constant  $\delta\in (0, 1)$, depending on $f$ and
$\varepsilon$, such that
\[ \nu\left(\left\{\left(B_{\ell,j+1}(s,f,
c\varepsilon)\right)_\delta
\right\}_{j\in\mathbb{Z}_+}\right)\lesssim
\nu\left(\left\{\left(B_{\ell,j}(s,f,
\frac{c\varepsilon}{2})\right)
\right\}_{j\in\mathbb{Z}_+}\right).\]
Thus, the following implication holds:
\[\nu\left(\left\{\left(B_{\ell,j}(s,f,
\frac{c\varepsilon}{2})\right)
\right\}_{j\in\mathbb{Z}_+}\right)<\infty\implies
\nu\left(\left\{T_{j}(s,f, \varepsilon)
\right\}_{j\in\mathbb{Z}_+}\right)<\infty,\]
from which the desired inequality \eqref{6-3} follows. This
proves the upper estimate \eqref{6-2a}.

Next, we show the lower estimate:
\begin{align}
\varepsilon_{X,\nu}^0+
\varepsilon_{X, B,
\nu}&\lesssim d\left(f, \Lambda_X^{s}
\right)_{\Lambda_s }.\label{modq}
\end{align}
By Lemma \ref{thm-711}, it is enough to show that
\begin{equation} \label{6-5}
\varepsilon_{X,B, \nu} \lesssim \varepsilon_{X, S, \nu}.
\end{equation}
Using  Proposition  \ref{cor-6-7-0} and both (i) and (ii) of Definition
\ref{Debqf2s},
we find a constant  $R\in(1,\infty)$ such that
\begin{align*}
\nu\left(\left\{B_{\ell,j}(s,f,
\varepsilon)\right\}_{j\in\mathbb{Z}_+}\right)&\lesssim
\nu\left(\left\{\left(S_{2\ell,j+1}(s,f,
c\varepsilon)\right)_R\right\}_{j\in\mathbb{Z}_+}\right),
\end{align*}
where the positive constant $c\in (0, 1)$ is independent of
$\varepsilon$, $f$, and $R$.
Similar to the proof of \eqref{6-3}, using Lemma
\ref{dda2f}(ii) and  Definition \ref{Debqf2s}(iv), we
conclude   that, for any $\delta\in (0, 1)$,
\[\nu\left(\left\{\left(S_{2\ell,j+1}(s,f,
c\varepsilon)\right)_R
\right\}_{j\in\mathbb{Z}_+}\right)<\infty\iff
\nu\left(\left\{\left(S_{2\ell,j+1}(s,f,
c\varepsilon)\right)_\delta
\right\}_{j\in\mathbb{Z}_+}\right)<\infty.\]
On the other hand, however,  by  Lemma  \ref{thm3adf} and both (i) and (ii) of
Definition \ref{Debqf2s},  there exists a
constant  $\delta\in (0, 1)$, depending on $f$ and
$\varepsilon$, such that
\[ \nu\left(\left\{\left(S_{2\ell,j+1}(s,f,
c\varepsilon)\right)_\delta
\right\}_{j\in\mathbb{Z}_+}\right)\lesssim
\nu\left(\left\{\left(S_{2\ell,j}(s,f,
\frac{c\varepsilon}{2})\right)
\right\}_{j\in\mathbb{Z}_+}\right).\]
Thus, the following implication holds:
\[\nu\left(\left\{\left(S_{2\ell,j}(s,f,
\frac{c\varepsilon}{2})\right)
\right\}_{j\in\mathbb{Z}_+}\right)<\infty\implies
\nu\left(\left\{B_{\ell,j}(s,f, \varepsilon)
\right\}_{j\in\mathbb{Z}_+}\right)<\infty,\]
from which  \eqref{6-5} follows. This proves the lower
estimate \eqref{modq} and
hence finishes
the proof of Theorem \ref{thm-6-2}.
\end{proof}

\section{Proof of Theorem \ref{thm-2-66} (General Multiplier Operator
Characterization of $d(f,\!\Lambda_{\!X}^{\!s})_{\!\Lambda_s}$ under Assumptions
\ref{a1ss} and \ref{a1}) via Propositions
\ref{thm-3adf2}, \ref{cor-6-7-2}, and
\ref{prop-7-4}}\label{oijjl2}

This section is dedicated to proving the main results,
Theorems \ref{thm-2-66} and \ref{thm-7-11}, for general
multiplier operators. Similar to the approach used for ball
average operators (i.e., the proofs of Theorems \ref{thm-2-6}
and \ref{thm-6-2}), the proofs of our main results can be
reduced to establishing three propositions. These propositions
are analogues of Propositions \ref{thm-3adf}, \ref{cor-6-7-1},
and \ref{cor-6-7-0}, respectively.

Let $s\in(0,\infty)$.
Recall that $\mu$ is a  fixed  Borel signed measure on
$\mathbb{R}^n$ satisfying Assumption \ref{a1ss}, and
$\{T_{\ell, t}\}_{t\in(0,\infty)}$ is  the family of
convolution  operators   as in \eqref{1-5-eq}, where
$\ell$ is a fixed integer with $\ell>\frac s2$.
 Throughout this section, the letter $c$ represents  a
 constant in $(0, 1)$ that depends only on $L$, $s$, $\ell$,
 and $n$, while  the \emph{symbol}  $R$ denotes   a large constant that may
 depend on $f$, $\varepsilon$, and  other parameters. However,
 the  dependence of $R$ on these parameters is inessential  to
  the proofs of our main theorems.

The first proposition, which is analogous to Proposition
\ref{thm-3adf} for general multiplier operators, provides an
estimate for the neighborhood of the set $E_{\ell, j}(s,
f,\varepsilon)$  under the hyperbolic metric.

\begin{proposition}\label{thm-3adf2}
Given $f\in\Lambda_s$ and positive constants
$\varepsilon>\varepsilon_1$, there exists a positive constant
$\delta\in(0,1)$, depending only on $\|f\|_{\Lambda_s}$, $\varepsilon$,
$\varepsilon_1$,
and the framework parameters, such
that, for any $j\in\mathbb N$,
$$
[E_{\ell,j}(s, f, \varepsilon)]_\delta\subset E_{\ell,j-1}(s,
f, \varepsilon_1)\cup
E_{\ell,j}(s, f, \varepsilon_1)\cup E_{\ell,j+1}(s, f,
\varepsilon_1).
$$
where $[E_{\ell,j}(s, f, \varepsilon)]_\delta$ is as in
\eqref{def:AR} with $A:=E_{\ell,j}(s, f, \varepsilon)$ and
$R:=\delta$.

\end{proposition}

The second proposition,  analogous  to  Proposition
\ref{cor-6-7-1} for general multiplier operators, provides a
lower bound for the neighborhood of the  set $E_{\ell, j} (s,
f,\varepsilon)$ using  wavelet expansions.

\begin{proposition}\label{cor-6-7-2}
Assume that $L\geq n+\gamma$,  $f\in\Lambda_s$, and
$\varepsilon\in(0,\infty)$.
Then there exist a positive integer $m\ge2$, depending only on
$n$, $\gamma$, and $\mu$, and a positive constant $R\in(1,\infty)$,
depending only on $\|f\|_{\Lambda_s}$, $\varepsilon$,
and the framework parameters,, such that, for any $j\in\mathbb Z_+$,
$$T_j(s,f,\varepsilon)
\subset\bigcup_{i=1}^m \left[E_{\ell,j+i}(s,f, c\varepsilon)
\right]_R,$$
where $T_j(s,f,\varepsilon)$ is as in
\eqref{4-8-0}, and, for each $i\in\{1,\ldots,m\}$,
$\left[E_{\ell,j+i}(s,f, c\varepsilon)\right]_R$ is as in
\eqref{def:AR} with $A:=E_{\ell,j+i}(s,f, c\varepsilon)$.
\end{proposition}

The third proposition,  analogue of Proposition
\ref{cor-6-7-0},  provides an upper bound for  the
neighborhood of the  set $E_{\ell, j} (s, f,\varepsilon)$ by
using  finite differences.

\begin{proposition}\label{prop-7-4}
Given   $\varepsilon\in(0,\infty)$
and $f\in\Lambda_s$, there exists a positive constant
$R\in(1,\infty)$, depending only on $\|f\|_{\Lambda_s}$, $\varepsilon$,
and the framework parameters, such that, for any
$j\in\mathbb{Z}_+$,
$$E_{\ell,j}(s,f, \varepsilon)\subset \bigcup_{i=1}^m
\left[S_{2\ell, j+i}(s,f, c\varepsilon)\right]_R,$$
where $m$ is the integer such that $2^{m-4}\leq \ell
<2^{m-3}$, and, for each $i\in\{1,\ldots,m\}$,
$\left[S_{2\ell, j+i}(s,f, c\varepsilon)\right]_R$ is as in
\eqref{def:AR} with $A:=S_{2\ell, j+i}(s,f, c\varepsilon)$.
\end{proposition}

Theorems \ref{thm-2-66} and \ref{thm-7-11}  follow directly
from Propositions \ref{thm-3adf2}, \ref{cor-6-7-2}, and
\ref{prop-7-4}. Since their proofs are
almost identical to those of Theorems \ref{thm-2-6} and
\ref{thm-6-2}, we omit the details.

The remainder  of this section is devoted to the proofs of
Propositions \ref{thm-3adf2}, \ref{cor-6-7-2}, and
\ref{prop-7-4}, which  rely on the corresponding results for
ball average operators  established in Sections \ref{oijjl}
and \ref{sec:6}, as well as several new technical lemmas.

\subsection{Proof of Proposition \ref{thm-3adf2}}

  We start with the following characterization of the space
  $\Lambda_s$ under Assumption \ref{a1ss},  which can be easily proven
  by
  using the approach in \cite[Theorem 1]{dw};
we omit the details.

\begin{lemma}\label{dsfad2}  A function $f\in
L^{\infty}(\mathbb{R}^n)\cap \mathcal{C}(\mathbb{R}^n) $
belongs to
 $\Lambda_{s}$ if and only if
\begin{align*}
\sup_{t\in(0,1]} \sup_{x\in \mathbb{R}^n}
			\frac{|f(x)-T_{\ell,t} f(x)|}{t^s} <\infty,
\end{align*}
in which case, there exists a positive constant
$C$, depending only on $\ell$, $s$, $n$, and
$\mu$, such that, for any $x\in\mathbb{R}^n$ and
$t\in(0,\infty)$,
\begin{align*}
  |f(x)-T_{\ell,t} f(x)|\leq
C t^s\|f\|_{\Lambda_s }.
\end{align*}
		
\end{lemma}
For simplicity, we define
\begin{equation}\label{7-0-eq}
Tf(x,t):=f(x)-T_{\ell, t} f(x)\ \ \text{for
 $x\in\mathbb{R}^n$ and $t\in(0,\infty)$}.
\end{equation}

 The proof of Proposition \ref{thm-3adf2} follows the same
 approach as that
 used in the proof of Proposition \ref{thm-3adf} in Section
 \ref{sec:2-1}.
 The crucial step  is to prove the following technical lemma,
 analogous to Lemma \ref{lem-8-5}, for the operator
 $T_{\ell,t}f$.
\begin{lemma}\label{lem-7-5}
Let $f\in\Lambda_s$. Then there exists a positive constant
$C$, depending only on $\ell$, $s$, $n$, and
$\mu$, such that, for any $\mathbf{x}=(x,x_{n+1})$ and
$\mathbf{y}=(y,y_{n+1})\in\mathbb{R}^n\times(0,1]$ with
$\rho(\mathbf{x},\mathbf{y})<\frac{1}{10}$, one has
\begin{equation}
\left|\frac{T f(\mathbf{x})}{x_{n+1}^s} -\frac{T
f(\mathbf{y})}{y_{n+1}^s}\right|\leq C
\|f\|_{\Lambda_s}\rho(\mathbf{x}, \mathbf{y})^{\alpha(s)},
\label{7-1-eq}
\end{equation}
 where $\alpha(s)$ is as in Lemma \ref{lem-8-5}.
\end{lemma}

For the moment, we take Lemma \ref{lem-7-5} for granted and
proceed with the proof of Proposition \ref{thm-3adf2}.
\begin{proof}[Proof of Proposition \ref{thm-3adf2}]
For any given $\lambda\in(0,\infty)$, let
$E_{\ell}(s,f, \lambda)$ be as in \eqref{def:Eell} with
$\varepsilon$ replaced by $\lambda$.
Let $\varepsilon>\varepsilon_1\in(0,\infty)$. Let $\delta\in
(0, 1/4)$ be a constant such that
\[ C\|f\|_{\Lambda_s}\min\{\delta^s,
\sqrt{\delta}\}<\varepsilon-\varepsilon_1,\]
where $C$ is the same constant as in
\eqref{7-1-eq}. By
\eqref{7-1-eq},  for any  $\mathbf{x}=(x, x_{n+1})$,
$\mathbf{y}=(y, y_{n+1})\in \mathbb{R}^n\times (0, 1]$ with
$\rho(\mathbf{x}, \mathbf{y})<\delta$,
\[ \left|\frac{T f(\mathbf{x})}{x_{n+1}^s} -\frac{T
f(\mathbf{y})}{y_{n+1}^s}\right|<\varepsilon-\varepsilon_1,\]
and hence
\[ \frac{|T f(\mathbf{y})|}{y_{n+1}^s}>  \left|\frac{T
f(\mathbf{x})}{x_{n+1}^s}\right|-\varepsilon+\varepsilon_1.\]
This implies that $B_\rho(\mathbf{x}, \delta)\subset
E_\ell(s, f, \varepsilon_1)$ whenever  $\mathbf{x}\in
E_\ell(s, f, \varepsilon)$.
Thus, we conclude
\begin{equation}
(E_{\ell}(s, f,\varepsilon))_\delta:=\bigcup_{\mathbf{x}\in
 E_{\ell}(s, f,\varepsilon)}
B_\rho(\mathbf{x}, \delta) \subset E_{\ell}(s,
f,\varepsilon_1).\label{7-4}
\end{equation}

The conclusion of  Proposition \ref{thm-3adf2} follows
directly from \eqref{7-4}. Indeed, let $(x, y)\in
(E_{\ell,j}(s, f,\varepsilon))_\delta$ for some
$j\in\mathbb{Z}_+$ and let
$(x', y')\in E_{\ell,j}(s, f,\varepsilon)$ be such that
$\rho((x, y),(x', y'))<\delta$.
Then  \eqref{7-4} implies that  $(x, y)\in E_{\ell}(s,
f,\varepsilon_1)$.
It then follows from  \eqref{dafg1} that
\begin{equation*}
\frac{1}{(1+2\delta)2^{j+1}}<\frac{y'}{1+2\delta} \leq y\leq
(1+2\delta)  y'\leq\frac{1+2\delta}{2^j}.
\end{equation*}
Since $\delta<\frac 14$, this implies  that
$\frac{1}{2^{j+2}}<y\leq\frac{2}{2^j}$.
Thus,
$$
(x, y)\in E_{\ell,j-1}(s, f, \varepsilon_1)\cup
E_{\ell,j}\left(s, f, \varepsilon_1\right)\cup E_{\ell,j+1}\left(s, f,
\varepsilon_1\right).
$$
This finishes the proof of Proposition \ref{thm-3adf2}.
\end{proof}

It remains to prove Lemma \ref{lem-7-5}, which follows
directly from  the following technical lemma;
Since this
argument  is
almost identical to that of  Lemma \ref{lem-8-5}, we omit the details.

\begin{lemma}\label{lem-9-5}
Let $f\in\Lambda_s$. Then there exists a positive constant
$C$, depending only on $\ell$, $s$, $n$, and
$\mu$, such that, for any $(x,t),(x',t')\in
\mathbb{R}^n\times(0,1]$ satisfying $0<t'<t$,
$|t-t'|\leq\frac{t}{2\ell}$, and $|x-x'|\leq t$,
	\begin{align}
	&	|T f(x,t)-T f(x',t')|\leq C
\|f\|_{\Lambda_s}D_s\big(|x-x'|,|t-t'|,t\big),
\label{9-8e}	
	\end{align}
where the function $D_s$ is as in \eqref{5-11:eq}.
\end{lemma}

\begin{proof}
Without loss of generality, we may assume  $\|f\|_{\Lambda_s}
=1$. The  proof relies on the ball average  operator
$B_{\ell,t}$   as in \eqref{1:edu2}. Write,
for any $(x,t)\in\mathbb{R}^{n+1}_+$,
$$B_\ell f(x, t)=f(x)-B_{\ell,t} f(x) =f(x)-f\ast g_{\ell,
t}(x),$$
where $g_{\ell, t}(x):=\frac{g_\ell(\frac{x}{t})}{t^{n}}$ and
\begin{equation*}
 g_\ell (x):=\frac{-2}{\binom{2\ell}{\ell} }
\sum_{j=1}^\ell (-1)^j \binom {2\ell}{\ell-j}
\frac{1}{|B(\mathbf{0},j)|}\mathbf{1}_{B(\mathbf{0},j)}(x).
\end{equation*}
Then  $\widehat g_\ell(\xi)=m_\ell (2\pi\xi)$, where    $m_\ell$
is as in \eqref{8-13b}.
 By Lemma \ref{lem-8-5},  if  $u, u'\in\mathbb{R}^n$ and
 $|u-u'|\leq 4 t$, then
\begin{align}
&	|B_\ell f (u, t)-B_\ell f(u',t')| \leq   C
D_s(|u-u'|, |t-t'|,t).\label{9-9-b}\end{align}

We now break the proof of \eqref{9-8e}  into several steps.

{\bf Step 1.}  We prove  that,
if $v\in(0,\infty)$,  $a, b,\theta\in(0,\infty)$,  $a+\theta
b\leq 2 v$, and $b\leq 2v$, then
\begin{equation}\label{9-8}
D_s(a+\theta b, b, v)\leq 2 (1+\theta)   D_s(a, b, v).
\end{equation}

Indeed, \eqref{9-8} for $s\neq 1$ can be verified directly
from the definition. It is enough to show \eqref{9-8} for
$s=1$.
If $0<\theta\leq 1$, then
\begin{align*}
D_1(a+\theta b, b, v)&\leq (a+b)\log \frac{8v}{a+b} +b \log
\frac{8v}b \leq a \log \frac{8v} a +2b\log \frac{8v} b\leq
2(1+\theta)   D_1(a,b,v).
\end{align*}
If $\theta\in(1,\infty)$, then
\begin{align*}
D_1(a+\theta b, b, v)&= (a+\theta b)\log \frac{8v}{a+\theta
b} +b \log \frac{8v}b\leq (a+\theta b)\log \frac{8v}{a+ b}
+b \log \frac{8v}b\\
&\leq a\log \frac{8v} a +\theta b \log\frac{8v}{b}+b \log
\frac{8v}b \leq (1+\theta)   D_1(a,b,v).
\end{align*}

{\bf Step 2.}  We prove  that there exists a function  $K\in
L^1(\mathbb{R}^n)$ such that
\begin{equation}\widehat K(\xi):= \frac{(1-\widehat{\mu}
(\xi)) m_\ell (2\pi\xi)^2}{1-m_\ell
(2\pi\xi)},\label{7-8c}\end{equation}
and
\begin{equation}\label{9-8b}
|K(x)|\leq C\frac{1}{(1+|x|)^{n+2}},\ x\in\mathbb{R}^n.
\end{equation}
To see this, let
\[ u(\xi):=\frac{(1-\widehat{\mu} (\xi)) m_\ell (2\pi\xi)^2}
{1-m_\ell (2\pi\xi)},\ \xi\in\mathbb{R}^n,\]
 By Assumption \ref{a1ss} and Lemma \ref{lem-4-3}, it is easily seen
 that
\begin{align*}
 \max_{0\leq i\leq n+2} |\nabla^i u (\xi)|&= \max_{0\leq i\leq
 n+2} \left|\nabla^i \left( \frac{1-\widehat{\mu}
 (\xi)}{|\xi|^{2\ell}} \frac{|\xi|^{2\ell} }  {1-m_\ell
 (2\pi\xi)} m_\ell (2\pi\xi)^2\right)\right|\in L^1(B(\mathbf{0},1)).
\end{align*}
On the other hand, using \eqref{8-14}, \eqref{8-15},  and
\eqref{9-1}, we obtain,  for any
 $|\xi|> 1$,
\begin{align*}
\max_{0\leq i\leq n+2}|\nabla^i u (\xi)|&=\max_{0\leq i\leq
n+2} \left|\nabla^i\left[(1-\widehat{\mu} (\xi))  \frac{
m_\ell(2\pi\xi)^2}{1-m_\ell (2\pi\xi)}\right]\right|\leq C
|\xi|^{-n-1}.
\end{align*}
Thus,  $|\nabla^i u|\in L^1(\mathbb{R}^n)$ for $i=0,1,\ldots,
n+2$. It  then follows from Fourier's inversion formula that $K$
is an integrable function on $\mathbb{R}^n$ satisfying
\eqref{7-8c} and \eqref{9-8b}.

{\bf Step 3.}  Decomposition of $Tf(x,t)$ and reduction.

We    decompose $Tf(x,t)=f(x)-T_{\ell,t} f(x)$ as follows:
  \begin{equation}\label{7-10eq} Tf(x,t)=\Phi_1(x,t)+
  \Phi_2(x,t)+\Phi_3(x,t),\end{equation}
 where
 \begin{align}
 \Phi_1(x,t):&=B_{\ell, t}^2 (I-T_{\ell, t})f(x),\
 \Phi_2(x,t):=(I-B_{\ell,t})( I -T_{\ell,t})  f(x)
 \label{7-11eq} \end{align}
 and
 \begin{align}
 \Phi_3(x,t):&= (I-B_{\ell,t})B_{\ell,t} (I-T_{\ell,
 t})f(x).\label{7-12eq}
 \end{align}
 We then reduce to showing that, for $i=1,2,3$,
 \begin{align}
&|\Phi_i(x,t)-\Phi_i
(x', t')|\lesssim  D_s(|x-x'|, |t-t'|, t).\label{7-10}
\end{align}

{\bf Final step.} Prove  \eqref{7-10} for $i=1,2,3$.

We start with the  case of  $i=1$.
 Using \eqref{7-8c}, we find that
 \[ B_{\ell, t}^2 (I-T_{\ell, t})f(x)=(f-B_{\ell, t} f) \ast
 K_t(x),\ x\in\mathbb{R}^n,\ t\in(0,\infty),\]
where $K_t(x)=\frac{K(\frac{x}{t})}{t^{n}}$.
That is,
\begin{equation} \label{7-13eq}\Phi_1(x,t)=
\int_{\mathbb{R}^n} B_\ell f(x-ty, t)K (y)\, dy.\end{equation}
Now, using \eqref{9-9-b}, \eqref{9-8}, and Lemma \ref{dsfad}, we obtain
\begin{align*}
&|\Phi_1(x,t)-\Phi_1
(x', t')|\\
&\quad\leq \int_{\mathbb{R}^n} |B_\ell f(x-ty, t)-B_\ell
f(x'-t'y, t')||K(y)|\, dy \\
&\quad\lesssim \int_{|y|\leq \frac{t}{|t'-t|}} D_s \left(|x-x'|+|y|
(t-t'), t-t', t\right) |K(y)|\, dy + t^s  \int_{|y|> \frac{t}{|t'-t|}} |K(y)|\, dy \\
&\quad\lesssim D_s(|x-x'|, |t-t'|, t)   \int_{|y|\leq \frac{t}{|t'-t|}}(1+|y|) |K(y)|\, dy+ \frac{|t-t'|}{t^{1-s}}\\
&\quad\lesssim  D_s(|x-x'|, |t-t'|, t),
\end{align*}
where
the last step used the inequality
$\frac{|t-t'|}{t^{1-s}}\leq C |t-t'|^s$
for $s\in(0,1)$ and  $|t-t'|\leq C t$.
This proves \eqref{7-10} for $i=1$.

Estimate \eqref{7-10} for $i=2$ and $3$ can be proven similarly.
  Indeed, by definition, we have the following integral
  representations of  $\Phi_2$ and $\Phi_3$:
 \begin{align}
\label{7-15eq} \Phi_2(x,t)&=B_\ell f(x, t)-
\int_{\mathbb{R}^n}  B_\ell f(x-ty, t) d\mu(y)
\end{align}
and
\begin{align}
 \Phi_3(x,t) &= \int_{|y|\leq \ell } B_\ell f (x-ty, t)
 g_{\ell} (y)\, dy + \int_{\mathbb{R}^n}\int_{|v|\leq \ell }
 B_\ell f (x-tu-tv, t) g_{\ell} (v) dv d\mu (u).\label{7-16eq}
 \end{align}
Thus, using \eqref{9-9-b} and \eqref{9-8} again, we conclude that
\begin{align*}
|\Phi_2(x,t)-\Phi_2
(x', t')|&\lesssim D_s(|x-x'|, |t-t'|, t) +
\int_{\mathbb{R}^n} |B_\ell f(x-ty, t)-B_\ell f(x'-t'y,
t')|\,d|\mu|(y) \\
&\lesssim  D_s(|x-x'|, |t-t'|, t) \left[1+  \int_{|y|\leq
\frac{t}{|t'-t|}} (1+|y|)  d|\mu|(y)\right] + t^s  \int_{|y|>
\frac{t}{|t'-t|}} d|\mu|(y)\\
&\lesssim  D_s(|x-x'|, |t-t'|, t)+  \frac{|t-t'|}{t^{1-s}}
\int_{\mathbb{R}^n} |y|d|\mu|(y)\lesssim D_s(|x-x'|, |t-t'|,
t),
\end{align*}
proving \eqref{7-10} for $i=2$.

Similarly,  we have
\begin{align*}
&|\Phi_3(x,t)-\Phi_3
(x', t')|\\
&\quad\leq
\int_{\mathbb{R}^n} |B_\ell f(x-ty, t)-B_\ell f(x'-t'y, t')|
  |g_\ell(y)|\, dy\\
&\quad\quad+
 \int_{\mathbb{R}^n}\int_{|v|\leq \ell }| B_\ell f (x-t(u+v),
 t)- B_\ell f (x'-t'(u+v), t')|\, |g_{\ell} (v)| \,dv \,d|\mu| (u)\\
 &\quad\lesssim  D_s(|x-x'|, |t-t'|, t)\left[1+
  \iint_{|u+v|\leq \frac{t}{|t'-t|}}(1+|u+v|) |g_{\ell} (v)|
  \,dv \,d|\mu| (u)\right]\\
 &\quad\quad+  t^s  \iint_{|u+v|> \frac{t}{|t'-t|}}
 |g_{\ell} (v)|  \,dv\,d|\mu| (u).
\end{align*}
Since the function $g_\ell$ is supported in the ball
$B(\mathbf{0},\ell)$ and since $\frac{t}{|t-t'|}\ge 2\ell$,
we deduce
\begin{align*}
 \iint_{|u+v|\leq \frac{t}{|t'-t|}}(1+|u+v|)  |g_{\ell} (v)|
 \,dv \,d|\mu| (u)\lesssim \int_{\mathbb{R}^n}  (1+|u|) \,d|\mu| (u
 ) \leq C<\infty,
\end{align*}
and
\begin{align*}
t^s \iint_{|u+v|> \frac{t}{|t'-t|}}   |g_{\ell} (v)| \,dv\,
d|\mu| (u) &\lesssim  t^s  \int_{|u|> \frac{t}{2|t'-t|}}\,
d|\mu| (u) \lesssim \frac{|t-t'|}{t^{1-s}}\int_{\mathbb{R}^n} |u|\,
d|\mu|(u)\\
& \lesssim D_s(|x-x'|, |t-t'|, t).
\end{align*}
Putting these together, we prove \eqref{7-10} for $i=3$.
This finishes
the proof of Lemma \ref{lem-9-5}.
\end{proof}

\subsection{Proof of Proposition \ref{cor-6-7-2} }

The following lemma plays a crucial role in the proof of
Proposition \ref{cor-6-7-2}.

\begin{lemma}\label{th521}
Let  $\phi\in C_{\mathrm{c}}^{n+1}(\mathbb{R}^n)$ be such that
$\partial^\kappa
 \widehat \phi(\mathbf{0})=0$ for all
 $\kappa\in\mathbb{Z}_+^n$ with
  $|\kappa|\leq n+\lfloor\gamma\rfloor$, where
  $\gamma\in(0,\infty)$ is the positive constant in Assumption \ref{a1ss}.
	For each  cube $I \subset \mathbb{R}^n$, let
$\phi_I$ be as in Lemma \ref{thm-6-5-0} with the present function $\phi$.
Then there exist a positive constant
$C$, depending only on $\ell$, $s$,
$n$, $\gamma$, $\mu$, and $\phi$, and an integer $m_0\ge3$,
depending only on $n$, $\gamma$, and $\mu$, such that, for any
$R\in(1,\infty)$,
$I\in\mathcal D$, and $f\in\Lambda_s$,
\begin{equation}\label{611}
|I|^{-\frac12-\frac sn}|\langle f, \phi_I\rangle| \leq
C\left[\sup_{ \frac{\ell(I)}{2^{m_0}}< y \leq \frac{\ell(I)}{2}}\
\sup_{|x-c(I)|\leq R \ell(I)}\frac{|T f(x, y)|}{y^{s}}
+
\frac{\|f\|_{\Lambda_s}}{R}
\right],
\end{equation}
where $T f$ is as in \eqref{7-0-eq}.
\end{lemma}

\begin{proof}
 By translation invariance,
it suffices  to prove \eqref{611} for every cube $I=J-c(J)$
with  $J\in\mathcal D$.
Since $\phi$ has compact support and the operators $T_{\ell,
t}$ for all  $t\in(0,1]$ are uniformly bounded on $L^\infty$,
without loss of generality, we may also assume that  $f$ has
compact support and $\|f\|_{\Lambda_s}=1$.
 In particular, this implies that $f\in L^p(\mathbb{R}^n)$ for
 all $p\in[1,\infty]$.

We start with   estimates for the Fourier transform of $\phi$
and its derivatives.
Since $\phi\in \mathcal{C}_{\mathrm{c}}^{n+1}(\mathbb{R}^{n})$, it
follows that  $\widehat \phi\in C^\infty(\mathbb{R}^n)$ and
\begin{equation}\label{7-18zz} |\partial^\beta \widehat
\phi(\xi)|\leq C_\beta \frac{1}{(1+|\xi|)^{n+1}},\ \forall\,
\xi\in\mathbb{R}^n,\ \beta\in\mathbb{Z}_+^n.\end{equation}
Furthermore,  since $\partial^\kappa
\widehat \phi(\mathbf{0})=0$ for all
$\kappa\in\mathbb{Z}_+^n$ with
$|\kappa|\leq n+\lfloor\gamma\rfloor$,  Taylor's theorem gives us the
estimate:
\begin{equation} \label{7-19}\left|\partial^\beta  \widehat
\phi(\xi)\right|\lesssim |\xi|^{n+1+\lfloor\gamma\rfloor-|\beta|}\
\text{whenever $|\xi|\leq 1$ and $|\beta|\leq
n+1+\lfloor\gamma\rfloor$}.\end{equation}

Next, assume that $I\subset \mathbb{R}^n$ is a cube such that
$c(I)=\mathbf{0}$ and $\ell(I)=2^{-k}$ for some
$k\in\mathbb{Z}_+$.
We now  break the remainder of the proof into several steps.

{\bf Step 1.}  Decompose the integral $\int_{\mathbb{R}^n}
f(x) \overline{\phi_I(x)}\, dx$.

By both (i) and (iii) of Assumption \ref{a1ss}, there exists an integer
$n_0\ge 2$ such that the function $\frac{|\xi|^\gamma}{1-\hat{\mu}(\xi)}$ is  $n+1$ times continuously differentiable for $|\xi|\leq 2^{-n_0}$, and $|\widehat \mu
(\xi)|\leq \frac12$ for $|\xi|\ge 2^{n_0-1}$. Let
$2^{-k-2n_0-3} < t_1 \leq 2^{-k-2n_0-2}$ and $2^{-k-2}<
t_2\leq 2^{-k-1}$.   Let $\eta\in C_c^\infty(\mathbb{R}^n)$ be
such that $\eta(x)=1$ for $|x|\leq 1$ and $\eta(x)=0$ for
$|x|\ge 2$.

 Using  Plancherel's theorem, we decompose the integral as
 follows:
\begin{align}
\int_{\mathbb{R}^n} f(x) \overline{\phi_I(x)}\,
dx&=\int_{\mathbb{R}^n} \widehat f(\xi)
\overline{\widehat{\phi_I}(\xi)}\, d\xi\notag\\
&=\int_{\mathbb{R}^n} \eta(2^{-k-n_0-1}\xi) \widehat f(\xi)
\overline{\widehat{\phi_I}(\xi)}\,
d\xi+\int_{\mathbb{R}^n}\left[1-\eta(2^{-k-n_0-1}\xi)\right] \widehat
f(\xi) \overline{\widehat{\phi_I}(\xi)}\, d\xi \notag\\
&=\int_{\mathbb{R}^n}  \mathcal{F}(f-T_{\ell,t_1} f)(\xi )
  \overline{\varphi_1(t_1; \xi)}\, d\xi
+\int_{\mathbb{R}^n}  \mathcal{F}(f-T_{\ell,t_2} f)(\xi )
  \overline{\varphi_2(t_2; \xi)}\, d\xi,\label{7-20a}
\end{align}
where
\begin{align*}
\varphi_1(t_1; \xi):&=\frac{ \eta(2^{-k-n_0-1}\xi)
\widehat{\phi_I}(\xi)}{1-\widehat
\mu(t_1\xi)}=2^{-\frac{kn}2} \frac{ \eta(2^{-k-n_0-1}\xi)
\widehat{\phi}(2^{-k}\xi)}{1-\widehat \mu(t_1\xi)}
\end{align*}
and
\begin{align*}
\varphi_2(t_2; \xi):&= \frac{[1-\eta(2^{-k-n_0-1}\xi)]
\widehat{\phi_I}(\xi)}{1-\widehat
\mu(t_2\xi)}=2^{-\frac{kn}2} \frac{[1-\eta(2^{-k-n_0-1}\xi)]
\widehat{\phi}(2^{-k}\xi)}{1-\widehat \mu(t_2\xi)}.
\end{align*}

{\bf Step 2.} Prove that there exists a function $K(t_1;
\cdot)\in L^1(\mathbb{R}^n)$ such that $\mathcal{F}(
K(t_1;\cdot))(\xi) =\varphi_1(t_1; \xi)$ and
\begin{equation}\label{7-21} |K(t_1; x)|\lesssim
\frac{2^{\frac{nk}2}}{(1+ 2^k|x|)^{n+1}},\
x\in\mathbb{R}^n.\end{equation}

To this end, we fix $t_1$ and
define the function $$F(\xi):=\frac{\varphi_1\left(t_1;
\frac{\xi}{t_1}\right)}{t_1^{\frac n2}}=c_k^{\frac n2} \frac{ \eta(2^{-n_0-1}c_k \xi)
\widehat{\phi}(c_k \xi)}{1-\widehat \mu(\xi)},\ \ \text{where
$c_k=\frac{1}{2^k t_1}$}.$$
Here we recall that  $n_0$ is an inessential constant.
Since $ 2^{2n_0+2} < c_k\leq 2^{2n_0+3}$, the function $F$
is supported in  the set $B_\ast:=\{\xi\in\mathbb{R}^n:\
|\xi|\leq 2^{-n_0}\}$, on which the function $\frac{|\xi|^\gamma}{1-\hat{\mu}(\xi)}$ is  $n+1$ times continuously differentiable.  Now, we write $F=F_1 F_2$, where, for $\xi\in
B_\ast$,
$$F_1(\xi)=\frac{|\xi|^{n+2+\gamma}}{1-\widehat\mu(\xi)}\ \
\text{and}\ F_2(\xi)=c_k^{\frac n2} \frac{ \eta(2^{-n_0-1}c_k
\xi) \widehat{\phi}(c_k \xi)}{|\xi|^{n+2+\gamma}}. $$
From the fact that $\frac{|\xi|^\gamma}{1-\hat{\mu}(\xi)}$ is $n+1$ times continuously differentiable on $B_\ast$  and Leibniz's rule, it
 follows that  $F_1\in C^{n+1}(B_\ast)$ and $|\partial^\kappa
 F_1(\xi)|\leq C_n$ for all $\xi\in B_\ast$ and
 $\kappa\in\mathbb{Z}_+^n$ with $|\kappa|\leq n+1$.
  For the function $F_2$, using \eqref{7-19}, we obtain, for
   all $\kappa\in\mathbb{Z}_+^{n}$ with $|\kappa|\leq n+1$,
\[ |\partial^\kappa F_2(\xi)|\leq C |\xi|^{-2-|\kappa|},\
\xi\in B_\ast.\]
Thus, by Leibniz's formula, it follows that, for all
$\kappa\in\mathbb{Z}_+^{n}$ with $|\kappa|\leq n+1$,
\[ |\partial^\kappa F(\xi)|\leq C_n
|\xi|^{-n+1}\mathbf{1}_{B_\ast}(\xi),\ \xi\in \mathbb{R}^n.\]
This implies that $F\in L^1(\mathbb{R}^n)$, and
\begin{equation}\label{7-22} |\mathcal{F}^{-1} F(x)|\leq C
(1+|x|)^{-n-1},\ x\in\mathbb{R}^n.\end{equation}
Finally, we define $K(t_1; x) =\frac{(\mathcal{F}^{-1} F)(\frac{x}{t_1})}{t_1^{\frac n2}}$ for $x\in \mathbb{R}^n$.
Estimate
\eqref{7-22} implies that  $K$ satisfies \eqref{7-21}.
Moreover,
$ \mathcal{F} ( K(t_1; \cdot))(\xi)=t_1^{\frac n2} F(t_1
\xi)=\varphi_1(t_1; \xi).$

{\bf Step 3.} Prove that there exists a function $N(t_2;
\cdot)\in L^1(\mathbb{R}^n)$ such that $\mathcal{F}(
N(t_2;\cdot))(\xi) =\varphi_2(t_2; \xi)$ and
\begin{equation}\label{7-23}
|N(t_2; x)|\lesssim
2^{\frac{nk}2 }\frac{1}{\left( 1+ 2^k|x|\right)^{n+1}},\
x\in\mathbb{R}^n.
\end{equation}

To see this, note that  $\varphi_2(t_2,\cdot)$ is supported in
$\{\xi\in\mathbb{R}^n:\ |\xi|\ge 2^{k+n_0+1}\}$,  on which
$t_2|\xi|\ge  2^{n_0-1}$ and hence  $|\widehat\mu (t_2\xi)|
\leq \frac12$.
We fix $t_2$ and let
\[ G(\xi):=\frac{\varphi_2\left(t_2; \frac{\xi}{t_2}
\right)}{t_2^{\frac n2}}=a_k^{\frac n2} \frac{ [1-\eta(2^{-n_0-1}a_k\xi)
]\widehat{\phi}(a_k\xi)}{1-\widehat \mu(\xi)},\]
where $a_k:=\frac{2^{-k}}{t_2}\sim 1$.
 Thus, by \eqref{7-18zz}, Assumption \ref{a1ss}, and Leibniz's formula, it follows that, for all $\xi\in\mathbb{R}^n$ and all
 $\kappa\in \mathbb{Z}_+^n$ with $|\kappa|\leq n+1$,
\[  |\partial^\kappa G(\xi)|\leq C_n \frac{1}{(1+|\xi|)^{n+1}}.\]
In particular, this implies that $G\in L^1(\mathbb{R}^n)$ and, by Fourier's inversion formula,
\begin{equation} \label{7-24}
\left|\mathcal{F}^{-1} G(x)\right|\leq C \frac{1}{(1+|x|)^{n+1}}
,\ x\in\mathbb{R}^n.\end{equation}
Now, we define
\[ N(t_2; x) := \frac{\left(\mathcal{F}^{-1}G\right)\left(\frac{x}{t_2}
\right)}{t_2^{\frac n2}},\ x\in\mathbb{R}^n.\]
Then $\mathcal{F} [ N(t_2; \cdot)](\xi) = t_2^{\frac n2} G
(t_2\xi)=\varphi_2(t_2;\xi).$
Moreover, since $t_2\sim 2^{-k}$, it follows from \eqref{7-24}
that \eqref{7-23} holds.

{\bf Step 4.} Estimate $\int_{\mathbb{R}^n} f(x)
\overline{\phi_I(x)}\, dx$ by taking the averages of \eqref{7-20a},
respectively, over $t_1$ and $t_2$ and using Plancherel's theorem.

Since \eqref{7-20a} holds for all $2^{-k-2n_0-3}< t_1\leq
2^{-k-2n_0-2}$ and $2^{-k-2}< t_2\leq 2^{-k-1}$, averaging
over   $t_1$ and $t_2$ yields
\begin{align*}
\int_{\mathbb{R}^n} f(x) \overline{\phi_I(x)}\,
dx&=c\int_{2^{-k-2n_0-3}} ^{2^{-k-2n_0-2}}\int_{\mathbb{R}^n}
\mathcal{F}(f-T_{\ell, t_1} f)(\xi ) \overline{\varphi_1(t_1;
\xi)}\, d\xi\frac{dt_1}{t_1}\\
&\quad+ c \int_{2^{-k-2}}^{  2^{-k-1}}\int_{\mathbb{R}^n}
\mathcal{F} (f-T_{\ell, t_2} f)(\xi ) \overline{\varphi_2(t_2;
\xi)}\, d\xi\frac{dt_2}{t_2},
\end{align*}
which, using  Plancherel's theorem again, equals
\begin{align*}
&c\int_{2^{-k-2n_0-3}} ^{2^{-k-2n_0-2}}\int_{\mathbb{R}^n}
Tf(x, t_1) \overline{K(t_1; x)}\, dx\frac{dt_1}{t_1}  + c
\int_{2^{-k-2}}^{  2^{-k-1}}\int_{\mathbb{R}^n}  Tf(x, t_2)
\overline{N(t_2; x)}\, dx\frac{dt_2}{t_2}
\end{align*}
Thus, from \eqref{7-21} and \eqref{7-23}, it follows that
\begin{align*}
\left|\int_{\mathbb{R}^n} f(x) \overline{\phi_I(x)}\,
dx\right|&\lesssim J, \end{align*}
where
\begin{align*} J&:= 2^{\frac{kn}2} \int_{\mathbb{R}^n} \frac{1}{(1+2^k|x|)^{n+1}}\left[ \int_{2^{-k-2n_0-3}} ^{2^{-k-1}} |T
 f(x,t)|\,\frac{dt}{t}\right] dx.
\end{align*}
To complete the proof, we break the integral into two parts
$\int_{|x|\leq 2^{-k} R}+\int_{|x|>2^{-k} R}$ and use Lemma
\ref{dsfad2} to estimate the second part. We then conclude that
\begin{align*}
J&\lesssim2^{\frac{kn}2} 2^{-ks}   \int_{|x|> 2^{-k} R} \frac{1}{(1+2^k|x|)^{n+1}} dx+\\
&\quad+2^{\frac{kn}2} 2^{-ks} \left[\sup_{2^{-k-2n_0-3}<
t\leq  2^{-k-1}}\sup_{|x|\leq  2^{-k} R} \frac{|Tf(x,t)|}{t^{s}}
\right]   \int_{|x|\leq  2^{-k} R} \frac{1}{(1+2^k|x|)^{n+1}} dx\\
&\lesssim |I|^{\frac sn+\frac12}
\left[\sup_{\frac{\ell(I)}{2^{2n_0+3}} < t\leq  \frac{\ell(I)}{2} }\
\sup_{|x|\leq   R\ell(I)} \frac{|Tf(x,t)|}{t^{s}}
 + \frac{1}{R}\right].
 \end{align*}
This finishes
the proof of Lemma \ref{th521}.
\end{proof}

\begin{proof} [Proof of Proposition \ref{cor-6-7-2}]
Let $(x, y)\in T_j(s, f, \varepsilon)$.
First, by \eqref{4-8-0},  there exist $I\in \mathcal D_j$ and
$l\in\mathcal{N}$ such that
$$|I|^{-\frac12-\frac sn}|\langle f, \psi_{(l,
I)}\rangle|>\varepsilon\ \hspace{1cm}  \text{[i.e., $I\in
W_j(s, f, \varepsilon)$]},$$
  and $(x, y)\in T(I)$; that is, $x\in I$ and $2^{-j-1}<y\leq
  2^{-j}$.

  Next, recall that $\psi_{(l,I)}=(\psi_l)_I$, $\psi_l\in
  \mathcal{C}_{\mathrm{c}}^L$, and $L\ge n+\gamma$. Moreover,
  \eqref{3-1-eq} implies that $\partial^\kappa \widehat
  \psi_l(\mathbf{0})=0$ for every $\kappa\in\mathbb{Z}_+^n$
  with $|\kappa|\leq L$. Thus, applying Lemma \ref{th521} to the function $\phi=\psi_l$ yields  that, for any
  $R>\sqrt{n}$,
  \begin{align*}
  \varepsilon&<
  |I|^{-\frac12-\frac sn}|\langle f, \psi_{(l,
  I)}\rangle|\leq C\left[\sup_{
\frac{\ell(I)}{2^{m_0}} < t \leq
  \frac{\ell(I)}{2}}\ \sup_{|u-c(I)|\leq R \ell(I)}
  \frac{|T f(u, t)|}{t^{s}}
+\frac{\|f\|_{\Lambda_s}}{R}
\right].
  \end{align*}
 Choosing $R>n$ sufficiently large so that
 $C\frac{\|f\|_{\Lambda_s}}{R}<\frac \varepsilon2$, we conclude that
 \[ \sup_{\frac{\ell(I)}{2^{m_0}} < t \leq \frac{\ell(I)}{2}}\
 \sup_{|u-c(I)|\leq R \ell(I)} \   \frac{|T f(u, t)|}{t^{s}}>\frac{1}{2C}\varepsilon =c\varepsilon.\]
 Thus,  there must exist $(u, t)\in\mathbb{R}_+^{n+1}$ such
 that
 $$ 2^{-j-m_0}=\frac{\ell(I)}{2^{m_0}}<t\leq \frac{\ell(I)}{2} =2^{-j-1},\
 \ |u-c(I)|\leq R 2^{-j},$$
 and
$ \frac{|T f(u, t)|}{t^{s}}>c\varepsilon.$
 In particular, this implies that
 \begin{equation}\label{7-25zz}
  (u,t)\in \bigcup_{i=1}^{m_0-1}E_{\ell, j+i}(s, f,
  c\varepsilon).\end{equation}
 On the other hand, since $(x, y)\in T(I)$, we have
 $ t\leq 2^{-j-1}<y\leq 2^{-j} \leq 2^{m_0} t$
 and
 \[ |x-u|\leq |u-c(I)|+|x-c(I)|\leq 2R \ell(I).\]
 By Lemma \ref{lem-3-2-0}, this implies that
 \begin{equation}\label{7-26zz}(x,y)\in B_\rho((u,t),CR).\end{equation}

 Finally, combining \eqref{7-25zz} with \eqref{7-26zz}, we
 obtain
 \[ (x,y)\in  \bigcup_{i=1}^{m_0-1}[B_{\ell, j+i}(s, f,
 c\varepsilon)]_{CR}.\]
  Since this holds for every $(x, y)\in T_j(s, f,
  \varepsilon)$, the conclusion of Proposition \ref{cor-6-7-2}
  then follows.
This finishes the proof of
Proposition \ref{cor-6-7-2}.
\end{proof}

\subsection{Proof of Proposition \ref{prop-7-4}
}

\begin{lemma}\label{lem-4f1}
Let $f\in\Lambda_s$. Then there exists a positive constant
$C$, depending only on $\ell$, $s$, $n$, and
$\mu$, such that, for any $R>6\ell$ and $(x,t)\in
\mathbb{R}_+^{n+1}$,
\begin{equation*}
\frac{|Tf(x,t)|}{t^{s}}\leq C
\sup_{\frac{t}{8\ell}<y\leq\frac{t}{2}}
\sup_{|x'-x|\leq2Rt}\frac{\Delta_{2\ell}f(x',y)}{y^{s}}
+C\frac{\|f\|_{\Lambda_s}}{R},
\end{equation*}
where $\Delta_{2\ell}f(x,y)$ is as in \eqref{1-3c}.
\end{lemma}
\begin{proof} Without loss of generality, we may assume that
$\|f\|_{\Lambda_s}=1$. For simplicity,  we define $F_{\ell,
t}: \mathbb{R}^n\to \mathbb{R}$ by
setting, for any $t\in(0,\infty)$ and $x\in\mathbb{R}^n$,
  $$F_{\ell, t}(x) :=B_\ell f(x, t) =f(x)-B_{\ell, t} f(x).$$
  Then, by Lemma \ref{dsfad}, we have
  \begin{equation}\label{7-16}
  |F_{\ell, t}(x)|\leq C_{\ell,s,n}t^s.
  \end{equation}

We  use the following  decomposition  of $Tf(x,t)$  obtained
in the proof of  Lemma \ref{lem-9-5} [see \eqref{7-10eq}]:
\begin{align*}
Tf(x,t)=\Phi_1(x,t)+ \Phi_2(x,t)+\Phi_3(x,t),
\end{align*}
where  $\{\Phi_i\}_{i=1}^{3}$ are as in \eqref{7-11eq} and
\eqref{7-12eq}.
This  reduces us to showing that, for $i=1,2,3$,
\begin{equation}\label{7-18}  \frac{|\Phi_i(x, t )|}{t^s}\leq
C\left[ \sup_{\frac{t}{8\ell} < y \leq \frac{t}{2}}
\sup_{|x'-x|\leq 2R t} \frac{\Delta_{2\ell} f (x', y)}{y^s}+
\frac{1}{R}\right].\end{equation}

First, we show \eqref{7-18} for $i=1$.
  By \eqref{7-13eq}, we have
\begin{align*}
\Phi_1(x,t)&= \frac{\int_{\mathbb{R}^n} F_{\ell,t} (x-y)K
\left(\frac{y}{t}\right)\, dy}{t^{n}},
\end{align*}
where $K\in L^1(\mathbb{R}^n)$ is as in \eqref{7-8c} and
satisfies \eqref{9-8b}.
It follows that
\begin{align*}
|\Phi_1(x,t)|&\leq  \frac{\int_{|y|\leq Rt}\left| F_{\ell,t}
(x-y)K \left(\frac{y}{t}\right)\right|\, dy}{t^{n}}+ \frac{\int_{|y|> Rt}
\left|F_{\ell,t}(x-y)K \left(\frac{y}{t}\right)\right|\, dy}{t^n},
\end{align*}
which, using \eqref{9-8b} and \eqref{7-16}, is estimated by
\[ \lesssim \sup_{|x'-x|\leq R  t} |F_{\ell,t} (x')|+\frac{t^s}{R^{2}}.\]
However, using Lemma \ref{lem-4-2}, we obtain
\begin{align*}
\sup_{|x'-x|\leq R  t} |F_{\ell,t} (x')| &=\sup_{|x'-x|\leq R
t} |f(x')-B_{\ell, t} f(x')|\\
&\lesssim t^s
\sup_{\frac{t}{8\ell}< y \leq \frac{t}{2}}\ \sup_{|x'-x|\leq
(R+4\ell)  t} \frac{\Delta_{2\ell} f (x', y)}{y^{s}}.
\end{align*}
Thus, it follows that
\begin{align*}
|\Phi_1(x,t)|&\lesssim  t^s
\sup_{\frac{t}{8\ell}< y \le\frac{t}{2}} \  \sup_{|x'-x|\leq
(R+4\ell)  t} \frac{\Delta_{2\ell} f (x', y)}{y^{s}}  + \frac{t^s}{R^{2}},
\end{align*}
which proves \eqref{7-18} for $i=1$.

Next, we prove \eqref{7-18} for $i=2$.
 By \eqref{7-15eq}, we have
\begin{align*}
\left|\Phi_2(x,t)\right|
&=\left|F_{\ell,t}(x)-\int_{\mathbb{R}^n}
F_{\ell,t}(x-tz)\,d\mu (z)\right|\\
&\leq \left|F_{\ell,t}(x)\right|+\int_{|z|\leq R}
\left|F_{\ell,t}(x-tz)\right|\,d|\mu|(z)+\int_{|z|> R} \left|
F_{\ell,t}(x-tz)\right|\,d|\mu|(z),
\end{align*}
 We  use Lemma \ref{lem-4-2} to estimate the first two terms
 and use \eqref{7-16} to estimate the third term. We then
conclude that
\begin{align*}
|\Phi_2(x,t)|
&\lesssim  t^s
\sup_{\frac{t}{8\ell}< y \leq \frac{t}{2}} \sup_{|x'-x|\leq
(R+4\ell)  t} \frac{\Delta_{2\ell} f (x', y)}{y^{s}}+  t^{s}
\int_{|z|>R}\, d|\mu|(z)\\
&\lesssim t^s
\sup_{\frac{t}{8\ell}< y \leq \frac{t}{2}} \sup_{|x'-x|\leq
(6\ell+R)  t} \frac{\Delta_{2\ell} f (x', y)}{y^{s}}+  \frac{t^s}{R}.
\end{align*}
This proves  \eqref{7-18} for $i=2$.

Finally,  we show \eqref{7-18} for $i=3$.
By \eqref{7-16eq}, we have
\begin{align*}
\Phi_3(x,t)
&=\int_{|z|\leq \ell } F_{\ell,t} (x-tz) g_{\ell} (z)\, dz +
\int_{\mathbb{R}^n}\int_{|v|\leq \ell } F_{\ell,t}(x-tu-tv)
g_{\ell} (v)\, d\mu (u)\,dv.
\end{align*}
For the first integral, using Lemma \ref{lem-4-2},  we obtain
\begin{align*}
\left|\int_{|z|\leq \ell } F_{\ell,t} (x-tz) g_{\ell} (z)\,
dz\right|
&\lesssim t^s
\sup_{\frac{t}{8\ell}< y \leq \frac{t}{2}}
\sup_{|x'-x|\leq 5\ell  t} \frac{\Delta_{2\ell} f (x', y)}{y^{s}}.
\end{align*}
For the second term, using Lemma \ref{lem-4-2} and
\eqref{7-16}, we find that
\begin{align*}
&\left|\int_{\mathbb{R}^n}\int_{|v|\leq \ell }
F_{\ell,t}(x-tu-tv) g_{\ell} (v)\,dv \,d\mu (u)  \right|\\
&\quad\leq \left[ \int_{|u|\leq R}\int_{|v|\leq \ell }   +
\int_{|u|> R}\int_{|v|\leq \ell  } \right]
|F_{\ell,t}(x-tu-tv)|\, |g_{\ell} (v)|\,dv\, d|\mu| (u)  \\
&\quad\lesssim \sup_{|u|\leq(R+\ell)t} |F_{\ell,t}(x-u)|+  t^s
\int_{|u|> R}\int_{|v|\leq \ell  }   |g_{\ell} (v)|\, dv \,
d|\mu| (u)  \\
&\quad\lesssim t^s
\sup_{\frac{t}{8\ell}< y \leq \frac{t}{2}} \sup_{|x'-x|\leq
(5\ell+R)  t} \frac{\Delta_{2\ell} f (x', y)}{y^{s}}+  \frac{t^s}{R}.
\end{align*}
Putting the estimates of the first and the second terms in
\eqref{7-16eq} together, we obtain   \eqref{7-18}
for $i=3$.
This finishes the proof of
Lemma \ref{lem-4f1}.
\end{proof}

\begin{proof} [Proof of Proposition \ref{prop-7-4}]
Let $(x, t)\in E_{\ell, j}(s,f,\varepsilon)$. Then
$2^{-j-1}<t\leq 2^{-j}$ and, moreover,  by Lemma \ref{lem-4f1},
for any constant $R_1>6\ell$,  $$\varepsilon<\frac{|f(x)-T_{\ell, t} f(x)|}{t^{s}}
\leq C \sup_{ \frac{t}{8\ell}<
y \leq \frac{t}{2}} \ \sup_{|x'-x|\leq 2R_1  t}
\frac{\Delta_{2\ell} f (x', y)}{y^{s}}
+C_1 \frac{\|f\|_{\Lambda_s}}{R_1}.$$
Choosing
$R_1=R_{\ell,s,n,\mu,\|f\|_{\Lambda_s},\varepsilon}$
large enough so that $C_1\frac{\|f\|_{\Lambda_s}}{R_1} <\frac
\varepsilon 2$, we conclude that
\[  \sup_{ \frac{t}{8\ell}< y \leq \frac{t}{2}} \
\sup_{|x'-x|\leq 2R_1  t} \frac{\Delta_{2\ell} f (x', y)}{y^{s}}>\frac{1}{2C}\varepsilon =c\varepsilon.\]
Thus,  there exists $(x', y)\in \mathbb{R}_+^{n+1}$ such that
\begin{equation} \label{7-25}2^{-m-j-1}\leq \frac{2^{-j-4}}{\ell}
<\frac{t}{8\ell}
<y\leq \frac{t}{2}\leq 2^{-j-1},  \
\hspace{0.5cm}  |x'-x|\leq 2R_1 t\leq 4R_1^2 y,\end{equation}
and
$ \frac{\Delta_{2\ell} f (x', y)}{y^{s}}  >c\varepsilon.$
In particular, this implies that
\begin{equation} (x', y) \in \bigcup_{i=1}^m S_{2\ell, j+i}
(s, f, c\varepsilon).\label{7-26}\end{equation}
On the other hand, \eqref{7-25} implies
\[ (x, t)\in \left\{ (u, v)\in \mathbb{R}^n\times (0, 1]:\
|u-x'|\leq 4R_1^2 y,\ 2y< v \leq 8\ell y\right\}.\]
By Lemma \ref{lem-3-2-0}, there exists a constant
$R=CR_1^2\in(1,\infty)$ such that
$(x, t)\in B_\rho\left( (x', y), R\right).$
It then follows from \eqref{7-26} that
\[ (x, t) \in \bigcup_{i=1}^m \left[S_{2\ell, j+i} (s, f,
c\varepsilon)\right]_R.\]
Since this holds for an arbitrary $(x, t)\in E_{\ell,
j}(s,f,\varepsilon)$, we conclude that
\[ E_{\ell, j}(s,f,\varepsilon)\subset \bigcup_{i=1}^m
\left[S_{2\ell, j+i} (s, f, c\varepsilon)\right]_R,\]
which is as desired.
This finishes
the proof of Proposition \ref{prop-7-4}.
\end{proof}

\section{Applications to Specific Spaces\label{sea8}}

In this section, we give several specific examples of function spaces
and show how to apply the main results
obtained in the previous sections
to these examples. Here and throughout this section, we use the
convention $1/\infty:=0$. For any measurable set
$A\subset\mathbb{R}_+^{n+1}$, let the \emph{symbol}
$\mathbf{1}_A$ denote its characteristic function.

\subsection{Besov Spaces}

Now, we present the concept of Besov spaces
as follows; see, for instance,
\cite[Definition 1.1]{T20}.
We denote by the \emph{symbol} $\mathcal{S}$ the space of all
Schwartz functions on $\mathbb{R}^n$. Recall that $\mathcal{S}'$ denotes the
space of all tempered distributions on $\mathbb{R}^n$.
Let $\chi\in\mathcal S$ satisfy $0\leq\chi\leq1$,
\begin{equation*}
\chi\equiv1\ \text{on}\
\left\{x\in\mathbb{R}^n:\ |x|\leq1\right\},\ \text{and}\
\chi\equiv0\  \text{on}\ \left\{x\in\mathbb{R}^n:\
|x|\geq\frac 32\right\}.
\end{equation*}
For any $x\in\mathbb{R}^n$, let
$
\vartheta(x):=\chi\left(x\right)-\chi(2x).
$
Then $\mathop\mathrm{\,supp\,}\vartheta\subset
\left\{x\in\mathbb{R}^n:\ 1/2 \leq|x|\leq 3/2\right\}$ and,
for any $x\in\mathbb{R}^n$,
\begin{align*}
1=\lim_{k\to \infty} \chi\left(\frac x {2^k}\right) =\chi(x)
+\sum_{j=1}^\infty \left[\chi\left(\frac x {2^j}\right)
-\chi\left(\frac x {2^{j-1}}\right)\right] =\chi(x)
+\sum_{j=1}^\infty \vartheta\left(\frac x {2^j}\right).
\end{align*}
Define $\{\phi_k\}_{k\in\mathbb Z_+}$ by setting, for any
$x\in\mathbb{R}^n$,
\begin{equation}\label{eq-phi1}
\phi_0(x):=(\mathcal F^{-1}\chi)(x)
\end{equation}
and, for any $k\in\mathbb N$,
\begin{equation}\label{eq-phik}
\phi_k(x):=2^{kn}(\mathcal F^{-1}\vartheta)(2^kx).
\end{equation}
Clearly, $\sum_{k\in\mathbb Z_+} \widehat\phi_k=1$ on
$\mathbb{R}^n$.

\begin{definition}
Let $p,q\in (0,\infty]$, and $s\in {\mathbb R}$.
Then the
\emph{Besov space} $B^{s}_{p,q}$
is defined to be the set of
all $f\in\mathcal S'$ such that
$$
\|f\|_{B^{s}_{p,q}}:=\left\{\sum_{j=0}^{\infty}\left[2^{js}
\left\|\phi_j\ast f\right\|_{L^p}\right]^{q}\right\}^{\frac
1q}<\infty,
$$
where the usual modification is made
when $q=\infty$.
\end{definition}

Let $q,p\in(0,\infty]$. The \emph{space
$l^q(L^p)_{\mathbb{Z}_+}$} is
defined to be the set of all
$\mathbf{F}:=\{f_j\}_{j\in\mathbb{Z}_+}
\in \mathscr{M}_{\mathbb{Z}_+}$
such that
\begin{align*}
\|\mathbf{F}\|_{l^q(L^p)_{\mathbb{Z}_+}}
:=\left[\sum_{j\in\mathbb{Z}_+}
\left\|f_j\right\|^q_{L^p}
\right]^{\frac{1}{q}}<\infty,
\end{align*}
where the usual modification is made
when $q=\infty$.
From the definition of the space $l^q(L^p)_{\mathbb{Z}_+}$, it
 is easy to deduce that
$l^q(L^p)_{\mathbb{Z}_+}$ is a quasi-normed lattice of
function sequences.

The wavelet characterization of Besov spaces is the first assertion of
the following lemma, which is exactly \cite[Proposition 1.11]{T20},
while its second and third assertions are precisely
\cite[Lemmas 4.3 and 4.4]{dsy}, respectively.

\begin{lemma}\label{as}
Let  $s\in(0,\infty)$, and $p,q\in(0,\infty]$.
Assume that
the regularity parameter $L\in\mathbb N$ of the Daubechies
wavelet system $\{\psi_\omega\}_{\omega\in\Omega}$
satisfies
$L>\max\{s,n(\max\{\frac{1}{p},1\}-1)-s\}$.
Then the following statements hold.
\begin{itemize}
\item[\rm(i)]
$B^s_{p,q}\cap\Lambda_s
=\Lambda_X^{s}$
with equivalent quasi-norm,
where $\Lambda_X^{s}$ is the
Daubechies $s$-Lipschitz $X$-based space with
$X:=l^q(L^p)_{\mathbb{Z}_+}$.
\item[\rm(ii)]  $l^q(L^\infty)_{\mathbb{Z}_+}$ satisfies Assumption
\ref{pplp}.
\item[\rm(iii)] If
$p\in(0,\infty)$, $l^q(L^p)_{\mathbb{Z}_+}$ satisfies Assumption \ref{a1}.
\end{itemize}
\end{lemma}

Using Theorems \ref{thm-7-11} and \ref{thm-2-66}, and Lemma
\ref{as}, we obtain the
following conclusions.

\begin{theorem}\label{falsnlf}
Let  $s\in(0,\infty)$, $p\in(0,\infty)$, and $q\in(0,\infty]$.
Assume that $ \ell\in\mathbb N\cap(s/2,\infty)$ and that
the regularity parameter $L\in\mathbb N$ of the Daubechies
wavelet system $\{\psi_\omega\}_{\omega\in\Omega}$ satisfies
$L>\max\{s,n(\max\{\frac{1}{p},1\}-1)-s\}$ and $L\geq \lfloor
s\rfloor$. Let $\varphi$
be as in \eqref{fanofn} and $\mu$ satisfy Assumption \ref{a1ss}. Then the following
statements hold.
\begin{itemize}
\item[\rm(i)]
For any $f\in\Lambda_s$,
\begin{align*}
d\left(f, B^s_{p,q}
\cap\Lambda_s
\right)_{\Lambda_s}
&\sim \inf\left\{\varepsilon\in(0,\infty):\
\left\{\sum_{j=0}^{\infty}
\left\|
\int_{0}^{1}\mathbf{1}_{E_{\ell,j}(s,f,\varepsilon)}
(\cdot,t)\,\frac{dt}{t}
\right\|_{L^p}^{q}\right\}^{\frac{1}{q}}<\infty\right\}\\
&\quad+
\limsup_{k\in\mathbb{Z}^n,\;|k|\rightarrow\infty}\left|
\int_{\mathbb{R}^n}\varphi(x-k)f(x)\,dx\right|
\end{align*}
where the usual modification is made when $q=\infty$, and the
positive equivalence constants are independent of $f$.

\item[\rm(ii)]
If $q\in(0,\infty)$, then, for any $f\in\Lambda_s$,
$$
 d\left(f,
B^s_{\infty,q}\right)_{\Lambda_s}\sim
\inf\left\{\varepsilon\in(0,\infty):\
\sharp\{j\in\mathbb Z_+:\ E_{\ell,j}(s, f,
\varepsilon)\neq\emptyset\}<\infty
\right\}
$$
with positive equivalence constants independent of $f$.
\end{itemize}
\end{theorem}

Using  Corollaries \ref{ppqq} and \ref{pppz2qq}, and
Lemma \ref{as},
we obtain the following corollary.

\begin{corollary}
Under the assumptions of Theorem \ref{falsnlf}, let
$f\in\Lambda_s$. Then the following statements hold.
\begin{itemize}
\item[\rm(i)]
$f\in\overline{B^s_{p,q}\cap\Lambda_s
}^{\Lambda_s}$
if and only if, for any $\varepsilon\in(0,\infty)$,
 \begin{align*}
\left\{\sum_{j=0}^{\infty}
\left\|
\int_{0}^{1}\mathbf{1}_{E_{\ell,j}(s,f,\varepsilon)}
(\cdot,t)\,\frac{dt}{t}
\right\|_{L^p}^{q}\right\}^{\frac{1}{q}}<\infty\
\mathrm{and}\
\limsup_{k\in\mathbb{Z}^n,\;|k|\rightarrow\infty}\left|
\int_{\mathbb{R}^n}\varphi(x-k)f(x)\,dx\right|=0.
\end{align*}
The usual modification is made when $q=\infty$.
\item[\rm(ii)]
If $q\in(0,\infty)$, then
$f\in\overline{B^s_{\infty,q}
}^{\Lambda_s}$
if and only if, for any $\varepsilon\in(0,\infty)$,
$$
\sharp\{j\in\mathbb Z_+:\ E_{\ell,j}(s, f,
\varepsilon)\neq\emptyset\}<\infty.
$$
\end{itemize}
\end{corollary}

\subsection{Triebel--Lizorkin Spaces}

Next, we present the concept of Triebel--Lizorkin spaces
as follows; see, for instance,
\cite[Definition 1.1]{T20}.
 Let $\{\phi_j\}_{j\in\mathbb{Z}_+}$
be as in \eqref{eq-phi1} and \eqref{eq-phik}.
For any $j\in\mathbb Z_+$ and $m\in\mathbb Z^n$, let
$I_{j,m}:=2^{-j}(m+[0,1)^n)$.

\begin{definition}
Let $q\in (0,\infty]$ and $s\in {\mathbb R}$.
\begin{itemize}
\item[(i)]
If $p\in (0,\infty)$, then the
\emph{Triebel--Lizorkin space} $F^{s}_{p,q}$
is defined to be the set of
all $f\in\mathcal S'$ such that
$$
\|f\|_{F^{s}_{p,q}}:=
\left\|\left\{\sum_{j=0}^{\infty}
\left|2^{js}\phi_j\ast f\right|^q\right\}^{\frac
1q}\right\|_{L^p}<\infty.
$$
\item[(ii)]
The
\emph{Triebel--Lizorkin space} $F^{s}_{\infty,q}$
is defined to be the set of
all $f\in\mathcal S'$ such that
$$
\|f\|_{F^{s}_{\infty,q}}:=
\sup_{J\in\mathbb Z_+,\,m\in\mathbb Z^n}
\left\{\fint_{I_{J,m}}\sum_{j=J}^{\infty}
\left|2^{js}\phi_j\ast f(x)\right|^q\,dx
\right\}^{\frac{1}{q}}<\infty.
$$
\end{itemize}
In both (i) and (ii), the usual modification is made when
$q=\infty$.
\end{definition}

Let $q\in(0,\infty]$ and $p\in(0,\infty)$. The \emph{space}
$L^p(l^q)_{\mathbb{Z}_+}$ is
defined to be the set of all
$\mathbf{F}:=\{f_j\}_{j\in\mathbb{Z}_+}
\in \mathscr{M}_{\mathbb{Z}_+}$
such that
\begin{align*}
\|\mathbf{F}\|_{L^p(l^q)_{\mathbb{Z}_+}}
:=\left\|\left[\sum_{j\in\mathbb{Z}_+}
|f_j|^q
\right]^{\frac{1}{q}}\right\|_{L^p}<\infty,
\end{align*}
where the usual modification is made
when $q=\infty$.
The space $F_{\infty,q}(\mathbb{R}^n,\mathbb{Z}_+)$
is defined to
 be the set of all
$\mathbf{F}:=\{f_j\}_{j\in\mathbb{Z}_+}
\in \mathscr{M}_{\mathbb{Z}_+}$
such that
\begin{align}\label{def:F-infty-q-Zplus}
\|\mathbf{F}\|_{F_{\infty,q}(\mathbb{R}^n,\mathbb{Z}_+)}:=
\sup_{J\in\mathbb Z_+,m\in\mathbb Z^n}
\left\{\fint_{I_{J,m}}\sum_{j=J}^{\infty}
\left|f_j(x)\right|^q\,dx\right\}^{\frac{1}{q}}<\infty.
\end{align}
Here, the usual modification is made
when $q=\infty$.

From these definitions, it is easy to infer that
$L^p(l^q)_{\mathbb{Z}_+}$ and
$F_{\infty,q}(\mathbb{R}^n,\mathbb{Z}_+)$
are quasi-normed lattices of function sequences.
Recall that $\mathcal{D}$ denotes the collection
of all dyadic cubes in $\mathbb{R}^n$ with edge
lengths $2^{-j}$ for any $j\in\mathbb{Z}_+$.
For any given measurable set $A\subset
\mathbb{R}_+^{n+1}$, let
\begin{align*}
M(A):=\sup_{I\in \mathcal{D}} \frac{1}{|I|} \int_I
\left[\int_0^{\ell(I)} \mathbf{1}_A(x,y) \,\frac{dy}{y}\right]\, dx.
\end{align*}

The wavelet characterization of Triebel--Lizorkin
spaces is stated in the first statement of the following lemma,
which is exactly \cite[Corollary 2]{T20}, while
the second and the third statements of the following lemma
are precisely \cite[Lemmas 4.11 and 4.13]{dsy}, respectively.

\begin{lemma}\label{asljk}
Let  $s\in(0,\infty)$, and $p,q\in(0,\infty]$.
Assume that
the regularity parameter $L\in\mathbb N$ of the Daubechies
wavelet system $\{\psi_\omega\}_{\omega\in\Omega}$ satisfies
$L>\max\{s,n(\max\{\frac{1}{p},\frac{1}{q},1\}-1)-s\}$.
Then the following statements hold.
\begin{itemize}
\item[\rm(i)]
$F^s_{p,q}\cap\Lambda_s
=\Lambda_X^{s}$,
where $\Lambda_X^{s}$ is the
Daubechies $s$-Lipschitz $X$-based space with
$X:=L^p(l^q)_{\mathbb{Z}_+}$ when $p\neq\infty$ or with
$X:=F_{\infty,q}(\mathbb{R}^n,\mathbb{Z}_+)$ as in
\eqref{def:F-infty-q-Zplus} when $p=\infty$.
\item[\rm(ii)]  $F_{\infty,q}(\mathbb{R}^n,\mathbb{Z}_+)$ satisfies
Assumption \ref{pplp}.
\item[\rm(iii)] If $p\in(0,\infty)$, $L^p(l^q)_{\mathbb{Z}_+}$ satisfies Assumption \ref{a1}.
\end{itemize}
\end{lemma}

Using Theorem \ref{thm-7-11} and Lemma \ref{asljk}, we obtain the following
conclusions.

\begin{theorem}\label{bvcaso}
Let  $s\in(0,\infty)$, $p\in(0,\infty)$, and
$q\in(0,\infty]$.
Assume that $ \ell\in\mathbb N\cap(s/2,\infty)$
and that
the regularity parameter $L\in\mathbb N$ of the Daubechies
wavelet system $\{\psi_\omega\}_{\omega\in\Omega}$ satisfies
$L>\max\{s,n(\max\{\frac{1}{p},\frac{1}{q},1\}-1)-s\}$ and $L\geq
\lfloor s\rfloor$. Let $\varphi$
be as in \eqref{fanofn} and $\mu$ satisfy Assumption \ref{a1ss}.
Then the following statements hold.
\begin{itemize}
\item[\rm(i)]
For any $f\in\Lambda_s$,
 \begin{align*}
 d\left(f, F^s_{p,q}\cap\Lambda_s
\right)_{\Lambda_s}
&\sim \inf\left\{\varepsilon\in(0,\infty):\
\left\|\left[\int_{0}^1 \mathbf{1}_{ E_{\ell}(s, f,
\varepsilon)}(\cdot,y)\,\frac{dy}{y}
\right]^{\frac{1}{q}}\right\|_{L^p}<\infty\right\}\\
&\quad+
\limsup_{k\in\mathbb{Z}^n,\;|k|\rightarrow\infty}
\left|\int_{\mathbb{R}^n}\varphi(x-k)f(x)\,dx\right|
\end{align*}
where the usual modification is made when $q=\infty$, and the
positive equivalence constants are independent of $f$.

\item[\rm(ii)]
For any $f\in\Lambda_s$,
 \begin{align*}
 d\left(f,
F^s_{\infty,q}\right)_{\Lambda_s}&\sim
\inf\left\{\varepsilon\in(0,\infty):\  \
M( E_{\ell}(s,f, \varepsilon))<\infty\right\}
\end{align*}
with positive equivalence constants independent of $f$.
\end{itemize}
\end{theorem}

Using Corollaries \ref{ppqq} and \ref{pppz2qq}, and Lemma
\ref{asljk},
we obtain the following corollary.

\begin{corollary}
Under the assumptions of Theorem \ref{bvcaso}, let
$f\in\Lambda_s$. Then the following statements hold.
\begin{itemize}
\item[\rm(i)]
$f\in\overline{F^s_{p,q}\cap\Lambda_s
}^{\Lambda_s}$
if and only if, for any $\varepsilon\in(0,\infty)$,
 \begin{align*}
\left\|\left[\int_{0}^1 \mathbf{1}_{ E_{\ell}(s, f,
\varepsilon)}(\cdot,y)\,\frac{dy}{y}
\right]^{\frac{1}{q}}\right\|_{L^p}<\infty\ \mathrm{and}\
\limsup_{k\in\mathbb{Z}^n,\;|k|\rightarrow\infty}
\left|\int_{\mathbb{R}^n}\varphi(x-k)f(x)\,dx\right|=0.
\end{align*}
The usual modification is made when $q=\infty$.
\item[\rm(ii)]
$f\in\overline{F^s_{\infty,q}
}^{\Lambda_s}$
if and only if, for any $\varepsilon\in(0,\infty)$,
$M( E_{\ell}(s,f, \varepsilon))<\infty.$
\end{itemize}
\end{corollary}

\subsection{Besov-Type Spaces}

The Besov-type and Triebel--Lizorkin-type spaces were
intensively investigated in
\cite{ht23,lsuyy12,syy10,yy10,yy13,ysy10} and, in
particular, the Triebel--Lizorkin-type spaces
were introduced in \cite{yy08,yy10,ysy10} to
connect Triebel--Lizorkin spaces and $Q$ spaces.
Furthermore, they also have a close relation
with Besov--Morrey and Triebel--Lizorkin--Morrey
spaces introduced in \cite{ky94,tx},
which
are systematically studied
in \cite{HMS16,HS13,s08,s09,s10,st07,s011,s011a}.
We refer to \cite{syy10,yyz14,yzy15,yzy15-a}
for more studies on Besov-type and Triebel--Lizorkin-type spaces and
to \cite{hl,hlms,hms23,hst23,hst23-2,lz,lz12,mps}
for more variants and their applications.

To recall the definitions of  Besov-type and
Triebel--Lizorkin-type spaces, we need more
notation. For any $a,b\in\mathbb{R}\cup\{\infty\}$, let
$a\vee b:=\max\{a,b\}$ and
$a\wedge b:=\min\{a,b\}$.
Besides $\mathcal{D}$, we also use the \emph{symbol} $\mathscr{Q}$
to denote the set of all dyadic cubes in $\mathbb{R}^n$.
For any $Q\in\mathscr{Q}$, let $j_Q:=-\log_2\ell(Q).$

Now, we recall the concept of Besov-type spaces.
Let $s\in\mathbb{R}$,
$p,q\in(0,\infty]$, and $\tau\in[0,\infty)$.
The \emph{space}
$(l^qL^p_\tau)_{\mathbb{Z}_+}$ is
defined to be the set of all
$\mathbf{f}:=\{f_j\}_{j\in\mathbb{Z}_+}\in
\mathscr{M}_{\mathbb{Z}_+}$ such that
\begin{align*}
\|\mathbf{f}\|_{(l^qL^p_\tau)_{\mathbb{Z}_+}}
:=\sup_{Q\in\mathscr{Q}}
\left\{\frac{1}{|Q|^\tau}\left[
\sum^\infty_{j=j_Q\vee 0}
\left\|f_j\right\|_{L^p(Q)}^q\right]^{\frac{1}{q}}
\right\}<\infty,
\end{align*}
where the usual modification is made
when $q=\infty$. Let $\{\phi_j\}_{j\in\mathbb{Z}_+}$
be as in \eqref{eq-phi1} and \eqref{eq-phik}.
The \emph{Besov-type
space $B^{s,\tau}_{p,q}$}
is defined to be the set of all
$f\in \mathcal{S}'$
such that
\begin{align*}
\|f\|_{B^{s,\tau}_{p,q}}:=
\left\|\left\{2^{js}\phi_j\ast f\right\}_{j\in\mathbb{Z}_+}
\right\|_{(l^qL^p_\tau)_{\mathbb{Z}_+}}<\infty.
\end{align*}
From the definition of the space $(l^qL^p_\tau
)_{\mathbb{Z}_+}$,
it is easy to infer that
$(l^qL^p_\tau)_{\mathbb{Z}_+}$ is a quasi-normed
lattice of function sequences.

The wavelet characterization of $B^{s,\tau}_{p,q}$ is the
first assertion of the following lemma, which is a part of
\cite[Theorem 6.3(i)]{lsuyy12}, while the second assertion
of the following lemma is precisely \cite[Lemma 4.20]{dsy}.

\begin{lemma}\label{as2}
Let  $s\in(0,\infty)$,
$p,q\in(0,\infty]$, and $\tau\in[0,\frac{1}{p})$.
Assume that
the regularity parameter $L\in\mathbb N$ of the Daubechies
wavelet system
$\{\psi_\omega\}_{\omega\in\Omega}$ satisfies
\begin{align}\label{4.8}
L> \left[s+n\left(\tau+\frac{1}{1\wedge p\wedge q}
-\frac{1}{p\vee 1}\right)+\frac{n}{p}\right]\vee
\left[-s+n\left(\tau+
\frac{1}{1\wedge p\wedge q}+\frac{1}{p}
-1\right)+2\frac{n}{p}\right].
\end{align}
Then the following statements hold.
\begin{itemize}
\item[\rm(i)]
$B^{s,\tau}_{p,q}\cap\Lambda_s
=\Lambda_X^{s}$,
where $\Lambda_X^{s}$ is the
Daubechies $s$-Lipschitz $X$-based space with
$X:=(l^qL^p_\tau)_{\mathbb{Z}_+}$.
\item[\rm(ii)] If $p\in(0,\infty)$, $(l^qL^p_\tau)_{\mathbb{Z}_+}$
satisfies Assumption \ref{a1}.
\end{itemize}
\end{lemma}

Using Theorem \ref{thm-7-11} and Lemma \ref{as2}, we obtain the following conclusions.

For any $p,q\in(0,\infty]$, and $\tau\in[0,\infty)$, let
\begin{equation}\label{def:A-Besov-type}
\mathcal{A}_B:=\left\{\{a_k\}_{k\in\mathbb N}:\ a_k\in\mathbb
Z^n\ \text{for any }k\in\mathbb N,\ \lim_{k\to\infty}|a_k|=\infty,\
\left\|
\left(\sum_{k\in\mathbb N}
\mathbf{1}_{I_{0,a_k}}\right)e_0
\right\|_{(l^qL^p_\tau)_{\mathbb{Z}_+}}=\infty
\right\},
\end{equation}
where $e_0$ is as in Theorem \ref{thm-2-66}.

\begin{theorem}\label{fasnof}
Let $s\in(0,\infty)$, $p\in(0,\infty)$, $q\in(0,\infty]$, and
$\tau\in[0,1/p)$.
Assume that $ \ell\in\mathbb N\cap(s/2,\infty)$ and that
the regularity parameter $L\in\mathbb N$ of the Daubechies
wavelet system $\{\psi_\omega\}_{\omega\in\Omega}$ satisfies
\eqref{4.8}
and $L\geq \lfloor s\rfloor$. Let $\varphi$
be as in \eqref{fanofn}, let $\mu$ satisfy Assumption \ref{a1ss},
and let $\mathcal{A}_B$ be as in \eqref{def:A-Besov-type}.
Then, for any $f\in\Lambda_s$,
 \begin{align*}
& d\left(f,
B^{s,\tau}_{p,q}\cap\Lambda_s
\right)_{\Lambda_s}\\
&\quad\sim \inf\left\{\varepsilon\in(0,\infty):\
\sup_{Q\in\mathscr{Q}}
\frac{1}{|Q|^{\tau}}\left\{\sum_{j=j_Q\vee 0}^{\infty}
\left\|
\int_{0}^{1}\mathbf{1}_{E_{\ell,j}(s,f,\varepsilon)}
(\cdot,t)\,\frac{dt}{t}
\right\|_{L^p(Q)}^{q}\right\}^{\frac{1}{q}}<\infty\right\}\\&\quad\quad+
\sup_{\{a_k\}_{k\in\mathbb N}\in\mathcal{A}_B}
\liminf_{k\rightarrow\infty}\left|\int_{\mathbb{R}^n}
\varphi(x-a_k)f(x)\,dx\right|
\end{align*}
where the usual modification is made when $q=\infty$, and the
positive equivalence constants are independent of $f$.
\end{theorem}

\begin{remark}
Whether Theorem \ref{fasnof} in the case
$p=\infty$ holds true remains unclear at present.
\end{remark}

Using Corollary  \ref{ppqq} and
Lemma \ref{as2},
we obtain the following corollary.

\begin{corollary}
Under the assumptions of Theorem \ref{fasnof}, let
$f\in\Lambda_s$. Then
$f\in\overline{B^{s,\tau}_{p,q}
\cap\Lambda_s
}^{\Lambda_s}$
if and only if, for any $\varepsilon\in(0,\infty)$,
 \begin{align*}
\sup_{Q\in\mathscr{Q}}
\frac{1}{|Q|^{\tau}}\left\{\sum_{j=j_Q\vee 0}^{\infty}
\left\|
\int_{0}^{1}\mathbf{1}_{E_{\ell,j}(s,f,\varepsilon)}
(\cdot,t)\,\frac{dt}{t}
\right\|_{L^p(Q)}^{q}\right\}^{\frac{1}{q}}<\infty
\end{align*}
and
\begin{align*}
\sup_{\{a_k\}_{k\in\mathbb N}\in\mathcal{A}_B}
\liminf_{k\rightarrow\infty}\left|\int_{\mathbb{R}^n}
\varphi(x-a_k)f(x)\,dx\right|=0,
\end{align*}
where
$\mathfrak A_B$ is as in \eqref{def:A-Besov-type} and
the usual modification is made when $q=\infty$.
\end{corollary}

\subsection{Triebel--Lizorkin-Type Spaces}

Next, we present the concept of Triebel--Lizorkin-type spaces
as follows; see, for instance,
\cite{yy08,yy10,ysy10}.
 Let $\{\phi_j\}_{j\in\mathbb{Z}_+}$
be as in \eqref{eq-phi1} and \eqref{eq-phik}.
Let $s\in\mathbb{R}$, $p\in(0,\infty)$,
$q\in(0,\infty]$, and $\tau\in[0,\infty)$.
The \emph{space}
$(L^p_\tau l^q)_{\mathbb{Z}_+}$ is
defined to be the set of all
$\mathbf{f}:=\{f_j\}_{j\in\mathbb{Z}_+}\in
\mathscr{M}_{\mathbb{Z}_+}$ such that
\begin{align*}
\|\mathbf{f}\|_{(L^p_\tau l^q)_{\mathbb{Z}_+}}
:=\sup_{Q\in\mathscr{Q}}
\left\{\frac{1}{|Q|^\tau}
\left\|\left(\sum^\infty_{j=j_Q\vee 0}
\left|f_j\right|^q\right)^{\frac{1}{q}}
\right\|_{L^p(Q)}\right\}<\infty,
\end{align*}
where the usual modification is made when $q=\infty$.
The \emph{Triebel--Lizorkin-type
space $F^{s,\tau}_{p,q}$}
is defined to be the set of all
$f\in \mathcal{S}'$
such that
\begin{align*}
\|f\|_{F^{s,\tau}_{p,q}}:=
\left\|\left\{2^{js}\phi_j\ast f\right\}_{j\in\mathbb{Z}_+}
\right\|_{(L^p_\tau l^q)_{\mathbb{Z}_+}}<\infty.
\end{align*}
From these definitions, it is easy to deduce that
$(L^p_\tau l^q)_{\mathbb{Z}_+}$
is a quasi-normed lattice of function sequences.

The wavelet characterization of $F^{s,\tau}_{p,q}$ is the
first assertion of the following lemma, which is a part of
\cite[Theorem 6.3(i)]{lsuyy12}, while the second is
exactly \cite[Lemma 4.26]{dsy}.

\begin{lemma}\label{as3}
Let  $s\in(0,\infty)$,
$p\in(0,\infty)$,
$q\in(0,\infty]$, and $\tau\in[0,1/p)$.
Assume that the regularity parameter $L\in\mathbb N$ of the
Daubechies
wavelet system $\{\psi_\omega\}_{\omega\in\Omega}$ satisfies
\begin{align}\label{4.9}
L&> \left[s+n\left(\tau+\frac{1}{1\wedge p\wedge q}
-\frac{1}{p\vee 1}\right)+\frac{n}{p\wedge q}\right]\nonumber\\
&\quad\vee \left[-s+n\left(\tau+
\frac{1}{1\wedge p\wedge q}+\frac{1}{p}
-1\right)+2\frac{n}{p\wedge q}\right].
\end{align}
Then the following statements hold.
\begin{itemize}
\item[\rm(i)]
$F^{s,\tau}_{p,q}\cap
\Lambda_s
=\Lambda_X^{s}$,
where $\Lambda_X^{s}$ is the
Daubechies $s$-Lipschitz $X$-based space with
$X:=(L^p_\tau l^q)_{\mathbb{Z}_+}$.
\item[\rm(ii)]  $(L^p_\tau l^q)_{\mathbb{Z}_+}$
satisfies Assumption \ref{a1}.
\end{itemize}
\end{lemma}

Using Theorem \ref{thm-7-11} and Lemma \ref{as3}, we obtain the following conclusions.

For any $p\in(0,\infty)$, $q\in(0,\infty]$, and
$\tau\in[0,\infty)$, let
\begin{equation}\label{def:A-Triebel-type}
\mathcal{A}_F:=\left\{\{a_k\}_{k\in\mathbb N}:\ a_k\in\mathbb
Z^n\ \text{for any }k\in\mathbb N,\ \lim_{k\to\infty}|a_k|=\infty,\
\left\|
\left(\sum_{k\in\mathbb N}\mathbf{1}_{I_{0,a_k}}\right)e_0
\right\|_{(L^p_\tau l^q)_{\mathbb{Z}_+}}=\infty\right\},
\end{equation}
where $e_0$ is as in Theorem \ref{thm-2-66}.

\begin{theorem}\label{noanfs}
Let  $s\in(0,\infty)$, $p\in(0,\infty)$,
$q\in(0,\infty)$, and $\tau\in[0,1/p)$.
Assume that $ \ell\in\mathbb N\cap(s/2,\infty)$ and that
the regularity parameter $L\in\mathbb N$ of the Daubechies
wavelet system $\{\psi_\omega\}_{\omega\in\Omega}$ satisfies
\eqref{4.9} and $L\geq \lfloor s\rfloor$. Let $\varphi$
be as in \eqref{fanofn}, let $\mu$ satisfy Assumption \ref{a1ss},
and let $\mathcal{A}_F$ be as in \eqref{def:A-Triebel-type}.
Then, for any $f\in\Lambda_s$,
 \begin{align*}
& d\left(f,
F^{s,\tau}_{p,q}\cap\Lambda_s
\right)_{\Lambda_s}\\&\quad\sim
\inf\left\{\varepsilon\in(0,\infty):\
\sup_{Q\in\mathscr{Q}}
\frac{1}{|Q|^{\tau}}
\left\|\left[\int_{0}^{2^{-(j_{Q} \vee 0)}} \mathbf{1}_{
E_{\ell}(s, f, \varepsilon)}(\cdot,y)\,\frac{dy}{y}
\right]^{\frac{1}{q}}\right\|_{L^p(Q)}
<\infty\right\}\\&\quad\quad+
\sup_{\{a_k\}_{k\in\mathbb N}\in\mathcal{A}_F}
\liminf_{k\rightarrow\infty}\left|\int_{\mathbb{R}^n}
\varphi(x-a_k)f(x)\,dx\right|
\end{align*}
with positive equivalence constants independent of $f$.
\end{theorem}

Using  Corollary \ref{ppqq} and  Lemma \ref{as3}, we obtain the following corollary.

\begin{corollary}
Under the assumptions of Theorem \ref{noanfs}, let
$f\in\Lambda_s$. Then
$f\in\overline{F^{s,\tau}_{p,q}
\cap\Lambda_s}^{\Lambda_s}$
if and only if, for any $\varepsilon\in(0,\infty)$,
\begin{align*}
\sup_{Q\in\mathscr{Q}}
\frac{1}{|Q|^{\tau}}
\left\|\left[\int_{0}^{2^{-(j_{Q} \vee 0)}} \mathbf{1}_{
E_{\ell}(s, f, \varepsilon)}(\cdot,y)\,\frac{dy}{y}
\right]^{\frac{1}{q}}\right\|_{L^p(Q)}<\infty
\end{align*}
and
\begin{align*}
\sup_{\{a_k\}_{k\in\mathbb N}\in\mathcal{A}_F}
\liminf_{k\rightarrow\infty}\left|\int_{\mathbb{R}^n}
\varphi(x-a_k)f(x)\,dx\right|=0,
\end{align*}
where $\mathfrak A_F$ is as in \eqref{def:A-Triebel-type}.
\end{corollary}

\bigskip

\smallskip

\noindent Feng Dai

\smallskip

\noindent Department of Mathematical and
Statistical Sciences, University of Alberta
Edmonton, Alberta T6G 2G1, Canada

\smallskip

\noindent {\it E-mail}: \texttt{fdai@ualberta.ca}

\bigskip

\noindent Eero Saksman

\smallskip

\noindent Department of Mathematics and Statistics, University of Helsinki,
P. O. Box 68, FIN-00014,
Helsinki, Finland

\smallskip

\noindent {\it E-mail}: \texttt{eero.saksman@helsinki.fi}

\bigskip

\noindent Dachun Yang (Corresponding author), Wen Yuan and Yangyang Zhang

\smallskip

\noindent Laboratory of Mathematics and Complex Systems
(Ministry of Education of China), School of Mathematical Sciences,
Institute for Advanced Study,
Beijing Normal University,
Beijing 100875, The People's Republic of China

\smallskip

\noindent{\it E-mails:} \texttt{dcyang@bnu.edu.cn} (D. Yang)

\noindent\phantom{{\it E-mails:}} \texttt{wenyuan@bnu.edu.cn}
(W. Yuan)

\noindent\phantom{{\it E-mails:}}
\texttt{yangyzhang@bnu.edu.cn} (Y. Zhang)

\end{document}